\documentclass[11pt, twoside]{article}

\usepackage[english]{babel}

\newcommand\version{December 27, 2026}

\usepackage{bbm}
\usepackage{amssymb}
\usepackage{amsfonts}
\usepackage[reqno,tbtags]{amsmath}
\usepackage{amsthm}
\usepackage{color}
\usepackage{mathrsfs}
\usepackage{txfonts}
\usepackage{enumerate}
\usepackage{anysize}
\usepackage{indentfirst}
\usepackage[T1]{fontenc}
\usepackage{latexsym}

\usepackage[colorlinks=true,
linkcolor=blue,
citecolor=red,
urlcolor=magenta,
]{hyperref}

\allowdisplaybreaks

\newtheorem{theorem}{Theorem}[section]
\newtheorem{lemma}[theorem]{Lemma}
\newtheorem{corollary}[theorem]{Corollary}
\newtheorem{proposition}[theorem]{Proposition}

\theoremstyle{definition}
\newtheorem{remark}[theorem]{Remark}
\newtheorem{definition}[theorem]{Definition}

\numberwithin{equation}{section}

\begin{document}

\title{\bf\Large Sharp Weak-Type Estimates for Lifted
Doob Maximal Operators with Applications
\footnotetext{\hspace{-0.35cm} 2020
\emph{Mathematics Subject Classification}. Primary 60G42;
Secondary 60G46, 42B25, 42B30, 47D06.
\endgraf \emph{Key words and phrases}.
lifted Doob maximal operator, martingale,
regular filtration, sharp weak-type estimate, best constant,
stopping time, martingale Hardy space.\endgraf
This project is partially supported by the National Natural
Science Foundation of China (Grant Nos. 12671164, W2411005, 12431006,
and 12371093), the Beijing Natural Science Foundation (Grant No.
1262011), and the Natural Science Foundation of Hunan Province of
China (Grant No. 2025JJ40007).}}
\author{Ferenc Weisz, Guangheng Xie and Dachun Yang}
\date{\color{red}\version}
\maketitle

\vspace{-0.7cm}

\begin{center}
\begin{minipage}{13cm}
{\small {\bf Abstract}\quad
It is well known that the Doob maximal function characterizes the $L^p$
norm for $p\in(1,\infty)$, but fails to do so at the endpoint case $p=1$.
To remedy this defect, we lift the Doob maximal operator from the
underlying probability space to its product with the positive half-line
and introduce a new family of lifted Doob maximal operators. We establish
sharp two-sided weighted weak-type estimates for these operators, which
recover the $L^p$ norm for any generating filtration, including the
endpoint case $p=1$. We determine the best constants in both the lower
and the upper estimates, and find the sharp ranges of indices for which
the upper estimate holds uniformly over all probability spaces and their
filtrations. At the endpoint case $p=1$ with negative weight indices,
where this uniform estimate fails, we obtain the sharp range of indices
and the best constant over $R$-regular filtrations, and characterize the
validity of the upper estimate on any given filtration via stopping
times, without assuming its regularity. As applications, we characterize
martingale Hardy spaces via weak norms of truncated martingale transforms
and recover the norms of semigroup generators via weak norms of
normalized semigroup differences, both with sharp ranges of indices. We
also prove that the weak norms in these applications cannot be replaced
by the corresponding strong norms.
}
\end{minipage}

\end{center}

\vspace{0.1cm}

\tableofcontents

\vspace{0.1cm}

\section{Introduction}

Throughout this article, let $(\Omega,\mathcal F,\mathbb P)$ be a
complete probability space and $\{\mathcal F_k\}_{k\in\mathbb Z_+}$ be a
\emph{filtration}, namely an increasing sequence of
sub-$\sigma$-algebras of $\mathcal F$. To simplify the presentation, we
suppress the underlying space $\Omega$ from the notation for function
spaces on $\Omega$; for instance, we write $L^p$ instead of $L^p(\Omega)$.

For any $k\in\mathbb Z_+$ and $f\in L^1$, let
$\mathbb E_kf:=\mathbb E(f\,|\,\mathcal F_k)$ be the \emph{conditional
expectation} of $f$ with respect to $\mathcal F_k$. Recall that the
\emph{Doob maximal function} $f^*$ of $f\in L^1$ is defined by
setting, for any $x\in\Omega$,
\begin{align*}
f^*(x):=\sup_{k\in\mathbb Z_+}\left|\mathbb E_kf(x)\right|.
\end{align*}
The \emph{Doob maximal operator} $f\mapsto f^*$ is one of the most
fundamental tools in probability theory. Since the monograph of Doob
\cite{Doob53}, its boundedness has played a key role in the study of
stochastic processes, especially in the almost everywhere convergence of
martingales. This operator is also essential in the theory of martingale
Hardy spaces. In particular, Burkholder and Gundy \cite{BG70} developed
the extrapolation and the interpolation methods for martingale
inequalities, and Davis \cite{Davis70} showed that the Doob maximal
function and the square function have equivalent $L^1$ norms, which
provides two equivalent characterizations of the martingale Hardy space
$H^1$; see the monographs \cite{Garsia73,L93} for more details.
Furthermore, Doob maximal inequalities have found various applications in
harmonic analysis, including the summability of Walsh--Fourier series
and Vilenkin--Fourier series (see, for example,
\cite{BBTT24,GM24,GM25,PTW15,wb2}), the maximal function characterization
of Hardy spaces (see, for example, \cite{BGS71}), and the
Littlewood--Paley theory for symmetric diffusion semigroups (see, for
example, \cite{S70}).

We now recall the boundedness of the Doob maximal operator. By
\cite{Doob53}, for any $p\in(1,\infty]$ and
$f\in L^p$,
\begin{align}\label{eq:intro-doob-strong}
\left\|f^*\right\|_{L^p}\leq\frac p{p-1}\|f\|_{L^p}
\end{align}
with the convention $\frac 1\infty:=0$ and, for any $f\in L^1$,
\begin{align}\label{eq:intro-doob-weak}
\left\|f^*\right\|_{L^{1,\infty}}
:=\sup_{\lambda\in(0,\infty)}\lambda
\mathbb P\left(\left\{x\in\Omega:\ f^*(x)>\lambda\right\}\right)
\leq\|f\|_{L^1}.
\end{align}
It is known that the filtration $\{\mathcal F_k\}_{k\in\mathbb Z_+}$ is said to
\emph{generate} $\mathcal F$ if $\mathcal F$ is the completion of the
$\sigma$-algebra generated by $\bigcup_{k\in\mathbb Z_+}\mathcal F_k$.
If $\{\mathcal F_k\}_{k\in\mathbb Z_+}$ generates $\mathcal F$, then,
for any $p\in(1,\infty]$ and $f\in L^p$,
\begin{align}\label{eq:intro-doob-equivalence}
\left\|f^*\right\|_{L^p}\sim\|f\|_{L^p}
\end{align}
with the positive equivalent constants depending on $p$,
but independent of $f$.

The inequalities \eqref{eq:intro-doob-strong} and
\eqref{eq:intro-doob-weak} have been widely sharpened and extended.
Weighted Doob maximal inequalities were established by Izumisawa and
Kazamaki \cite{IK77}, and the best constants in weighted Doob
weak-type inequalities for real martingales were obtained by
Os{\k e}kowski \cite{O13}; see also the monograph \cite{O12} for
sharp martingale inequalities.
Cichomski and Os{\k e}kowski \cite{CO23} found the best $L^p$ constants
for the maximum of the absolute values of conditional expectations
over a finite union of filtrations.
Os{\k e}kowski and Wojtas \cite{OW22} studied sharp extensions
of weak-type estimates for martingale maximal functions. More recently,
Os{\k e}kowski and his collaborators obtained the sharp weighted
maximal inequalities for noncommutative
martingales \cite{GJOW24}, the sharp weak-type bounds for
non-symmetric differentially subordinate martingales \cite{AJO24}, the
sharp two-weight and weighted stability estimates for maximal operators
\cite{KO25,O24}, and the weighted weak-type estimates for the dyadic
square function \cite{O26}.
Chen et al. \cite{CJQW26,CJQW27} established the sharp
matrix-weighted Doob inequalities and the sharp weighted norm estimates
for martingale square functions. Jiao et al. \cite{JOW25} developed
noncommutative good-$\lambda$ inequalities and used them to give a unified
approach to several noncommutative martingale inequalities, including the
Doob inequality, with constants of optimal orders; see also \cite{JOW25b}
for noncommutative continuous differentially subordinate martingales.
Moreover, Doob maximal inequalities have been extended to various
function spaces beyond $L^p$ (see, for example,
He et al. \cite{HLXY23}, Ho \cite{Ho18,Ho24,Ho27},
Nakai and Sadasue \cite{NS13}, and \cite{W21}), including variable
Lebesgue spaces, Musielak--Orlicz spaces, (local) martingale Morrey
spaces, and martingale Herz spaces; see also Nakai et al. \cite{ANS20,NS19} for
fractional integrals and their commutators on martingale Orlicz spaces
and martingale Morrey spaces, Nakai and Sadasue \cite{NS17} for BLO
martingales, and \cite{JWZ24} for applications to stochastic
Burgers equations.

However, \eqref{eq:intro-doob-equivalence} does not hold when $p=1$.
Indeed, for the dyadic filtration on $[0,1)$ with the Lebesgue measure,
it follows from \cite[Theorem~7.2.4.1]{L93} that a nonnegative function
$f\in L^1$ satisfies $f^*\in L^1$ if and only if $f\log^+f\in L^1$, where
$\log^+s:=\max\{\log s,0\}$ for any $s\in(0,\infty)$ and $\log^+0:=0$.
Thus, there exists $f\in L^1$ such that $\|f^*\|_{L^1}=\infty$.
Moreover, if $\Omega:=[0,1)$ is equipped with the Lebesgue measure and
$\mathcal F_k:=\mathcal F$ for any $k\in\mathbb Z_+$, then $f^*=|f|$ for
any $f\in L^1$, while it is well known that $\|\cdot\|_{L^{1,\infty}}$ is
not equivalent to $\|\cdot\|_{L^1}$. In other words, when $p=1$,
$\|f\|_{L^1}$ is in general equivalent to neither $\|f^*\|_{L^1}$ nor
$\|f^*\|_{L^{1,\infty}}$.
Therefore, a natural \emph{question} is:
\begin{quote}
\emph{Is there a maximal operator such that an equivalence similar to
\eqref{eq:intro-doob-equivalence}, including the endpoint case
$p=1$, holds?}
\end{quote}
Here, the case $p=1$ is called the \emph{endpoint case} because we need
$f\in L^1$ to guarantee that $\{\mathbb E_kf\}_{k\in\mathbb Z_+}$
and hence $f^*$ are well defined.

In this article, we give an affirmative answer to this question. Our idea
is \emph{lifting}. Precisely, instead of taking the supremum over all
$k\in\mathbb Z_+$ as in the definition of $f^*$, for any given size
parameter $\theta\in(0,\infty)$ we take the supremum only over those
$k\in\mathbb Z_+$ determined by $\theta$ and a new lifting variable
$t\in(0,\infty)$, which leads to the introduction of the
following lifted Doob maximal operators mapping functions
on $\Omega$ to functions on $\Omega\times(0,\infty)$.

\begin{definition}\label{df:lifted-doob}
Let $\theta\in(0,\infty)$. The \emph{lifted Doob maximal operator}
$\mathcal M_\theta$ is defined by setting, for any
$f\in L^1$ and $(x,t)\in\Omega\times(0,\infty)$,
\begin{align*}
\mathcal M_\theta(f)(x,t)
:=\sup_{\genfrac{}{}{0pt}{}{k\in\mathbb Z_+}
{2^k\in[\frac\theta t,\frac{2\theta}{t})}}
\left|\mathbb E_kf(x)\right|,
\end{align*}
where the supremum of an empty family of nonnegative numbers is
always taken to be zero. For any martingale
$f:=\{f_k\}_{k\in\mathbb Z_+}$, $\mathcal M_\theta(f)$ is defined in
the same way with $\mathbb E_kf$ replaced by $f_k$.
\end{definition}

From Definition \ref{df:lifted-doob}, we deduce that, for any $f\in L^1$
and $x\in\Omega$, $\mathcal M_\theta(f)(x,t)=0$ for any $t\in[2\theta,\infty)$,
\begin{align}\label{eq:intro-level}
\mathcal M_\theta(f)(x,t)=\left|\mathbb E_kf(x)\right|
\ \mathrm{for\ any}\ t\in\left[\theta2^{-k},\theta2^{1-k}\right)
\ \mathrm{and}\ \ k\in\mathbb Z_+,
\end{align}
and
\begin{align}\label{eq:intro-level2}
\sup_{t\in(0,\infty)}\mathcal M_\theta(f)(x,t)=f^*(x).
\end{align}
Note that, for any $t\in(0,\infty)$, the interval $[\frac\theta t,\frac{2\theta}t)$
contains exactly one integer power of $2$, and hence the supremum in
Definition \ref{df:lifted-doob} is taken over at most one $k$. We still
call $\mathcal M_\theta$ a \emph{maximal operator} because, by
\eqref{eq:intro-level2}, the supremum of $\mathcal M_\theta(f)(x,t)$ over
$t\in(0,\infty)$ is exactly $f^*(x)$.

The lifted Doob maximal operator is not strongly bounded with respect to
the measure $\frac{dt\,d\mathbb P}t$. Indeed, let
$\{\mathcal F_k\}_{k\in\mathbb Z_+}$ generate $\mathcal F$,
$p\in[1,\infty)$, $\theta\in(0,\infty)$, and $f\in L^p$. Using
\eqref{eq:intro-level}, Tonelli's theorem, and
$\int_{\theta2^{-k}}^{\theta2^{1-k}}\frac{dt}t=\log2$ for any
$k\in\mathbb Z_+$, we obtain
\begin{align*}
\int_\Omega\int_0^\infty\left[\mathcal M_\theta(f)(x,t)\right]^p\,
\frac{dt\,d\mathbb P(x)}t
=\log2\sum_{k\in\mathbb Z_+}\left\|\mathbb E_kf\right\|_{L^p}^p,
\end{align*}
which, together with
$\liminf_{k\to\infty}\|\mathbb E_kf\|_{L^p}\geq\|f\|_{L^p}$,
implies that the left-hand side is finite if and only if $f=0$ almost
everywhere.

It is then natural to consider the weak boundedness of $\mathcal M_\theta$. If we still use the
measure $\frac{dt\,d\mathbb P}t$, then, by Proposition
\ref{prop:zero-obstruction} below, for any $f\in L^p$ which is not zero
almost everywhere,
\begin{align*}
\sup_{\lambda\in(0,\infty)}\lambda^p
\underset{\mathcal M_\theta(f)(x,t)>\lambda}
{\int_\Omega\int_0^\infty}
\frac{dt\,d\mathbb P(x)}t=\infty,
\end{align*}
here and thereafter, a condition written below an iterated integral
means to restrict the inner integral to this condition.
The above supremum is infinite because the singularity of $\frac1t$
at $t=0$ is too strong. To balance this singularity
between $\mathcal M_\theta(f)$ and the measure, we decompose
$\frac{dt}t=\frac1{t^{\gamma}}\frac{dt}{t^{1-\gamma}}$ with $\gamma\in\mathbb R$.
This decomposition does not change the strong norm because
\begin{align*}
\int_\Omega\int_0^\infty\left[\mathcal M_\theta(f)(x,t)\right]^p\,
\frac{dt\,d\mathbb P(x)}t
=\int_\Omega\int_0^\infty
\left[\frac{\mathcal M_\theta(f)(x,t)}{t^{\gamma/p}}\right]^p
\frac{dt\,d\mathbb P(x)}{t^{1-\gamma}},
\end{align*}
but it changes the weak norm, which leads us to consider the following
weighted weak quasinorm of $\mathcal M_\theta(f)$.
For any $\gamma\in\mathbb R$, let the \emph{notation} $\mu_\gamma$ denote the measure on
$\Omega\times(0,\infty)$ defined by
$d\mu_\gamma(x,t):=\frac{dt\,d\mathbb P(x)}{t^{1-\gamma}}$. For any
$p\in(0,\infty)$, the \emph{weak Lebesgue space}
$L^{p,\infty}(\mu_\gamma)$ is defined to be the set of all measurable
functions $F$ on $\Omega\times(0,\infty)$ such that
\begin{align*}
\|F\|_{L^{p,\infty}(\mu_\gamma)}
:=\sup_{\lambda\in(0,\infty)}\lambda
\left[\mu_\gamma\left(\left\{(x,t)\in\Omega\times(0,\infty):\
|F(x,t)|>\lambda\right\}\right)\right]^{\frac1p}<\infty.
\end{align*}
From this and Tonelli's theorem, we infer that, for any $p\in(0,\infty)$,
$\gamma\in\mathbb R$, $\theta\in(0,\infty)$, and $f\in L^1$,
\begin{align}\label{eq:intro-abbreviation}
\left\|\frac{\mathcal M_\theta(f)}{t^{\gamma/p}}\right\|_
{L^{p,\infty}(\mu_\gamma)}^p
&=\sup_{\lambda\in(0,\infty)}\lambda^p\int_\Omega
\left[\int_{\{t\in(0,\infty):\ \frac{\mathcal M_\theta(f)(x,t)}{t^{\gamma/p}}
>\lambda\}}\,\frac{dt}{t^{1-\gamma}}\right]d\mathbb P(x)\notag\\
&=:\sup_{\lambda\in(0,\infty)}\lambda^p
\underset{\frac{\mathcal M_\theta(f)(x,t)}{t^{\gamma/p}}>\lambda}
{\int_\Omega\int_0^\infty}
\frac{dt\,d\mathbb P(x)}{t^{1-\gamma}}.
\end{align}
When $\gamma\in\mathbb R\setminus\{0\}$, the measure $\mu_\gamma$ and the factor
$t^{-\frac\gamma p}$ recover the $L^p$ norm. Indeed, for
any $p\in(0,\infty)$, $\gamma\in\mathbb R\setminus\{0\}$, any measurable
function $g$ on $\Omega$, and any $\lambda\in(0,\infty)$, Tonelli's theorem
yields
\begin{align}\label{eq:intro-weak-identity}
\lambda^p
\underset{\frac{|g(x)|}{t^{\gamma/p}}>\lambda}
{\int_\Omega\int_0^\infty}
\frac{dt\,d\mathbb P(x)}{t^{1-\gamma}}
=\frac1{|\gamma|}\|g\|_{L^p}^p,
\end{align}
where both sides may be infinite. If $\{\mathcal F_k\}_{k\in\mathbb Z_+}$
generates $\mathcal F$, then, by \eqref{eq:intro-level},
$\mathcal M_\theta(f)(x,t)\to|f(x)|$ as $t\to0^+$ for almost every
$x\in\Omega$. Thus, it is \emph{natural} to ask for which $p$ and $\gamma$ the
quantity in \eqref{eq:intro-abbreviation} is equivalent to
$\|f\|_{L^p}^p$. We answer this question in Theorem \ref{thm:two-sided-main} below, where
we find the sharp ranges of $p$ and $\gamma$ and also determine the best
constants.

To state this main result, we need to recall the regularity of filtrations. For any
$R\in[1,\infty)$, a filtration $\{\mathcal F_k\}_{k\in\mathbb Z_+}$ is
said to be \emph{$R$-regular} if $\mathbb E_ng\leq R\,\mathbb E_{n-1}g$ almost
everywhere for any $n\in\mathbb N$ and $g\in L^1_+$, where
the \emph{notation $L^1_+$} denotes the set of all nonnegative functions in
$L^1$, and its \emph{optimal regularity constant} is defined as
$R_{\mathrm{opt}}:=\inf\{R\in[1,\infty):\ \{\mathcal F_k\}_{k\in\mathbb Z_+}
\ \text{is}\ R\text{-regular}\}$.
Our main result reads as follows, where
$C^{\mathrm{reg}}_{1,\gamma}(R_{\mathrm{opt}})$ is as in Subsection
\ref{sec:best-constants}.

\begin{theorem}\label{thm:two-sided-main}
Let $\{\mathcal F_k\}_{k\in\mathbb Z_+}$ be a filtration,
$p\in(0,\infty)$, and $\gamma\in\mathbb R\setminus\{0\}$. Then the
following statements hold.
\begin{enumerate}
\item[\textup{(i)}]
If $\{\mathcal F_k\}_{k\in\mathbb Z_+}$ generates $\mathcal F$, then,
for any $f\in L^1\cap L^p$,
\begin{align}\label{eq:main-lower}
\frac{1}{|\gamma|}\|f\|_{L^p}^p
\leq\sup_{\theta\in(0,\infty)}
\left\|\frac{\mathcal M_\theta(f)}{t^{\gamma/p}}\right\|_
{L^{p,\infty}(\mu_\gamma)}^p,
\end{align}
and the constant $\frac{1}{|\gamma|}$ in \eqref{eq:main-lower} is
optimal.

\item[\textup{(ii)}]
The estimate
\begin{align}\label{eq:main-upper}
\sup_{\theta\in(0,\infty)}
\left\|\frac{\mathcal M_\theta(f)}{t^{\gamma/p}}\right\|_
{L^{p,\infty}(\mu_\gamma)}^p
\leq C\|f\|_{L^p}^p,
\quad\forall\,f\in L^1\cap L^p,
\end{align}
holds with some $C\in(0,\infty)$ uniformly over all probability
spaces and
filtrations if and only if $p\in(1,\infty)$ and $\gamma\in\mathbb R\setminus\{0\}$,
or $p=1$ and $\gamma\in(0,\infty)$. Moreover, the best uniform constant $C$ in
\eqref{eq:main-upper} is $C_{p,\gamma}$, where
\begin{align*}
C_{p,\gamma}:=\begin{cases}
\displaystyle\frac1\gamma&\text{if }p\in[1,\infty)\text{ and }\gamma\in(0,\infty),\\
\displaystyle\frac{B_{p,\gamma}}{-\gamma}&\text{if }p\in(1,\infty)
\text{ and }\gamma\in(-\infty,0),
\end{cases}
\end{align*}
and where $B_{p,\gamma}$ is as in \eqref{eq:optimal-negative-B}.

\item[\textup{(iii)}]
If $p=1$, $R_{\mathrm{opt}}\in[1,\infty)$, and
\begin{align}\label{eq:negative-range}
\gamma\in\left(-\infty,-\log_2R_{\mathrm{opt}}\right),
\end{align}
then, for any $f\in L^1$,
\begin{align}\label{eq:main-regular}
\sup_{\theta\in(0,\infty)}
\left\|\frac{\mathcal M_\theta(f)}{t^{\gamma}}\right\|_
{L^{1,\infty}(\mu_\gamma)}
\leq C^{\mathrm{reg}}_{1,\gamma}(R_{\mathrm{opt}})\|f\|_{L^1}
\end{align}
and both the range \eqref{eq:negative-range} and the constant
$C^{\mathrm{reg}}_{1,\gamma}(R_{\mathrm{opt}})$ in
\eqref{eq:main-regular} are sharp over all probability
spaces and $R_{\mathrm{opt}}$-regular filtrations.
\end{enumerate}
\end{theorem}

\begin{remark}
On Theorem \ref{thm:two-sided-main}, we have the following observations.
\begin{enumerate}
\item[\textup{(i)}]
When $\gamma=0$ and $\{\mathcal F_k\}_{k\in\mathbb Z_+}$
generates $\mathcal F$, the right-hand side of \eqref{eq:main-lower} is
infinite for any nonzero $f\in L^1\cap L^p$ (see Proposition \ref{prop:zero-obstruction}), and
hence the restriction $\gamma\neq0$ is necessary.

\item[\textup{(ii)}]
When $p\in[1,\infty)$ and $\gamma\in(0,\infty)$, the constant
$\frac1{|\gamma|}$ in \eqref{eq:main-lower} equals the best constant
$C_{p,\gamma}=\frac1\gamma$ in \eqref{eq:main-upper}. Moreover, if
$\{\mathcal F_k\}_{k\in\mathbb Z_+}$ generates $\mathcal F$, then,
for any $\theta\in(0,\infty)$ and $f\in L^p$,
\begin{align*}
\left\|\frac{\mathcal M_\theta(f)}{t^{\gamma/p}}\right\|_
{L^{p,\infty}(\mu_\gamma)}^p=\frac1\gamma\|f\|_{L^p}^p.
\end{align*}

\item[\textup{(iii)}]
When $p=\infty$ and $\{\mathcal F_k\}_{k\in\mathbb Z_+}$ generates
$\mathcal F$, using \eqref{eq:intro-level}, the martingale convergence
theorem, and
$\|\mathbb E_kf\|_{L^\infty}\leq\|f\|_{L^\infty}$ for any
$k\in\mathbb Z_+$, we find that, for any $\theta\in(0,\infty)$,
$\gamma\in\mathbb R$, and $f\in L^\infty$,
\begin{align*}
\left\|\mathcal M_\theta(f)\right\|_{L^\infty(\mu_\gamma)}
=\sup_{k\in\mathbb Z_+}\left\|\mathbb E_kf\right\|_{L^\infty}
=\|f\|_{L^\infty}.
\end{align*}
\end{enumerate}
\end{remark}

The key difficulty appearing in the proof of Theorem \ref{thm:two-sided-main} is to
determine the best upper constants. Since
$\mathcal M_\theta(f)(x,t)=|\mathbb E_kf(x)|$ for any
$t\in[\theta2^{-k},\theta2^{1-k})$, we can compute the integral over
each such interval exactly. For $p\in(1,\infty)$ and
$\gamma\in(-\infty,0)$, inspired by \cite{BN14,O13}, we construct a concave
function $W$ on $[0,\infty)$ such that, for any $s\in[0,\infty)$,
\begin{align*}
-B_{p,\gamma}s^p\leq W(s)\leq0
\ \ \mathrm{and}\ \
W(s)\geq\left(\min\left\{s^p,1\right\}-2^\gamma\right)_+
+2^{-\gamma}W\left(2^{\frac\gamma p}s\right).
\end{align*}
The second estimate and the conditional Jensen inequality allow us to
control the sum over all levels of the filtration, while the first one
yields the constant $B_{p,\gamma}$, whose optimality is then proved by
constructing explicit martingales.
For $p=1$, $R\in[2,\infty)$, and $\gamma\in(-\infty,-\log_2R)$, the
$R$-regularity reduces the problem to
an estimate for nonnegative sequences $\{y_k\}_{k\in\mathbb Z_+}$
satisfying $y_{k+1}\leq R2^\gamma y_k$ for any $k\in\mathbb Z_+$,
and the Bernoulli filtrations show that both the
constant and the range of $\gamma$ are sharp. For a given
filtration, we compare the weak-type estimate with the estimate
\begin{align*}
\lambda\sum_{k=0}^N\frac1{2^{k\gamma}}\mathbb P\left(\left\{\frac{\mathbb E_kf}{2^{-k\gamma}}
>\lambda\right\}\right)\leq c\|f\|_{L^1},
\quad\forall\,f\in L^1_+,\ \lambda\in(0,\infty),\
N\in\mathbb Z_+,
\end{align*}
and we use the optimal stopping method in \cite{Snell52} to express the
best constant $c$ via stopping times.

We next explain the advantage of $\mathcal M_\theta$ over the Doob maximal
operator. Let $\{\mathcal F_k\}_{k\in\mathbb Z_+}$ generate $\mathcal F$. By
Theorem \ref{thm:two-sided-main}, for $p\in(1,\infty)$ and
$\gamma\in\mathbb R\setminus\{0\}$, or for $p=1$ and $\gamma\in(0,\infty)$,
and for any $f\in L^p$,
\begin{align}\label{eq:intro-equivalence}
\sup_{\theta\in(0,\infty)}
\left\|\frac{\mathcal M_\theta(f)}{t^{\gamma/p}}\right\|_
{L^{p,\infty}(\mu_\gamma)}^p
\sim\|f\|_{L^p}^p,
\end{align}
where the positive equivalence constants depend only on $p$ and $\gamma$.
Thus, \eqref{eq:intro-equivalence} serves as a \emph{natural substitute} for
\eqref{eq:intro-doob-equivalence}, which, more importantly, remains valid even at the
endpoint case $p=1$. On the other hand, using \eqref{eq:intro-level2}, we find that, for any
$\theta\in(0,\infty)$ and $(x,t)\in\Omega\times(0,\infty)$,
$\mathcal M_\theta(f)(x,t)\leq f^*(x)$ and, by
\eqref{eq:intro-weak-identity} with $g:=f^*$,
\begin{align*}
\left\|\frac{f^*}{t^{\gamma/p}}\right\|_{L^{p,\infty}(\mu_\gamma)}^p
=\frac1{|\gamma|}\left\|f^*\right\|_{L^p}^p.
\end{align*}
From this and the fact that $\|f^*\|_{L^1}$ may be infinite for some
$f\in L^1$, it follows that
\eqref{eq:intro-equivalence} with $p=1$ fails if $\mathcal M_\theta(f)$ is
replaced by $f^*$.
Thus, when $p=1$, $f^*$ is too large to recover $\|f\|_{L^1}$,
while, by means of the lifting variable $t$ and the weak quasinorm,
$\mathcal M_\theta(f)$ can capture those information on
$\{\mathbb E_kf\}_{k\in\mathbb Z_+}$ which is lost in
$f^*=\sup_{k\in\mathbb Z_+}|\mathbb E_kf|$.

As applications of Theorem \ref{thm:two-sided-main}, we first establish
the weak-type characterization of
martingale Hardy spaces via truncated martingale transforms. Precisely,
for any $p\in(0,\infty)$ and $\gamma\in\mathbb R\setminus\{0\}$, we
characterize the martingale Hardy space $H^p$ without assuming
the regularity of filtrations (see Theorem
\ref{thm:hardy-characterization}), while the known characterizations of
the Hardy space on $\mathbb R^d$ via truncated Riesz transforms in
\cite[Theorem~5.1]{DaiLYYZ2026} and \cite[Theorem~6.1]{GYYZ2026} are
established only for $p=1$. We also prove that the range
$\gamma\in\mathbb R\setminus\{0\}$ is sharp (see Theorem
\ref{thm:hardy-range}). Moreover, we obtain two-sided estimates for
truncated predictable martingale transforms, in which the lower
estimate holds with the best constant $\frac1{|\gamma|}$ (see
Proposition \ref{prop:truncated-transform}).

We further apply our main results to the generator $-\mathcal N$ of the
semigroup $\{P_t\}_{t\in[0,\infty)}$ defined by martingale differences
(see Section \ref{sec:generators}). Let
$\{\mathcal F_k\}_{k\in\mathbb Z_+}$ generate $\mathcal F$,
$p\in[1,\infty)$, and $\gamma\in\mathbb R\setminus\{0\}$. We show that,
for any $f$ in the domain of $\mathcal N$ on $L^p$,
\begin{align*}
\frac1{|\gamma|}\|\mathcal Nf\|_{L^p}^p
\leq\left\|\frac{P_tf-f}{t^{1+\gamma/p}}\right\|_
{L^{p,\infty}(\mu_\gamma)}^p
\leq C\|\mathcal Nf\|_{L^p}^p,
\end{align*}
where the constant $\frac1{|\gamma|}$ is the best and the second
inequality holds with some $C\in(0,\infty)$ uniformly over all generating
filtrations if and only if either $p\in(1,\infty)$ or
$\gamma\in(0,\infty)$ (see Theorem
\ref{thm:generator-characterization} and Corollary
\ref{cor:generator-ranges}). Moreover, the best uniform constant $C$
equals $\frac1{|\gamma|}$ if and only if $p\in [1,\infty)$
and $\gamma\in(0,\infty)$, or
$p\in(1,\infty)$ and $\gamma\in(-\infty,-\frac p{p-1}]$ (see Proposition
\ref{prop:semigroup-exact-norm}). In both applications, the weak-type
quasinorms cannot be replaced by the corresponding strong-type ones (see
Propositions \ref{prop:hardy-strong} and \ref{prop:generator-strong}).

Note that weighted weak-type quasinorms analogous to \eqref{eq:intro-abbreviation}
have already been studied on $\mathbb R^d$ with $d\in\mathbb N$. It is well
known that the Gagliardo seminorm does not recover the first-order Sobolev
seminorm at the endpoint case of the smoothness exponent; see, for example,
\cite{Brezis02}. To remedy this defect, Brezis et al.\ \cite{BSY2021}
replaced the strong $L^p$ norm in the Gagliardo seminorm by the weak $L^p$
norm and established an equivalence with the first-order Sobolev seminorm
for any $p\in[1,\infty)$; see also \cite{BSSVY22} for further developments.
For $\gamma\in(0,\infty)$, Dom\'inguez and Milman
\cite[Theorem~1.1]{DM2022} established weak-type estimates for
one-parameter families of operators with respect to the measure
$\frac{dt}{t^{1-\gamma}}$ and the normalization $\frac1{t^{\gamma /p}}$.
Dai et al.\ \cite[Theorems~1.1 and~2.3]{DaiLYYZ2026} introduced the
lifted Hardy--Littlewood maximal operators, used the same measure and
normalization, and obtained the sharp ranges of indices on $\mathbb R^d$
and the two-sided estimates on spaces of homogeneous type. We refer to \cite{DLYYZ2026b,GYYZ2026,YYZ2026} for
some further developments, including weighted estimates,
lifted sharp maximal functions on complete Poincar\'e spaces,
and lifted rough maximal operators.

We next compare Theorem \ref{thm:two-sided-main} with these aforementioned results on
$\mathbb R^d$. For any $d\in\mathbb N$, the dyadic filtration on
$[0,1)^d$ with the Lebesgue measure satisfies $R_{\mathrm{opt}}=2^d$.
When $p=1$ and $\gamma\in(-\infty,0)$, the upper estimate
\eqref{eq:main-upper} holds on this filtration with a finite constant
if and only if $\gamma\in(-\infty,-d)$ (see Theorem
\ref{thm:sharp-necessity} with $m=2$). The range $(-\infty,-d)$ is also
the sharp range for the lifted Hardy--Littlewood maximal operators on $\mathbb R^d$
in \cite[Theorem~1.1]{DaiLYYZ2026}. Compared with
\cite{DaiLYYZ2026}, the results of this article have the following two
new features.
\begin{enumerate}
\item[\textup{(i)}]
While \cite{DaiLYYZ2026} establishes the sharp ranges of
indices in the Euclidean setting, Theorem \ref{thm:two-sided-main}
determines both the sharp ranges of indices and the best constants
$\frac1{|\gamma|}$, $C_{p,\gamma}$, and
$C^{\mathrm{reg}}_{1,\gamma}(R_{\mathrm{opt}})$ in the martingale
setting. In particular, for $d\in\mathbb N$, $p=1$, and
$\gamma\in(-\infty,-d)$, the best upper constant on the
dyadic filtration on $[0,1)^d$ is $C^{\mathrm{reg}}_{1,\gamma}(2^d)$
[see Theorem \ref{thm:sharp-necessity}\textup{(i)} with $m=2$].

\item[\textup{(ii)}]
For $p=1$ and $\gamma\in(-\infty,0)$, the endpoint
$-\log_2R_{\mathrm{opt}}$ of the sharp range on Bernoulli filtrations
can be any number in $(-\infty,-1]$ (see Proposition
\ref{prop:bernoulli-all-R}), rather than being determined by the
dimension $d$. Moreover, on a given
filtration, $R_{\mathrm{opt}}$ alone does not determine the set of
$\gamma\in(-\infty,0)$ for which the upper estimate
\eqref{eq:main-upper} holds with a finite constant [see Remark
\ref{re:finite-level-examples}\textup{(i)}]. Theorem
\ref{thm:fixed-filtration-criterion} gives a necessary and sufficient
condition for \eqref{eq:main-regular}, with
$C^{\mathrm{reg}}_{1,\gamma}(R_{\mathrm{opt}})$ replaced by some
$C\in(0,\infty)$, via stopping times without assuming
that the filtration is regular.
\end{enumerate}

The remainder of this article is organized as follows.
In Section \ref{sec:non-endpoint}, we establish the upper and the lower
estimates for martingales, determine the best constants in
\eqref{eq:main-upper} when $p\in[1,\infty)$ and $\gamma\in(0,\infty)$, or when
$p\in(1,\infty)$ and $\gamma\in(-\infty,0)$, and prove that
\eqref{eq:main-upper} fails when $p\in(0,1)$ or $\gamma=0$.
In Section \ref{sec:endpoint}, for any $R\in[1,\infty)$ and
$\gamma\in(-\infty,0)$, we determine $C^{\mathrm{reg}}_{1,\gamma}(R)$,
the best constant in \eqref{eq:main-regular} with $R_{\mathrm{opt}}$
replaced by $R$ over all probability spaces and their
$R$-regular filtrations, show that the range
\eqref{eq:negative-range} is sharp, and complete the proof of Theorem
\ref{thm:two-sided-main}. In Section \ref{sec:nonregular},
for $p=1$ and $\gamma\in(-\infty,0)$,
we characterize, via stopping times, the filtrations on which the upper
weak-type estimate for the lifted Doob maximal operators holds, and
construct nonregular filtrations to prove that the regularity is not
necessary for this estimate. In Section \ref{sec:hardy}, we apply
the weak-type estimates to martingale Hardy spaces and predictable
martingale transforms. Finally, in Section \ref{sec:generators},
we apply the main results to the generator of a semigroup defined
by martingale differences.

We end this introduction with some notational conventions.
Let $\mathbb N:=\{1,2,\ldots\}$, $\mathbb Z_+:=\mathbb N\cup\{0\}$,
and $\mathbb Z$ denote the set of all integers.
We use $C$ to denote a positive constant which is independent
of the main parameters involved, but may vary from line to line.
For any nonnegative quantities $F$ and $G$, we write $F\lesssim G$
or $G\gtrsim F$ if $F\leq CG$ for some such constant $C$.
If both $F\lesssim G$ and $G\lesssim F$ hold, we write $F\sim G$.
For any measurable set $E$, we denote by $\mathbf1_E$ its characteristic
function.
For any $a\in\mathbb R$, let $a_+:=\max\{a,0\}$ and $\lfloor a\rfloor$
denote the largest integer not greater than $a$.
We always let $\inf\emptyset:=\infty$, and the sum over the empty set is
taken to be zero.
For any nonnegative or integrable function $h$ on $\Omega$, let
$\mathbb Eh:=\int_\Omega h\,d\mathbb P$.
For any $p\in(0,\infty)$ and any measurable function $h$ on $\Omega$, let
$\|h\|_{L^p}:=[\int_\Omega|h|^p\,d\mathbb P]^{\frac1p}
\in[0,\infty]$.
For any sub-$\sigma$-algebra $\mathcal G$ of $\mathcal F$, the
\emph{completion} of $\mathcal G$ means the $\sigma$-algebra generated
by both $\mathcal G$ and all the $\mathbb P$-null sets in $\mathcal F$; all
the filtrations constructed in this article are completed in this
sense.
For any $k\in\mathbb Z_+$, let
\begin{align}\label{eq:level-interval}
I_k:=\left[2^{-k},2^{1-k}\right).
\end{align}
Measurable functions are allowed to be complex-valued. Since
conditional expectations are determined up to null sets, all the
equalities and the inequalities involving conditional expectations are
understood to hold almost everywhere on $\Omega$.

\section{Basic Estimates and Best Constants}\label{sec:non-endpoint}

In this section, we establish the basic estimates for the lifted Doob
maximal operators and determine the best constants in
\eqref{eq:main-upper}. We first show the upper and the lower estimates for
martingales in Subsection \ref{sub:2-1}, which give the best constant when
$p\in[1,\infty)$ and $\gamma\in(0,\infty)$. We then find the best constant
when $p\in(1,\infty)$ and $\gamma\in(-\infty,0)$ in Subsection
\ref{sub:2-2}. Finally, we prove that \eqref{eq:main-upper} fails with any
$C\in(0,\infty)$ when $p\in(0,1)$ in Subsection \ref{sub:2-3} and when
$\gamma=0$ in Subsection \ref{sub:2-4}, where we also show that the
corresponding strong-type estimate fails for any $p\in(0,\infty)$ and
$\gamma\in\mathbb R$.

\subsection{Upper and Lower Estimates for Martingales}\label{sub:2-1}

We first prove that the left-hand side of \eqref{eq:intro-abbreviation}
is independent of $\theta$.

\begin{lemma}\label{lem:theta-independence}
Let $p\in(0,\infty)$, $\gamma\in\mathbb R$, and $\theta\in(0,\infty)$.
Then, for any martingale $f:=\{f_k\}_{k\in\mathbb Z_+}$,
\begin{align*}
\left\|\frac{\mathcal M_\theta(f)}{t^{\gamma/p}}\right\|_
{L^{p,\infty}(\mu_\gamma)}
=\left\|\frac{\mathcal M_1(f)}{t^{\gamma/p}}\right\|_
{L^{p,\infty}(\mu_\gamma)}.
\end{align*}
\end{lemma}

\begin{proof}
By Definition \ref{df:lifted-doob}, we conclude that
\begin{align}\label{eq:dilation-identity}
\mathcal M_\theta(f)(x,\theta s)=\mathcal M_1(f)(x,s),
\quad\forall\,(x,s)\in\Omega\times(0,\infty).
\end{align}
From \eqref{eq:dilation-identity} and the change of variables
$t=\theta s$, we deduce that, for any $\lambda\in(0,\infty)$,
\begin{align*}
\lambda^p
\underset{\frac{\mathcal M_\theta(f)(x,t)}{t^{\gamma/p}}>\lambda}
{\int_\Omega\int_0^\infty}
\frac{dt\,d\mathbb P(x)}{t^{1-\gamma}}
=\left(\lambda\theta^{\frac\gamma p}\right)^p
\underset{\frac{\mathcal M_1(f)(x,s)}{s^{\gamma/p}}>\lambda\theta^{\frac\gamma p}}
{\int_\Omega\int_0^\infty}
\frac{ds\,d\mathbb P(x)}{s^{1-\gamma}}.
\end{align*}
Taking the supremum over $\lambda\in(0,\infty)$ on both sides of this
identity, noting that $\{\lambda\theta^{\frac\gamma p}:\
\lambda\in(0,\infty)\}=(0,\infty)$, and using
\eqref{eq:intro-abbreviation}, we obtain the desired identity. This
completes the proof of Lemma \ref{lem:theta-independence}.
\end{proof}

For any martingale $f:=\{f_k\}_{k\in\mathbb Z_+}$, let
$f^*(x):=\sup_{k\in\mathbb Z_+}|f_k(x)|$ for any $x\in\Omega$.
We next establish the sharp upper estimate via $f^*$.

\begin{theorem}\label{thm:p-small}
Let $p\in(0,\infty)$ and $\gamma\in\mathbb R\setminus\{0\}$. Then, for
any martingale $f:=\{f_k\}_{k\in\mathbb Z_+}$,
\begin{align}\label{eq:p-small}
\sup_{\theta\in(0,\infty)}
\left\|\frac{\mathcal M_\theta(f)}{t^{\gamma/p}}\right\|_
{L^{p,\infty}(\mu_\gamma)}^p
\leq\frac1{|\gamma|}\left\|f^*\right\|_{L^p}^p.
\end{align}
Moreover, the constant $\frac1{|\gamma|}$ in \eqref{eq:p-small} is
optimal.
\end{theorem}

\begin{proof}
By Lemma \ref{lem:theta-independence}, we infer that it suffices to consider $\theta=1$.
Using \eqref{eq:intro-level2}, we find that $\mathcal M_1(f)(x,t)\leq f^*(x)$
for any $(x,t)\in\Omega\times(0,\infty)$. From this inequality,
Tonelli's theorem, and the change of variables $s=\lambda^pt^\gamma$,
it follows that, for any $\lambda\in(0,\infty)$,
\begin{align*}
\lambda^p
\underset{\frac{\mathcal M_1(f)(x,t)}{t^{\gamma/p}}>\lambda}
{\int_\Omega\int_0^\infty}
\frac{dt\,d\mathbb P(x)}{t^{1-\gamma}}
&\leq\lambda^p
\underset{\frac{f^*(x)}{t^{\gamma/p}}>\lambda}
{\int_\Omega\int_0^\infty}
\frac{dt\,d\mathbb P(x)}{t^{1-\gamma}}\\
&=\frac1{|\gamma|}\int_\Omega\int_0^{[f^*(x)]^p}ds\,d\mathbb P(x)
=\frac1{|\gamma|}\left\|f^*\right\|_{L^p}^p.
\end{align*}
Taking the supremum over $\lambda\in(0,\infty)$, we obtain
\eqref{eq:p-small}.

To show the optimality, let $f_k:=1$ for any $k\in\mathbb Z_+$. Then
$\|f^*\|_{L^p}=1$ and $\mathcal M_1(f)(x,t)=\mathbf 1_{(0,2)}(t)$ for any
$(x,t)\in\Omega\times(0,\infty)$. Using the change of variables
$s=\lambda^pt^\gamma$ again, we find that, for any
$\lambda\in(0,\infty)$,
\begin{align*}
\lambda^p
\underset{\frac{\mathbf 1_{(0,2)}(t)}{t^{\gamma/p}}>\lambda}
{\int_\Omega\int_0^\infty}
\frac{dt\,d\mathbb P(x)}{t^{1-\gamma}}
=\frac1{|\gamma|}
\begin{cases}
\min\{1,\lambda^p2^\gamma\}&\text{if }\gamma\in(0,\infty),\\
(1-\lambda^p2^\gamma)_+&\text{if }\gamma\in(-\infty,0),
\end{cases}
\end{align*}
whose supremum over $\lambda\in(0,\infty)$ is $\frac1{|\gamma|}$.
Thus, the equality in \eqref{eq:p-small} holds for this $f$, which
proves the optimality. This completes the proof of Theorem
\ref{thm:p-small}.
\end{proof}

For the lower estimate, we need the following lemma, whose proof is
adapted from that of \cite[Lemma~3.3]{DaiLYYZ2026}.

\begin{lemma}\label{lem:continuous-reverse}
Let $p\in(0,\infty)$, $\gamma\in\mathbb R\setminus\{0\}$, and
$\{G_t\}_{t\in(0,\infty)}$ be complex-valued functions on $\Omega$ such
that $(x,t)\mapsto G_t(x)$ is measurable on $\Omega\times(0,\infty)$.
If $G_t\to g$ almost everywhere on $\Omega$ or in $L^p$ as
$t\to0^+$, then
\begin{align}\label{eq:continuous-reverse}
\left\|\frac{G_t}{t^{\gamma/p}}\right\|_{L^{p,\infty}(\mu_\gamma)}^p
\geq\frac1{|\gamma|}\|g\|_{L^p}^p,
\end{align}
where the right-hand side is allowed to be infinite.
\end{lemma}

\begin{proof}
For any $\lambda\in(0,\infty)$, from the change of variables
$t=\lambda^{-\frac p\gamma}s$, we deduce that
\begin{align}\label{eq:continuous-reverse-dilated}
\lambda^p
\underset{\frac{|G_t(x)|}{t^{\gamma/p}}>\lambda}
{\int_\Omega\int_0^\infty}
\frac{dt\,d\mathbb P(x)}{t^{1-\gamma}}
=\underset{\frac{|G_{\lambda^{-p/\gamma}s}(x)|}{s^{\gamma/p}}>1}
{\int_\Omega\int_0^\infty}
\frac{ds\,d\mathbb P(x)}{s^{1-\gamma}}.
\end{align}
We let $\lambda\to\infty$ when $\gamma\in(0,\infty)$ and
$\lambda\to0^+$ when $\gamma\in(-\infty,0)$; in both cases,
$\lambda^{-\frac p\gamma}s\to0$ for any $s\in(0,\infty)$. If
$G_t\to g$ almost everywhere on $\Omega$ as $t\to0^+$, then, by
\eqref{eq:continuous-reverse-dilated}, Fatou's lemma, and
\eqref{eq:intro-weak-identity} with $\lambda=1$, we obtain
\begin{align*}
\left\|\frac{G_t}{t^{\gamma/p}}\right\|_{L^{p,\infty}(\mu_\gamma)}^p
\geq\underset{\frac{|g(x)|}{s^{\gamma/p}}>1}
{\int_\Omega\int_0^\infty}
\frac{ds\,d\mathbb P(x)}{s^{1-\gamma}}
=\frac1{|\gamma|}\|g\|_{L^p}^p.
\end{align*}

It remains to consider the case where $G_t\to g$ in $L^p$ as
$t\to0^+$. Choose $\{\lambda_n\}_{n\in\mathbb N}\subset(0,\infty)$ such
that $\lambda_n\to\infty$ if $\gamma\in(0,\infty)$ and
$\lambda_n\to0^+$ if $\gamma\in(-\infty,0)$, and let
$\varepsilon_n:=\lambda_n^{-\frac p\gamma}$ for any $n\in\mathbb N$.
Then $\varepsilon_n\to0$ as $n\to\infty$. For any
$[a,b]\subset(0,\infty)$ and $s\in[a,b]$, we have
\begin{align*}
\left\|G_{\varepsilon_ns}-g\right\|_{L^p}
\leq\sup_{r\in(0,\varepsilon_nb]}\left\|G_r-g\right\|_{L^p}
\to0
\end{align*}
as $n\to\infty$, and hence
$\int_a^b\|G_{\varepsilon_ns}-g\|_{L^p}^p\,ds\to0$ as $n\to\infty$. Passing to a diagonal
subsequence, we find that $G_{\varepsilon_ns}(x)\to g(x)$ for almost
every $(x,s)\in\Omega\times(0,\infty)$. Applying Fatou's lemma to the
right-hand side of \eqref{eq:continuous-reverse-dilated} with
$\lambda=\lambda_n$ along this subsequence, we obtain
\eqref{eq:continuous-reverse}. This completes the proof of Lemma
\ref{lem:continuous-reverse}.
\end{proof}

From Definition \ref{df:lifted-doob} and \eqref{eq:level-interval}, we
infer that, for any martingale $f:=\{f_k\}_{k\in\mathbb Z_+}$,
$k\in\mathbb Z_+$, $t\in I_k$, and $x\in\Omega$,
\begin{align}\label{eq:localization}
\mathcal M_1(f)(x,t)=\left|f_k(x)\right|.
\end{align}
Moreover, a direct calculation gives, for any $k\in\mathbb Z_+$,
\begin{align}\label{eq:interval-mass}
\int_{I_k}\frac{dt}{t^{1-\gamma}}=\frac{2^\gamma-1}{\gamma}\frac1{2^{k\gamma}}
\ \text{if}\ \gamma\in\mathbb R\setminus\{0\}
\ \ \mathrm{and}\ \
\int_{I_k}\frac{dt}{t}=\log2.
\end{align}

Combining Theorem \ref{thm:p-small} and Lemma
\ref{lem:continuous-reverse}, we obtain the following two-sided estimate.

\begin{corollary}\label{cor:two-sided-all-p}
Let $p\in(0,\infty)$, $\gamma\in\mathbb R\setminus\{0\}$,
$\theta\in(0,\infty)$, and $f:=\{f_k\}_{k\in\mathbb Z_+}$ be a
martingale converging almost everywhere to a finite measurable function
$f_\infty$. Then
\begin{align}\label{eq:two-sided-all-p}
\frac1{|\gamma|}\|f_\infty\|_{L^p}^p
\leq\left\|\frac{\mathcal M_\theta(f)}{t^{\gamma/p}}\right\|_
{L^{p,\infty}(\mu_\gamma)}^p
\leq\frac1{|\gamma|}\left\|f^*\right\|_{L^p}^p.
\end{align}
Moreover, both constants $\frac1{|\gamma|}$ in
\eqref{eq:two-sided-all-p} are optimal.
\end{corollary}

\begin{proof}
The second inequality in \eqref{eq:two-sided-all-p} and its optimality
follow from Theorem \ref{thm:p-small}. Using Lemma \ref{lem:theta-independence}, to
show the first inequality, we may assume that $\theta=1$. For any
$t\in(0,\infty)$, let $G_t:=f_k$ if $t\in I_k$ for some
$k\in\mathbb Z_+$, and $G_t:=0$ if $t\in[2,\infty)$. Then
$(x,t)\mapsto G_t(x)$ is measurable, $G_t\to f_\infty$ almost everywhere
on $\Omega$ as $t\to0^+$, and, by \eqref{eq:localization},
$|G_t|=\mathcal M_1(f)(\cdot,t)$ for any $t\in(0,\infty)$. From these
and Lemma \ref{lem:continuous-reverse}, we deduce the first inequality
in \eqref{eq:two-sided-all-p}. Moreover, when $f_k:=1$ for any
$k\in\mathbb Z_+$, we have $f_\infty=f^*=1$, and hence, by Theorem
\ref{thm:p-small}, both inequalities in \eqref{eq:two-sided-all-p}
become equalities. This completes the proof of Corollary
\ref{cor:two-sided-all-p}.
\end{proof}

When $\gamma\in(0,\infty)$, we obtain the following upper estimate, which
becomes an identity if $\{\mathcal F_k\}_{k\in\mathbb Z_+}$
generates $\mathcal F$.

\begin{proposition}\label{prop:positive-norm-identity}
Let $\{\mathcal F_k\}_{k\in\mathbb Z_+}$ be a filtration,
$p\in[1,\infty)$, $\gamma\in(0,\infty)$, and $f\in L^p$.
Then, for any $\theta\in(0,\infty)$,
\begin{align}\label{eq:positive-upper}
\left\|\frac{\mathcal M_\theta(f)}{t^{\gamma/p}}\right\|_
{L^{p,\infty}(\mu_\gamma)}^p
\leq\frac1\gamma\|f\|_{L^p}^p.
\end{align}
If, in addition, $\{\mathcal F_k\}_{k\in\mathbb Z_+}$ generates
$\mathcal F$, then, for any $\theta\in(0,\infty)$,
\begin{align}\label{eq:positive-norm-identity}
\left\|\frac{\mathcal M_\theta(f)}{t^{\gamma/p}}\right\|_
{L^{p,\infty}(\mu_\gamma)}^p
=\frac1\gamma\|f\|_{L^p}^p.
\end{align}
\end{proposition}

\begin{proof}
Using Lemma \ref{lem:theta-independence}, we may assume that $\theta=1$.
Fix $\lambda\in(0,\infty)$. For any $k\in\mathbb Z_+$ and $x\in\Omega$,
let
\begin{align*}
\beta_k(x):=\left[\min\left\{\left|\mathbb E_kf(x)\right|^p,
\lambda^p2^{(1-k)\gamma}\right\}-\lambda^p2^{-k\gamma}\right]_+.
\end{align*}
Applying \eqref{eq:localization}, we find that,
for any $x\in\Omega$, $k\in\mathbb Z_+$, and $t\in I_k$,
$\frac{\mathcal M_1(f)(x,t)}{t^{\gamma/p}}>\lambda$ if and only if
$\frac{|\mathbb E_kf(x)|^p}{t^\gamma}>\lambda^p$. Moreover,
$\mathcal M_1(f)(x,t)=0$ for any $x\in\Omega$ and $t\in[2,\infty)$.
From these, Tonelli's theorem, and the change of variables
$s=\lambda^pt^\gamma$ on each $I_k$, we infer that
\begin{align}\label{eq:positive-sum}
&\gamma\lambda^p
\underset{\frac{\mathcal M_1(f)(x,t)}{t^{\gamma/p}}>\lambda}
{\int_\Omega\int_0^\infty}
\frac{dt\,d\mathbb P(x)}{t^{1-\gamma}}\notag\\
&\quad=\mathbb E\sum_{k\in\mathbb Z_+}
\int_{I_k}\mathbf 1_{\{\frac{|\mathbb E_kf|^p}{t^\gamma}>\lambda^p\}}
\gamma\lambda^p\frac{dt}{t^{1-\gamma}}\notag\\
&\quad=\mathbb E\sum_{k\in\mathbb Z_+}
\int_{\lambda^p2^{-k\gamma}}^{\lambda^p2^{(1-k)\gamma}}
\mathbf 1_{\{s<|\mathbb E_kf|^p\}}\,ds
=\mathbb E\sum_{k\in\mathbb Z_+}\beta_k.
\end{align}
Let
\begin{align*}
\tau:=\inf\left\{k\in\mathbb Z_+:\
\frac{|\mathbb E_kf|^p}{2^{k\gamma}}>\lambda^p\right\}.
\end{align*}
Let $x\in\Omega$. If $\tau(x)=\infty$, then $\beta_k(x)=0$ for any
$k\in\mathbb Z_+$. If $\tau(x)=m$ for some $m\in\mathbb Z_+$, then
\begin{align*}
\beta_k(x)\begin{cases}
=0&\text{if }k\in\mathbb Z_+\cap[0,m),\\
\displaystyle\leq\left|\mathbb E_mf(x)\right|^p-\frac{\lambda^p}{2^{m\gamma}}
&\text{if }k=m,\\
\displaystyle\leq\frac{\lambda^p}{2^{(k-1)\gamma}}-\frac{\lambda^p}{2^{k\gamma}}
&\text{if }k\in\mathbb Z_+\cap(m,\infty),
\end{cases}
\end{align*}
which, combined with
\begin{align*}
\sum_{k=m+1}^\infty\left[\frac{\lambda^p}{2^{(k-1)\gamma}}
-\frac{\lambda^p}{2^{k\gamma}}\right]=\frac{\lambda^p}{2^{m\gamma}},
\end{align*}
implies that
$\sum_{k\in\mathbb Z_+}\beta_k(x)\leq|\mathbb E_mf(x)|^p$. Using this and
\eqref{eq:positive-sum}, we conclude that
\begin{align}\label{eq:positive-stopping}
\gamma\lambda^p
\underset{\frac{\mathcal M_1(f)(x,t)}{t^{\gamma/p}}>\lambda}
{\int_\Omega\int_0^\infty}
\frac{dt\,d\mathbb P(x)}{t^{1-\gamma}}
\leq\mathbb E\sum_{m\in\mathbb Z_+}
\mathbf 1_{\{\tau=m\}}\left|\mathbb E_mf\right|^p.
\end{align}
Since $p\in[1,\infty)$, it follows that
$|\mathbb E_mf|^p\leq\mathbb E_m|f|^p$ for any $m\in\mathbb Z_+$.
Applying this and $\{\tau=m\}\in\mathcal F_m$ for any $m\in\mathbb Z_+$,
we further find that
\begin{align*}
\mathbb E\sum_{m\in\mathbb Z_+}\mathbf 1_{\{\tau=m\}}
\left|\mathbb E_mf\right|^p
\leq\sum_{m\in\mathbb Z_+}\mathbb E\left(\mathbf 1_{\{\tau=m\}}
\mathbb E_m|f|^p\right)
=\sum_{m\in\mathbb Z_+}\int_{\{\tau=m\}}|f|^p\,d\mathbb P
\leq\|f\|_{L^p}^p.
\end{align*}
Using this with \eqref{eq:positive-stopping}, and taking the supremum
over $\lambda\in(0,\infty)$, we obtain
\eqref{eq:positive-upper}. If, in addition,
$\{\mathcal F_k\}_{k\in\mathbb Z_+}$ generates $\mathcal F$, then
$\mathbb E_kf\to f$ almost everywhere as $k\to\infty$. From this,
\eqref{eq:positive-upper}, and Corollary \ref{cor:two-sided-all-p}
applied to $\{\mathbb E_kf\}_{k\in\mathbb Z_+}$, we deduce
\eqref{eq:positive-norm-identity}. This completes the
proof of Proposition \ref{prop:positive-norm-identity}.
\end{proof}

\subsection{Best Constants for
\texorpdfstring{$\gamma\in(-\infty,0)$}{gamma<0}}\label{sub:2-2}

Let $p\in(1,\infty)$ and $\gamma\in(-\infty,0)$. Let
\begin{align*}
Q:=\frac{1-2^\gamma}{1-2^{\frac{(p-1)\gamma}{p}}}
\ \ \mathrm{and}\ \
\kappa_p:=\frac{1}{1-(1-\frac1p)^{p-1}},
\end{align*}
and let
\begin{align}\label{eq:optimal-negative-B}
B_{p,\gamma}:=
\begin{cases}
Q^p&\text{if }Q^p\geq\kappa_p,\\
\left(1-z^{p-1}\right)^{-1}&\text{if }Q^p<\kappa_p,
\end{cases}
\end{align}
where, when $Q^p<\kappa_p$, $z$ is the unique solution in
$(0,1-\frac1p)$ of the equation
\begin{align}\label{eq:optimal-negative-root}
\frac{z^{p-1}(1-z)}{1-z^{p-1}}
=\frac{(p-1)^{p-1}}{p^p}Q^p.
\end{align}
We now prove that $z$ is well defined. A direct calculation shows that,
for any $y\in(0,1)$,
\begin{align*}
\frac{d}{dy}\left[\frac{y^{p-1}(1-y)}{1-y^{p-1}}\right]
=\frac{y^{p-2}[(p-1)-py+y^p]}{(1-y^{p-1})^2}>0,
\end{align*}
where the last inequality holds because $y\mapsto(p-1)-py+y^p$ is
strictly decreasing on $(0,1]$ and vanishes at $y=1$. Thus, the function
$y\mapsto\frac{y^{p-1}(1-y)}{1-y^{p-1}}$ is strictly increasing on
$(0,1)$, tends to $0$ as $y\to0^+$, and equals
$\frac{(p-1)^{p-1}}{p^p}\kappa_p$ at $y=1-\frac1p$. Consequently, when
$Q^p<\kappa_p$, \eqref{eq:optimal-negative-root} has a unique solution
$z\in(0,1-\frac1p)$. When $Q^p=\kappa_p$, letting $z=1-\frac1p$, we
obtain $(1-z^{p-1})^{-1}=\kappa_p=Q^p$, and hence the two formulae in
\eqref{eq:optimal-negative-B} coincide.

The best constant in \eqref{eq:main-upper} for $p\in(1,\infty)$ and
$\gamma\in(-\infty,0)$ is given by the following theorem.

\begin{theorem}\label{thm:exact-negative-constant}
Let $\{\mathcal F_k\}_{k\in\mathbb Z_+}$ be a filtration,
$p\in(1,\infty)$, and $\gamma\in(-\infty,0)$. Then, for any
$f\in L^p$ and $\theta\in(0,\infty)$,
\begin{align}\label{eq:exact-negative-constant}
\left\|\frac{\mathcal M_\theta(f)}{t^{\gamma/p}}\right\|_
{L^{p,\infty}(\mu_\gamma)}^p
\leq\frac{B_{p,\gamma}}{-\gamma}\|f\|_{L^p}^p.
\end{align}
Moreover, $\frac{B_{p,\gamma}}{-\gamma}$ is the best constant in
\eqref{eq:exact-negative-constant} over all probability
spaces and their filtrations.
\end{theorem}

\begin{proof}
Noting that $|\mathbb E_kf|\leq\mathbb E_k|f|$ for any $k\in\mathbb Z_+$, by Lemma
\ref{lem:theta-independence} we may assume that $f\geq0$ and $\theta=1$. Moreover,
since $\mathcal M_1(cf)=c\mathcal M_1(f)$ for any $c\in(0,\infty)$, it
suffices to prove that
\begin{align}\label{eq:negative-level-one}
|\gamma|\mu_\gamma\left(\left\{(x,t)\in\Omega\times(0,\infty):\
\frac{\mathcal M_1(f)(x,t)}{t^{\gamma/p}}>1\right\}\right)
\leq B_{p,\gamma}\|f\|_{L^p}^p.
\end{align}
For any $s\in[0,\infty)$, let
$\varphi(s):=(\min\{s^p,1\}-2^\gamma)_+$. Noting
$\gamma\in(-\infty,0)$, the change of variables $s=t^\gamma$ maps $I_k$
onto $(2^{(1-k)\gamma},2^{-k\gamma}]$ for any $k\in\mathbb Z_+$. From
this, Tonelli's theorem, and \eqref{eq:localization}, it follows that
\begin{align}\label{eq:negative-exact-distribution}
&|\gamma|\mu_\gamma\left(\left\{(x,t)\in\Omega\times(0,\infty):\
\frac{\mathcal M_1(f)(x,t)}{t^{\gamma/p}}>1\right\}\right)\notag\\
&\quad=\mathbb E\sum_{k\in\mathbb Z_+}
\int_{I_k}\mathbf 1_{\{t^\gamma<(\mathbb E_kf)^p\}}
|\gamma|\frac{dt}{t^{1-\gamma}}\notag\\
&\quad=\mathbb E\sum_{k\in\mathbb Z_+}
\int_{2^{(1-k)\gamma}}^{2^{-k\gamma}}
\mathbf 1_{\{s<(\mathbb E_kf)^p\}}\,ds
=\sum_{k\in\mathbb Z_+}2^{-k\gamma}
\mathbb E\varphi\left(2^{\frac{k\gamma}{p}}\mathbb E_kf\right).
\end{align}

Assume that there exists a concave function $W$ on $[0,\infty)$ such
that, for any $s\in[0,\infty)$,
\begin{align}\label{eq:negative-concave-bound}
-B_{p,\gamma}s^p\leq W(s)\leq0
\ \ \mathrm{and}\ \
W(s)\geq\varphi(s)+2^{-\gamma}W\left(2^{\frac\gamma p}s\right).
\end{align}
Since $W$ is concave and
$\mathbb E_k(\mathbb E_{k+1}f)=\mathbb E_kf$ for any
$k\in\mathbb Z_+$, we deduce that, for any $k\in\mathbb Z_+$,
\begin{align}\label{eq:negative-jensen}
\mathbb E_kW\left(2^{\frac{(k+1)\gamma}{p}}\mathbb E_{k+1}f\right)
\leq W\left(2^{\frac{(k+1)\gamma}{p}}\mathbb E_kf\right).
\end{align}
Applying the second inequality in \eqref{eq:negative-concave-bound}
with $s=2^{\frac{k\gamma}p}\mathbb E_kf$, multiplying by
$2^{-k\gamma}$, taking expectations, and using
\eqref{eq:negative-jensen}, we find that, for any $k\in\mathbb Z_+$,
\begin{align*}
2^{-k\gamma}\mathbb E\varphi\left(2^{\frac{k\gamma}p}\mathbb E_kf\right)
\leq2^{-k\gamma}\mathbb EW\left(2^{\frac{k\gamma}p}\mathbb E_kf\right)
-2^{-(k+1)\gamma}\mathbb EW\left(2^{\frac{(k+1)\gamma}p}
\mathbb E_{k+1}f\right).
\end{align*}
Summing over $k\in\{0,\ldots,N\}$ and using the first two inequalities
in \eqref{eq:negative-concave-bound}, we conclude that, for any
$N\in\mathbb Z_+$,
\begin{align*}
\sum_{k=0}^N2^{-k\gamma}
\mathbb E\varphi\left(2^{\frac{k\gamma}p}\mathbb E_kf\right)
&\leq\mathbb EW\left(\mathbb E_0f\right)
-2^{-(N+1)\gamma}\mathbb EW\left(2^{\frac{(N+1)\gamma}p}
\mathbb E_{N+1}f\right)\\
&\leq B_{p,\gamma}\mathbb E\left[\left(\mathbb E_{N+1}f\right)^p\right]
\leq B_{p,\gamma}\|f\|_{L^p}^p.
\end{align*}
Letting $N\to\infty$ and using the monotone convergence theorem and
\eqref{eq:negative-exact-distribution}, we obtain
\eqref{eq:negative-level-one}.

It remains to construct the function $W$. Let
\begin{align*}
v:=\begin{cases}
Q^{-1}&\text{if }Q^p\geq\kappa_p,\\
\displaystyle\frac{pz}{(p-1)Q}&\text{if }Q^p<\kappa_p.
\end{cases}
\end{align*}
If $Q^p\geq\kappa_p$, then $Q>1$ and hence $v\in(0,1)$. If
$Q^p<\kappa_p$, then, by \eqref{eq:optimal-negative-B} and
\eqref{eq:optimal-negative-root}, we have
\begin{align}\label{eq:negative-v-identities}
(p-1)B_{p,\gamma}v^p=\frac{z}{1-z}
\ \ \mathrm{and}\ \
pB_{p,\gamma}v^{p-1}=\frac{Q}{1-z},
\end{align}
which, together with $z\in(0,1-\frac1p)$ and $B_{p,\gamma}>1$, further
implies that $v\in(0,1)$. For any $s\in[0,\infty)$, let
\begin{align*}
W(s):=\begin{cases}
-B_{p,\gamma}s^p&\text{if }s\in[0,v2^{\frac\gamma p}],\\
B_{p,\gamma}(v2^{\frac\gamma p})^{p-1}
\left[(p-1)v2^{\frac\gamma p}-ps\right]
&\text{if }s\in(v2^{\frac\gamma p},\infty).
\end{cases}
\end{align*}
Then $W$ is concave and $-B_{p,\gamma}s^p\leq W(s)\leq0$ for any
$s\in[0,\infty)$. For any $s\in[0,\infty)$, let
\begin{align*}
U(s):=W(s)-2^{-\gamma}W\left(2^{\frac\gamma p}s\right).
\end{align*}
Then the second inequality in \eqref{eq:negative-concave-bound} is
equivalent to $U(s)\geq\varphi(s)$ for any $s\in[0,\infty)$. We show
$U(s)\geq\varphi(s)$ by considering the following three cases on $s$.

\emph{Case 1:} $s\in[0,v2^{\frac\gamma p}]$. In this case,
$2^{\frac\gamma p}s\in[0,v2^{\frac\gamma p}]$ and
$s^p\leq2^\gamma$, and hence
\begin{align*}
U(s)=-B_{p,\gamma}s^p+2^{-\gamma}B_{p,\gamma}2^\gamma s^p
=0=\varphi(s).
\end{align*}

\emph{Case 2:} $s\in(v2^{\frac\gamma p},v]$. In this case,
$2^{\frac\gamma p}s\in[0,v2^{\frac\gamma p}]$ and hence
\begin{align*}
U(s)=B_{p,\gamma}s^p+W(s).
\end{align*}
If, in addition, $s\leq2^{\frac\gamma p}$, then $\varphi(s)=0$ and $U(s)\geq0$
because $W(s)\geq-B_{p,\gamma}s^p$. If $s>2^{\frac\gamma p}$, then
$\varphi(s)=s^p-2^\gamma$ because $s\leq v<1$, and hence
$U(s)-\varphi(s)=(B_{p,\gamma}-1)s^p+W(s)+2^\gamma$. Note that $B_{p,\gamma}>1$ in both cases of
\eqref{eq:optimal-negative-B}. Since $W$ is affine on
$[v2^{\frac\gamma p},\infty)$, we infer that the function
$s\mapsto(B_{p,\gamma}-1)s^p+W(s)+2^\gamma$ is convex on
$[v2^{\frac\gamma p},\infty)$, and its derivative vanishes at
\begin{align*}
s_0:=v2^{\frac\gamma p}\left(1-B_{p,\gamma}^{-1}\right)^{-\frac1{p-1}}
\in\left[v2^{\frac\gamma p},\infty\right).
\end{align*}
From this and a direct calculation, we deduce that, for any
$s\in[v2^{\frac\gamma p},\infty)$,
\begin{align}\label{eq:negative-second-min}
(B_{p,\gamma}-1)s^p+W(s)+2^\gamma
&\geq(B_{p,\gamma}-1)s_0^p+W(s_0)+2^\gamma\notag\\
&=2^\gamma\left\{1-(p-1)B_{p,\gamma}v^p
\left[\left(1-B_{p,\gamma}^{-1}\right)^{-\frac1{p-1}}-1\right]\right\}.
\end{align}
If $Q^p\geq\kappa_p$, then $B_{p,\gamma}v^p=1$ and
$(1-B_{p,\gamma}^{-1})^{-\frac1{p-1}}\leq\frac p{p-1}$, and hence the
right-hand side of \eqref{eq:negative-second-min} is nonnegative. If
$Q^p<\kappa_p$, then $(1-B_{p,\gamma}^{-1})^{-\frac1{p-1}}=\frac1z$,
which, combined with \eqref{eq:negative-v-identities}, implies that the
right-hand side of \eqref{eq:negative-second-min} is zero. Thus,
$U(s)\geq\varphi(s)$ for any $s\in(v2^{\frac\gamma p},v]$.

\emph{Case 3:} $s\in(v,\infty)$. In this case,
$2^{\frac\gamma p}s\in(v2^{\frac\gamma p},\infty)$. Using the identity
$1-2^{\frac{(p-1)\gamma}p}=\frac{1-2^\gamma}{Q}$, we find that
\begin{align*}
U(s)=\left(1-2^\gamma\right)B_{p,\gamma}v^{p-1}
\left[\frac pQs-(p-1)v\right],
\end{align*}
and hence $U$ is affine and strictly increasing on $[v,\infty)$.
By Case 2, $U(v)\geq\varphi(v)$. Moreover, since
$\frac pQB_{p,\gamma}v^{p-1}-(p-1)B_{p,\gamma}v^p=1$, we deduce that
$U(1)=1-2^\gamma=\varphi(1)$. From this and the convexity of $\varphi$ on $[v,1]$, we
infer that $U(s)\geq\varphi(s)$ for any $s\in(v,1]$. For any
$s\in(1,\infty)$, we have $U(s)>U(1)=\varphi(1)=\varphi(s)$.

Combining Cases 1--3, we conclude that $U(s)\geq\varphi(s)$ for any
$s\in[0,\infty)$, and hence obtain \eqref{eq:negative-concave-bound},
which completes the proof of \eqref{eq:exact-negative-constant}.

We next prove that $\frac{B_{p,\gamma}}{-\gamma}$ is the best constant.
Let $c\in(0,\infty)$ be such that \eqref{eq:exact-negative-constant}
with $\frac{B_{p,\gamma}}{-\gamma}$ replaced by $c$ holds for any
probability space, any filtration, any $f\in L^p$,
and any $\theta\in(0,\infty)$. It suffices to show that
$c\geq\frac{B_{p,\gamma}}{-\gamma}$. Fix $N\in\mathbb N$. Let
$\Omega:=[0,1)^N$ be equipped with the completed product Lebesgue measure
$\mathbb P$ and the completed Borel $\sigma$-algebra $\mathcal F$, let
\begin{align*}
\mathcal F_0:=\left\{E\in\mathcal F:\ \mathbb P(E)\in\{0,1\}\right\},
\end{align*}
for any $k\in\mathbb N\cap[1,N)$, let
\begin{align*}
\mathcal F_k:=\left\{E\in\mathcal F:\
\mathbb P\left(E\mathbin{\triangle}\left[A\times[0,1)^{N-k}\right]\right)=0
\ \text{for some Borel set}\ A\subset[0,1)^k\right\},
\end{align*}
where $\triangle$ denotes the symmetric difference, and let
$\mathcal F_k:=\mathcal F$ for any $k\in\mathbb Z_+\cap[N,\infty)$.
When $Q^p<\kappa_p$, let
$\alpha:=\frac{1}{p(1-z)}$ and $h:=\frac{p}{(p-1)Q}.$
Then $\alpha\in(0,1)$ because $z\in(0,1-\frac1p)$. Comparing the
integrals of $s^{p-1}$ and $s^{p-2}$ on $[2^{\frac\gamma p},1]$ and on
$[1,2^{-\frac\gamma p}]$, we find that
\begin{align*}
Q<\frac{p}{p-1}<2^{-\frac\gamma p}Q
=\frac{2^{-\gamma}-1}{2^{-\frac{(p-1)\gamma}p}-1},
\end{align*}
and hence $h\in(1,2^{-\frac\gamma p})$.

For any $\omega:=(\omega_1,\ldots,\omega_N)\in\Omega$, if
$\omega_j\in[0,2^\gamma)$ for any $j\in\{1,\ldots,N\}$, let
$f_N(\omega):=2^{-\frac{N\gamma}p}$; otherwise, let $k+1$ be the
smallest $j\in\{1,\ldots,N\}$ such that $\omega_j\in[2^\gamma,1)$, and
let
\begin{align*}
f_N(\omega):=
\begin{cases}
v2^{-\frac{k\gamma}p}&\text{if }Q^p\geq\kappa_p,\\
v2^{-\frac{k\gamma}p}&\text{if }Q^p<\kappa_p\ \text{and}\
\omega_{k+1}\in[2^\gamma,2^\gamma+(1-2^\gamma)\alpha),\\
h2^{-\frac{k\gamma}p}&\text{if }Q^p<\kappa_p\ \text{and}\
\omega_{k+1}\in[2^\gamma+(1-2^\gamma)\alpha,1).
\end{cases}
\end{align*}
We claim that, for any $k\in\{0,\ldots,N\}$ and almost every
$\omega\in\Omega$,
\begin{align}\label{eq:negative-claim}
\mathbb E_kf_N(\omega)=
\begin{cases}
2^{-\frac{k\gamma}p}&\text{if }\omega_j\in[0,2^\gamma)\
\text{for any}\ j\in\{1,\ldots,k\},\\
f_N(\omega)&\text{otherwise}.
\end{cases}
\end{align}
Indeed, \eqref{eq:negative-claim} with $k=N$ follows from the
definition of $f_N$. Let $k\in\{0,\ldots,N-1\}$, and assume that
\eqref{eq:negative-claim} holds with $k$ replaced by $k+1$. If
$\omega_j\in[2^\gamma,1)$ for some $j\in\{1,\ldots,k\}$, then
$f_N(\omega)$ depends only on $\omega_1,\ldots,\omega_k$, and hence
$\mathbb E_kf_N(\omega)=f_N(\omega)$. If $\omega_j\in[0,2^\gamma)$ for
any $j\in\{1,\ldots,k\}$, then, by the induction hypothesis,
$\mathbb E_{k+1}f_N(\omega)=2^{-\frac{(k+1)\gamma}p}$ when
$\omega_{k+1}\in[0,2^\gamma)$, and
$\mathbb E_{k+1}f_N(\omega)=f_N(\omega)$ when
$\omega_{k+1}\in[2^\gamma,1)$. Since $\omega_{k+1}$ is uniformly
distributed on $[0,1)$ and independent of $\mathcal F_k$, using
\begin{align*}
v=Q^{-1}\ \text{if}\ Q^p\geq\kappa_p
\ \ \mathrm{and}\ \
\alpha v+(1-\alpha)h=Q^{-1}\ \text{if}\ Q^p<\kappa_p,
\end{align*}
we conclude that
\begin{align*}
\mathbb E_kf_N(\omega)=\mathbb E_k\left(\mathbb E_{k+1}f_N\right)(\omega)
=2^\gamma2^{-\frac{(k+1)\gamma}p}
+\left(1-2^\gamma\right)\frac{2^{-\frac{k\gamma}p}}{Q}
=2^{-\frac{k\gamma}p}.
\end{align*}
This proves \eqref{eq:negative-claim}. Moreover, if
$\omega_j\in[2^\gamma,1)$ for some $j\in\{1,\ldots,k\}$, then
$f_N(\omega)<2^{-\frac{k\gamma}p}$ because $v\in(0,1)$ and, when
$Q^p<\kappa_p$, $h\in(1,2^{-\frac\gamma p})$. Thus, by
\eqref{eq:negative-claim}, for any $k\in\{0,\ldots,N\}$,
\begin{align*}
\mathbb P\left(\left\{\mathbb E_kf_N=2^{-\frac{k\gamma}p}\right\}\right)
=\mathbb P\left(\left\{\omega_j\in[0,2^\gamma),\
\forall\,j\in\{1,\ldots,k\}\right\}\right)=2^{k\gamma}.
\end{align*}
Applying \eqref{eq:exact-negative-constant} with
$\frac{B_{p,\gamma}}{-\gamma}$ replaced by $c$ to $f_N$, we find that
\eqref{eq:negative-level-one} holds with $B_{p,\gamma}$ replaced by
$|\gamma|c$, which, together with
\eqref{eq:negative-exact-distribution}, implies that
\begin{align}\label{eq:negative-ratio}
|\gamma|c
\geq\frac{\sum_{k\in\mathbb Z_+}2^{-k\gamma}
\mathbb E\varphi(2^{\frac{k\gamma}p}\mathbb E_kf_N)}
{\|f_N\|_{L^p}^p}.
\end{align}

We now compute the right-hand side of \eqref{eq:negative-ratio}. Using
\eqref{eq:negative-claim}, we conclude that
$\varphi(2^{\frac{k\gamma}p}\mathbb E_kf_N)=\varphi(1)=1-2^\gamma$ on
$\{\mathbb E_kf_N=2^{-\frac{k\gamma}p}\}$ for any $k\in\{0,\ldots,N\}$,
and $\varphi(2^{\frac{k\gamma}p}\mathbb E_kf_N)
=\varphi(2^{\frac{(k-N)\gamma}p})=0$ on
$\{f_N=2^{-\frac{N\gamma}p}\}$ for any $k\in\mathbb N\cap(N,\infty)$.
Moreover, if $k\in\{0,\ldots,N-1\}$, $\omega_j\in[0,2^\gamma)$ for any
$j\in\{1,\ldots,k\}$, $\omega_{k+1}\in[2^\gamma,1)$, and
$f_N(\omega)=v2^{-\frac{k\gamma}p}$, then, for any
$\ell\in\mathbb N\cap[k+1,\infty)$,
\begin{align*}
2^{\frac{\ell\gamma}p}\mathbb E_\ell f_N(\omega)
=v2^{\frac{(\ell-k)\gamma}p}<2^{\frac\gamma p}
\ \ \mathrm{and\ hence}\ \
\varphi\left(2^{\frac{\ell\gamma}p}\mathbb E_\ell f_N(\omega)\right)=0.
\end{align*}
Thus, when $Q^p\geq\kappa_p$, we have
\begin{align*}
\|f_N\|_{L^p}^p
=2^{N\gamma}2^{-N\gamma}
+\sum_{k=0}^{N-1}2^{k\gamma}\left(1-2^\gamma\right)v^p2^{-k\gamma}
=1+N\left(1-2^\gamma\right)v^p
\end{align*}
and
\begin{align*}
\sum_{k\in\mathbb Z_+}2^{-k\gamma}
\mathbb E\varphi\left(2^{\frac{k\gamma}p}\mathbb E_kf_N\right)
=\sum_{k=0}^N2^{-k\gamma}2^{k\gamma}\varphi(1)=(N+1)\left(1-2^\gamma\right).
\end{align*}
From these and \eqref{eq:negative-ratio}, we deduce that
\begin{align*}
|\gamma|c
\geq\lim_{N\to\infty}\frac{(N+1)(1-2^\gamma)}{1+N(1-2^\gamma)v^p}
=v^{-p}=Q^p=B_{p,\gamma}.
\end{align*}

When $Q^p<\kappa_p$, for any $k\in\{0,\ldots,N-1\}$, let
\begin{align*}
\Omega_k:=\left\{\omega\in\Omega:\ \omega_j\in[0,2^\gamma),\
\forall\,j\in\{1,\ldots,k\},\ \mathrm{and}\
\omega_{k+1}\in\left[2^\gamma+\left(1-2^\gamma\right)\alpha,1\right)\right\}.
\end{align*}
Then $\mathbb P(\Omega_k)=2^{k\gamma}(1-2^\gamma)(1-\alpha)$ and, by
\eqref{eq:negative-claim}, $\mathbb E_\ell f_N=h2^{-\frac{k\gamma}p}$ on
$\Omega_k$ for any $\ell\in\mathbb N\cap[k+1,\infty)$. Since
$h\in(1,2^{-\frac\gamma p})$, we infer that, on $\Omega_k$,
\begin{align*}
2^{-(k+1)\gamma}\varphi\left(2^{\frac{(k+1)\gamma}p}
\mathbb E_{k+1}f_N\right)
=2^{-k\gamma}\left(h^p-1\right)
\end{align*}
and $\varphi(2^{\frac{\ell\gamma}p}\mathbb E_\ell f_N)=0$
for any $\ell\in\mathbb N\cap[k+2,\infty)$. Hence,
\begin{align*}
\|f_N\|_{L^p}^p
=1+\sum_{k=0}^{N-1}\left(1-2^\gamma\right)
\left[\alpha v^p+(1-\alpha)h^p\right]
=1+N\left(1-2^\gamma\right)\left[\alpha v^p+(1-\alpha)h^p\right]
\end{align*}
and
\begin{align*}
\sum_{k\in\mathbb Z_+}2^{-k\gamma}
\mathbb E\varphi\left(2^{\frac{k\gamma}p}\mathbb E_kf_N\right)
&=\sum_{k=0}^N\varphi(1)
+\sum_{k=0}^{N-1}\left(1-2^\gamma\right)(1-\alpha)\left(h^p-1\right)\\
&=\left(1-2^\gamma\right)\left\{1+N\left[\alpha+(1-\alpha)h^p\right]
\right\}.
\end{align*}
By \eqref{eq:optimal-negative-B} and \eqref{eq:optimal-negative-root},
we have
\begin{align*}
\left(B_{p,\gamma}-1\right)h^p=\frac1{(p-1)(1-z)}
\ \ \mathrm{and}\ \
B_{p,\gamma}v^p=\frac{z}{(p-1)(1-z)},
\end{align*}
which, combined with $\alpha=\frac{1}{p(1-z)}$, further implies that
\begin{align*}
\alpha+(1-\alpha)h^p
=B_{p,\gamma}\left[\alpha v^p+(1-\alpha)h^p\right].
\end{align*}
Letting $N\to\infty$ in \eqref{eq:negative-ratio}, we obtain
\begin{align*}
|\gamma|c
\geq\frac{\alpha+(1-\alpha)h^p}{\alpha v^p+(1-\alpha)h^p}
=B_{p,\gamma}.
\end{align*}
This completes the proof of Theorem \ref{thm:exact-negative-constant}.
\end{proof}

When $p=2$, we can solve \eqref{eq:optimal-negative-root} explicitly.
We also compare $B_{p,\gamma}$ with $(\frac p{p-1})^p$ and obtain the
limits of $B_{p,\gamma}$ as $p\to1^+$ and as $p\to\infty$.

\begin{corollary}\label{cor:exact-negative-p2}
Let $\gamma\in(-\infty,0)$. Then the following assertions hold.
\begin{enumerate}
\item[\textup{(i)}]
\begin{align*}
B_{2,\gamma}=
\begin{cases}
\left(1+2^{\frac\gamma2}\right)^2&\text{if }\gamma\in[-2\log_2(1+\sqrt2),0),\\
\displaystyle\frac{4}{4-(1+2^{\frac\gamma2})^2}
&\text{if }\gamma\in(-\infty,-2\log_2(1+\sqrt2)).
\end{cases}
\end{align*}
In particular, $B_{2,-1}=(1+\frac1{\sqrt2})^2$.

\item[\textup{(ii)}]
For any $p\in(1,\infty)$,
\begin{align}\label{eq:B-Doob-comparison}
1<B_{p,\gamma}<\left(\frac{p}{p-1}\right)^p
\ \ \mathrm{and}\ \
\lim_{\gamma\to0^-}B_{p,\gamma}=\left(\frac{p}{p-1}\right)^p.
\end{align}

\item[\textup{(iii)}]
\begin{align}\label{eq:exact-negative-p-asymptotic}
\lim_{p\to1^+}(p-1)^pB_{p,\gamma}
=\frac{1-2^\gamma}{-\gamma\log2}
\ \ \mathrm{and}\ \
\lim_{p\to\infty}\left(B_{p,\gamma}\right)^{\frac1p}=1.
\end{align}
\end{enumerate}
\end{corollary}

\begin{proof}
We first show \textup{(i)}. When $p=2$, we have $Q=1+2^{\frac\gamma2}$
and $\kappa_2=2$, and \eqref{eq:optimal-negative-root} becomes
$z=\frac{Q^2}4$. Thus, using \eqref{eq:optimal-negative-B}, we find that
$B_{2,\gamma}=Q^2$ when $Q^2\geq2$, and $B_{2,\gamma}=\frac4{4-Q^2}$
when $Q^2<2$. Since $Q^2\geq2$ if and only if $\gamma\geq-2\log_2(1+\sqrt2)$, we
obtain \textup{(i)}.

We next prove \textup{(ii)}. Let $a:=1-\frac1p$. Then $Q=\frac{1-2^\gamma}{1-2^{a\gamma}}$. Using
$2^\gamma\in(0,1)$ and the strict concavity of $s\mapsto s^a$ on
$(0,\infty)$, we conclude that $2^{a\gamma}<1-a+a2^\gamma$, which implies that
$Q<\frac1a=\frac p{p-1}$. Moreover,
since $\log a<a-1$ and $\log(1+a)\leq a$, it follows that
\begin{align*}
\log\left[a^{p-1}(1+a)\right]=\frac{a}{1-a}\log a+\log(1+a)<-a+a=0;
\end{align*}
that is, $1-a^{p-1}>a^p$, which is equivalent to
$(\frac p{p-1})^p>\kappa_p$. If $Q^p\geq\kappa_p$, then
$B_{p,\gamma}=Q^p\in[\kappa_p,(\frac p{p-1})^p)$ and
$\kappa_p>1$. If $Q^p<\kappa_p$, then $z\in(0,1-\frac1p)$ and hence
$B_{p,\gamma}=(1-z^{p-1})^{-1}\in(1,\kappa_p)$. This shows the first
conclusion in \eqref{eq:B-Doob-comparison}. Finally, a direct calculation proves that
$\lim_{\gamma\to0^-}Q=\frac1a=\frac p{p-1}$, which,
together with $(\frac p{p-1})^p>\kappa_p$, implies that
$B_{p,\gamma}=Q^p$ when $\gamma$ is sufficiently close to $0$, and
hence $\lim_{\gamma\to0^-}B_{p,\gamma}=(\frac p{p-1})^p$.

We now show \textup{(iii)}. A direct calculation gives
\begin{align*}
\lim_{p\to1^+}(p-1)Q=\frac{1-2^\gamma}{-\gamma\log2}
\ \ \mathrm{and}\ \
\lim_{p\to1^+}(p-1)\log\left(\frac1{p-1}\right)\kappa_p=1.
\end{align*}
Thus, $\lim_{p\to1^+}\frac{Q^p}{\kappa_p}=\infty$, which implies that
$Q^p\geq\kappa_p$ and hence $B_{p,\gamma}=Q^p$ when $p$ is sufficiently
close to $1$. From $B_{p,\gamma}=Q^p$ and
$\lim_{p\to1^+}(p-1)Q=\frac{1-2^\gamma}{-\gamma\log2}$, we infer the
first limit in
\eqref{eq:exact-negative-p-asymptotic}. The second limit in
\eqref{eq:exact-negative-p-asymptotic} follows from \eqref{eq:B-Doob-comparison}.
This completes the proof of Corollary \ref{cor:exact-negative-p2}.
\end{proof}

\begin{remark}
Let $p\in(1,\infty)$ and $\gamma\in(-\infty,0)$. Combining Theorem
\ref{thm:p-small} and the Doob inequality \eqref{eq:intro-doob-strong},
we only obtain \eqref{eq:main-upper} with
$C=\frac1{|\gamma|}(\frac p{p-1})^p$. By Corollary
\ref{cor:exact-negative-p2}\textup{(ii)}, this constant is strictly
greater than the best constant
$C_{p,\gamma}=\frac{B_{p,\gamma}}{|\gamma|}$ in
Theorem \ref{thm:two-sided-main}(ii), although their ratio tends
to $1$ as $\gamma\to0^-$. For instance, when $p=2$ and $\gamma=-1$,
the former is $4$, while the latter is $(1+\frac1{\sqrt2})^2<3$.
\end{remark}

\subsection{The Case \texorpdfstring{$p\in(0,1)$}{p in (0,1)}}\label{sub:2-3}

The following proposition establishes that, when $p\in(0,1)$,
\eqref{eq:p-small} fails with $\|f^*\|_{L^p}$ replaced by
$\|\lim_{k\to\infty}f_k\|_{L^p}$, and \eqref{eq:main-upper} fails with any
$C\in(0,\infty)$.

\begin{proposition}\label{prop:p-small-sharp}
Let $p\in(0,1)$, $\gamma\in\mathbb R\setminus\{0\}$, $\Omega:=[0,1)$
be equipped with the Lebesgue measure, and, for any $k\in\mathbb Z_+$,
$\mathcal F_k$ be the completion of the $\sigma$-algebra generated by
all the dyadic intervals of length $2^{-k}$. Then the following statements
hold.
\begin{enumerate}
\item[\textup{(i)}]
The martingale $f:=\{f_k\}_{k\in\mathbb Z_+}:=\{2^k\mathbf 1_{[0,2^{-k})}\}_{k\in\mathbb Z_+}$
satisfies $\|f^*\|_{L^p}<\infty$, $\lim_{k\to\infty}f_k=0$ almost
everywhere, and
$\|\mathcal M_1(f)/t^{\gamma/p}\|_{L^{p,\infty}(\mu_\gamma)}>0$.
\item[\textup{(ii)}]
There exists no $C\in(0,\infty)$ such that, for any
$g\in L^1\cap L^p$,
\begin{align*}
\left\|\frac{\mathcal M_1(g)}{t^{\gamma/p}}\right\|_
{L^{p,\infty}(\mu_\gamma)}\leq C\|g\|_{L^p}.
\end{align*}
\end{enumerate}
\end{proposition}

\begin{proof}
We first verify \textup{(i)}. Using the definition of $\{f_k\}_{k\in\mathbb Z_+}$,
we immediately obtain $f_k\to0$ almost everywhere as $k\to\infty$.
For any $k\in\mathbb N$, a direct
calculation gives $\mathbb E_{k-1}f_k=f_{k-1}$ on $\Omega$ and
$f^*=2^k$ on $[2^{-k-1},2^{-k})$. Therefore,
\begin{align*}
\left\|f^*\right\|_{L^p}^p=\sum_{k\in\mathbb Z_+}2^{kp}2^{-k-1}
=\frac1{2(1-2^{p-1})}<\infty.
\end{align*}
Let $\lambda:=[2\max\{1,2^{\frac\gamma p}\}]^{-1}$, which leads to
that, for any $t\in I_0=[1,2)$, $\lambda t^{\frac\gamma p}\leq\frac12$ and
$\mathcal M_1(f)(x,t)=1>\lambda t^{\frac\gamma p}$. From this and
\eqref{eq:interval-mass} with $k=0$, it follows that
\begin{align}\label{eq:p-small-lower}
\left\|\frac{\mathcal M_1(f)}{t^{\gamma/p}}\right\|_
{L^{p,\infty}(\mu_\gamma)}^p
\geq\lambda^p\int_{I_0}\frac{dt}{t^{1-\gamma}}
=\lambda^p\frac{2^\gamma-1}{\gamma}>0,
\end{align}
which then completes the proof of \textup{(i)}.

To prove \textup{(ii)}, for any $N\in\mathbb N$, let
$g_N:=2^N\mathbf 1_{[0,2^{-N})}$. Then
\begin{align*}
\mathbb E_0g_N=1\ \ \mathrm{and}\ \
\left\|g_N\right\|_{L^p}^p=2^{N(p-1)}\to0
\end{align*}
as $N\to\infty$, while \eqref{eq:p-small-lower} with $f$ replaced by
$g_N$ still holds because $\mathcal M_1(g_N)(x,t)=\mathbb E_0g_N=1$ for
any $(x,t)\in\Omega\times I_0$. This shows \textup{(ii)} and hence
completes the proof of Proposition \ref{prop:p-small-sharp}.
\end{proof}

\subsection{The Case \texorpdfstring{$\gamma=0$}{gamma=0} and
Strong-Type Estimates}\label{sub:2-4}

We next prove that \eqref{eq:main-upper} when $\gamma=0$ fails with any
$C\in(0,\infty)$.

\begin{proposition}\label{prop:zero-obstruction}
Let $\{\mathcal F_k\}_{k\in\mathbb Z_+}$ generate $\mathcal F$,
$p\in(0,\infty)$, and $f\in L^1\cap L^p$. Then, for
any $\theta\in(0,\infty)$,
\begin{align*}
\left\|\mathcal M_\theta(f)\right\|_{L^{p,\infty}(\mu_0)}<\infty
\end{align*}
if and only if $f=0$ almost everywhere.
\end{proposition}

\begin{proof}
If $f=0$ almost everywhere, then obviously $\mathcal M_\theta(f)=0$. Conversely,
assume that $\mathbb P(\{f\neq0\})>0$. By Lemma \ref{lem:theta-independence}, it
suffices to consider $\theta=1$. Choose $\lambda\in(0,\infty)$ such
that $\mathbb P(\{|f|>2\lambda\})>0$. Since
$\mathbb E_kf\to f$ almost everywhere as $k\to\infty$, we infer that
\begin{align*}
\liminf_{k\to\infty}\mathbb P\left(\left\{
\left|\mathbb E_kf\right|>\lambda\right\}\right)
\geq\mathbb P\left(\left\{|f|>2\lambda\right\}\right)>0.
\end{align*}
From this, \eqref{eq:localization}, and \eqref{eq:interval-mass}, we
deduce that
\begin{align*}
\mu_0\left(\left\{(x,t)\in\Omega\times(0,\infty):\
\mathcal M_1(f)(x,t)>\lambda\right\}\right)
=\log2\sum_{k=0}^\infty
\mathbb P\left(\left\{\left|\mathbb E_kf\right|>\lambda\right\}\right)
=\infty,
\end{align*}
and, consequently, $\|\mathcal M_1(f)\|_{L^{p,\infty}(\mu_0)}=\infty$.
Thus, $\|\mathcal M_1(f)\|_{L^{p,\infty}(\mu_0)}<\infty$ implies that
$f=0$ almost everywhere, which then completes the proof of
Proposition \ref{prop:zero-obstruction}.
\end{proof}

The following proposition shows that, for any $p\in(0,\infty)$ and
$\gamma\in\mathbb R$, $L^{p,\infty}(\mu_\gamma)$ in
\eqref{eq:main-upper} cannot be replaced by $L^p(\mu_\gamma)$,
and in this sense \eqref{eq:main-upper} is sharp.

\begin{proposition}\label{prop:strong-type-infinite}
Let $\{\mathcal F_k\}_{k\in\mathbb Z_+}$ generate $\mathcal F$,
$p\in(0,\infty)$, $\gamma\in\mathbb R$, and
$f\in L^1\cap L^p$. Then, for any
$\theta\in(0,\infty)$,
\begin{align*}
\int_\Omega\int_0^\infty
\left|\frac{\mathcal M_\theta(f)(x,t)}{t^{\gamma/p}}\right|^p
\frac{dt\,d\mathbb P(x)}{t^{1-\gamma}}<\infty
\end{align*}
if and only if $f=0$ almost everywhere.
\end{proposition}

\begin{proof}
By \eqref{eq:dilation-identity} and the change of variables
$t=\theta s$, it suffices to consider $\theta=1$. Using
\eqref{eq:localization}, Tonelli's theorem, and
\eqref{eq:interval-mass}, we find that
\begin{align}\label{eq:strong-type-identity}
\int_\Omega\int_0^\infty
\left|\frac{\mathcal M_1(f)(x,t)}{t^{\gamma/p}}\right|^p
\frac{dt\,d\mathbb P(x)}{t^{1-\gamma}}
=\sum_{k=0}^\infty\left\|\mathbb E_kf\right\|_{L^p}^p\int_{I_k}\frac{dt}t
=\log2\sum_{k=0}^\infty\left\|\mathbb E_kf\right\|_{L^p}^p.
\end{align}
Since $\mathbb E_kf\to f$ almost everywhere as $k\to\infty$, from
Fatou's lemma, it follows that
\begin{align*}
\liminf_{k\to\infty}\left\|\mathbb E_kf\right\|_{L^p}^p\geq\|f\|_{L^p}^p.
\end{align*}
If
$\mathbb P(\{f\neq0\})>0$, then $\|f\|_{L^p}>0$ and hence the series in
\eqref{eq:strong-type-identity} diverges. Therefore, if
\eqref{eq:strong-type-identity} is finite, then $f=0$ almost everywhere.

Conversely, if $f=0$ almost everywhere, then, obviously, the left-hand side of \eqref{eq:strong-type-identity} vanishes.
This completes the proof of Proposition \ref{prop:strong-type-infinite}.
\end{proof}

\section{\texorpdfstring{$L^1$}{L1} Estimates for
\texorpdfstring{$\gamma\in(-\infty,0)$}{gamma<0}}\label{sec:endpoint}

In this section, we consider the endpoint case $p=1$ with
$\gamma\in(-\infty,0)$. Precisely, we study the estimate
\begin{align}\label{eq:L1-estimate}
\sup_{\theta\in(0,\infty)}
\left\|\frac{\mathcal M_\theta(f)}{t^\gamma}\right\|_
{L^{1,\infty}(\mu_\gamma)}
\leq C\|f\|_{L^1},\quad\forall\,f\in L^1,
\end{align}
which is \eqref{eq:main-regular} with
$C^{\mathrm{reg}}_{1,\gamma}(R_{\mathrm{opt}})$ replaced by
$C\in(0,\infty)$. We first give some properties of regular filtrations and
introduce the Bernoulli filtrations in Subsection
\ref{sec:negative-regularity}. We then determine the best constant in
\eqref{eq:L1-estimate} over all probability spaces and their $R$-regular
filtrations in Subsection \ref{sec:best-constants}. Finally, in Subsection
\ref{sec:sharpness}, we prove that the range \eqref{eq:negative-range} is
sharp and complete the proof of Theorem \ref{thm:two-sided-main}.

\subsection{Regular Filtrations}\label{sec:negative-regularity}

We first recall the following definition of the regularity of
filtrations already used in the introduction; see, for example,
\cite{L93,NS14,NSS13}.

\begin{definition}\label{df:regular}
Let $R\in[1,\infty)$. A filtration $\{\mathcal F_k\}_{k\in\mathbb Z_+}$
is said to be \emph{$R$-regular} if, for any $n\in\mathbb N$ and
$g\in L^1_+$,
\begin{align}\label{eq:pointwise-regularity}
\mathbb E_ng\leq R\,\mathbb E_{n-1}g
\end{align}
almost everywhere on $\Omega$. The \emph{optimal regularity constant}
$R_{\mathrm{opt}}$ of $\{\mathcal F_k\}_{k\in\mathbb Z_+}$ is defined
by setting
\begin{align*}
R_{\mathrm{opt}}:=\inf\left\{R\in[1,\infty):\
\{\mathcal F_k\}_{k\in\mathbb Z_+}\ \text{is}\ R\text{-regular}\right\}.
\end{align*}
\end{definition}

For atomic filtrations, Nakai and Sadasue \cite[Theorem~1.3]{NS14}
used the regularity to characterize pointwise multipliers on
martingale Campanato spaces. For arbitrary filtrations, Long
\cite[Theorem~7.1.2]{L93} showed that the regularity is equivalent to
\eqref{eq:cover-condition} below, without specifying the relation between
the constants, while the following lemma gives this equivalence with the
same constant $R$ via a direct proof.

\begin{lemma}\label{lem-r}
Let $R\in[1,\infty)$. Then a filtration
$\{\mathcal F_k\}_{k\in\mathbb Z_+}$ is $R$-regular if and only if, for
any $n\in\mathbb N$ and $A\in\mathcal F_n$, there exists
$B\in\mathcal F_{n-1}$ such that
\begin{align}\label{eq:cover-condition}
\mathbb P(A\setminus B)=0\ \ \mathrm{and}\ \
\mathbb P(B)\leq R\,\mathbb P(A).
\end{align}
\end{lemma}

\begin{proof}
Using \cite[(7.1.6)]{L93}, we find that $\{\mathcal F_k\}_{k\in\mathbb Z_+}$ is
$R$-regular if and only if, for any $n\in\mathbb N$ and
$A\in\mathcal F_n$,
\begin{align}\label{eq:indicator-regularity}
\mathbf 1_A\leq R\,\mathbb E_{n-1}\mathbf 1_A
\end{align}
almost everywhere on $\Omega$. Moreover, if
\eqref{eq:indicator-regularity} holds,
then \eqref{eq:cover-condition} holds with
$B:=\{\mathbb E_{n-1}\mathbf 1_A\geq\frac1R\}$. Indeed,
$B\in\mathcal F_{n-1}$ and, by \eqref{eq:indicator-regularity},
$\mathbb E_{n-1}\mathbf 1_A\geq\frac1R$ almost everywhere on $A$, i.e.,
$\mathbb P(A\setminus B)=0$. Since
$R\,\mathbb E_{n-1}\mathbf 1_A\geq1$ on $B$ and $B\in\mathcal F_{n-1}$,
we also have
\begin{align*}
\mathbb P(B)\leq R\int_B\mathbb E_{n-1}\mathbf 1_A\,d\mathbb P
=R\,\mathbb P(A\cap B)\leq R\,\mathbb P(A).
\end{align*}
It remains to prove that,
if \eqref{eq:cover-condition} holds for any $n\in\mathbb N$ and
$A\in\mathcal F_n$, then so does \eqref{eq:indicator-regularity}.

Fix $n\in\mathbb N$ and $A\in\mathcal F_n$. Let $u$ be a
nonnegative $\mathcal F_{n-1}$-measurable version of
$\mathbb E_{n-1}\mathbf 1_A$, and let $D:=\{0<u<\frac1R\}$. Then
$\mathbb P(A\cap E)=\int_Eu\,d\mathbb P$ for any
$E\in\mathcal F_{n-1}$ and, in particular,
\begin{align}\label{eq:cover-support}
\mathbb P\left(A\cap\{u=0\}\right)=\int_{\{u=0\}}u\,d\mathbb P=0.
\end{align}
Applying
\eqref{eq:cover-condition} with $A$ replaced by $A\cap D$ and then
replacing $B$ by $B\cap D$, we obtain $B\in\mathcal F_{n-1}$ such that
$B\subset D$, $\mathbb P((A\cap D)\setminus B)=0$, and
$\mathbb P(B)\leq R\,\mathbb P(A\cap D)$. Thus,
\begin{align*}
\mathbb P(A\cap D)=\mathbb P(A\cap B)=\int_Bu\,d\mathbb P.
\end{align*}
If
$\mathbb P(B)>0$, then, using $u<\frac1R$ on $B$, we find that
\begin{align*}
\mathbb P(B)\leq R\int_Bu\,d\mathbb P<\mathbb P(B),
\end{align*}
which is a contradiction. Hence, $\mathbb P(B)=0$, and
$\int_Du\,d\mathbb P=\mathbb P(A\cap D)=0$, which implies that
$\mathbb P(D)=0$. Therefore, $u\geq\frac1R$ almost everywhere on
$\{u>0\}$, which, combined with \eqref{eq:cover-support}, implies
\eqref{eq:indicator-regularity}. This completes the proof of Lemma
\ref{lem-r}.
\end{proof}

The following proposition gives the possible values of
$R_{\mathrm{opt}}$ and characterizes the filtrations with
$R_{\mathrm{opt}}\in[1,2)$.

\begin{proposition}\label{prop:R-small}
Let $\{\mathcal F_k\}_{k\in\mathbb Z_+}$ be a filtration. Then the
following assertions hold.
\begin{enumerate}
\item[\textup{(i)}]
If $R_{\mathrm{opt}}<\infty$, then $\{\mathcal F_k\}_{k\in\mathbb Z_+}$
is $R_{\mathrm{opt}}$-regular.

\item[\textup{(ii)}]
Either $R_{\mathrm{opt}}=1$ and $\mathcal F_k=\mathcal F_0$ modulo null
sets for any $k\in\mathbb Z_+$, or $R_{\mathrm{opt}}\in[2,\infty]$.

\item[\textup{(iii)}]
If $R_{\mathrm{opt}}=1$, then \eqref{eq:L1-estimate} holds with
$C=\frac1{-\gamma}$ for any $\gamma\in(-\infty,0)$.
\end{enumerate}
\end{proposition}

\begin{proof}
We first show \textup{(i)}. By Definition \ref{df:regular}, for any
$j\in\mathbb N$, $\{\mathcal F_k\}_{k\in\mathbb Z_+}$ is
$(R_{\mathrm{opt}}+\frac1j)$-regular. Thus, for any $g\in L^1_+$
and $n\in\mathbb N$, there exists a $\mathbb P$-null set $E$ such that,
for any $j\in\mathbb N$ and $x\in\Omega\setminus E$,
\begin{align*}
\mathbb E_ng(x)\leq\left(R_{\mathrm{opt}}+\frac1j\right)
\mathbb E_{n-1}g(x).
\end{align*}
Letting $j\to\infty$, we conclude that
$\{\mathcal F_k\}_{k\in\mathbb Z_+}$ is $R_{\mathrm{opt}}$-regular,
which completes the proof of \textup{(i)}.

To prove \textup{(ii)}, assume that $\{\mathcal F_k\}_{k\in\mathbb Z_+}$ is $R$-regular for
some $R\in[1,2)$. Let $k\in\mathbb N$, $A\in\mathcal F_k$, and
$u:=\mathbb E_{k-1}\mathbf 1_A$. Applying
\eqref{eq:pointwise-regularity}, respectively, with $g:=\mathbf 1_A$ and
$g:=\mathbf 1_{\Omega\setminus A}$, we find that
$\mathbf 1_A\leq Ru$ and $\mathbf 1_{\Omega\setminus A}\leq R(1-u).$
From the first inequality, we infer that $\mathbf 1_A=0$ almost everywhere on
$\{u<\frac1R\}$, and hence
$\mathbb E_{k-1}(\mathbf 1_A\mathbf 1_{\{u<\frac1R\}})
=u\mathbf 1_{\{u<\frac1R\}}=0$, that is, $u=0$ almost everywhere on
$\{u<\frac1R\}$. Similarly, by the second inequality, $u=1$ almost
everywhere on $\{u>1-\frac1R\}$. Since $\frac1R>1-\frac1R$, we deduce
that $u\in\{0,1\}$ almost everywhere. Moreover, $\mathbb P\left(A\cap\{u=0\}\right)=\int_{\{u=0\}}u\,d\mathbb P=0$
and
\begin{align*}
\mathbb P\left((\Omega\setminus A)\cap\{u=1\}\right)
=\int_{\{u=1\}}(1-u)\,d\mathbb P=0.
\end{align*}
Thus, $\mathbb P(A\mathbin{\triangle}\{u=1\})=0$ with
$\{u=1\}\in\mathcal F_{k-1}$. By induction on $k$, we conclude that
$\mathcal F_k=\mathcal F_0$ modulo null sets for any $k\in\mathbb Z_+$.

If $R_{\mathrm{opt}}\in[1,2)$, then $\{\mathcal F_k\}_{k\in\mathbb Z_+}$
is $R$-regular for some $R\in[1,2)$, and hence, using the second paragraph
of this proof, we find that $\mathcal F_k=\mathcal F_0$ modulo null sets for any
$k\in\mathbb Z_+$. Therefore, $\{\mathcal F_k\}_{k\in\mathbb Z_+}$ is
$1$-regular, that is, $R_{\mathrm{opt}}=1$, and hence
\textup{(ii)} holds. Finally, if $R_{\mathrm{opt}}=1$, then, by
\textup{(ii)}, $f^*=|\mathbb E_0f|$ and hence $\|f^*\|_{L^1}\leq\|f\|_{L^1}$, which, together
with Theorem \ref{thm:p-small} with $p=1$, implies
\eqref{eq:L1-estimate} with $C=\frac1{-\gamma}$. This completes the
proof of Proposition \ref{prop:R-small}.
\end{proof}

We next introduce the Bernoulli filtrations, which are used
to show the optimality of the constants and the sharpness of the range
\eqref{eq:negative-range}.

\begin{definition}\label{df:bernoulli}
Let $q\in(0,1)$, $\Omega:=\{0,1\}^{\mathbb N}$, and $\delta_0$ and
$\delta_1$ be the Dirac measures, respectively, at $0$ and $1$. Let
\begin{align*}
\mathbb P:=\bigotimes_{j=1}^\infty\left[q\delta_1+(1-q)\delta_0\right],
\end{align*}
and let $\mathcal F$ be the completion of the product $\sigma$-algebra
on $\Omega$ with respect to $\mathbb P$. Let $\mathcal F_0$ be the
completion of $\{\emptyset,\Omega\}$ and, for any $k\in\mathbb N$, let
$\mathcal F_k$ be the completion of
\begin{align*}
\left\{\left\{x:=\{x_j\}_{j\in\mathbb N}\in\Omega:\
(x_1,\ldots,x_k)\in A\right\}:\ A\subset\{0,1\}^k\right\}.
\end{align*}
Then
$\{\mathcal F_k\}_{k\in\mathbb Z_+}$ is called the \emph{Bernoulli
filtration with parameter $q$}. Moreover, let $Z_0:=\Omega$ and, for
any $k\in\mathbb N$,
\begin{align*}
Z_k:=\left\{x\in\Omega:\ x_1=\cdots=x_k=1\right\}.
\end{align*}
\end{definition}

\begin{lemma}\label{lem:bernoulli}
Let $q\in(0,1)$ and $\{\mathcal F_k\}_{k\in\mathbb Z_+}$ be the
Bernoulli filtration with parameter $q$. Then the following statements
hold.
\begin{enumerate}
\item[\textup{(i)}]
$\{\mathcal F_k\}_{k\in\mathbb Z_+}$ generates $\mathcal F$, and
$\mathbb P(Z_k)=q^k$ for any $k\in\mathbb Z_+$.

\item[\textup{(ii)}]
For any $k\in\mathbb N$,
$\mathbb E_{k-1}\mathbf 1_{\{x\in\Omega:\ x_k=1\}}=q$ and
$\mathbb E_{k-1}\mathbf 1_{Z_k}=q\mathbf 1_{Z_{k-1}}$ almost everywhere.

\item[\textup{(iii)}]
$R_{\mathrm{opt}}=\max\{\frac1q,\frac1{1-q}\}$.
\end{enumerate}
\end{lemma}

\begin{proof}
For any $k\in\mathbb N$ and $w:=(w_1,\ldots,w_k)\in\{0,1\}^k$, let
\begin{align*}
\Omega_w:=\left\{x\in\Omega:\ x_1=w_1,\ldots,x_k=w_k\right\},
\end{align*}
and let $\Omega_\emptyset:=\Omega$ and $\{0,1\}^0:=\{\emptyset\}$. Then,
for any $k\in\mathbb Z_+$, $\{\Omega_w\}_{w\in\{0,1\}^k}$ are pairwise
disjoint sets whose union is $\Omega$,
\begin{align}\label{eq:bernoulli-cell}
\mathbb P(\Omega_w)=\prod_{j=1}^k\left[qw_j+(1-q)(1-w_j)\right]>0,
\quad\forall\,w\in\{0,1\}^k,
\end{align}
and $\mathcal F_k$ is the completion of the $\sigma$-algebra generated by
$\{\Omega_w\}_{w\in\{0,1\}^k}$. Thus, for any $k\in\mathbb Z_+$,
$g\in L^1$, and $w\in\{0,1\}^k$, almost everywhere on
$\Omega_w$,
\begin{align}\label{eq:bernoulli-average}
\mathbb E_kg=\frac{1}{\mathbb P(\Omega_w)}\int_{\Omega_w}g\,d\mathbb P.
\end{align}

We first prove \textup{(i)}. Since the product $\sigma$-algebra on
$\Omega$ is generated by $\{\Omega_w:\ w\in\{0,1\}^k,\ k\in\mathbb N\}$,
it follows that $\{\mathcal F_k\}_{k\in\mathbb Z_+}$ generates
$\mathcal F$. Moreover, for any $k\in\mathbb N$,
$Z_k=\Omega_{(1,\ldots,1)}$ with $(1,\ldots,1)\in\{0,1\}^k$, which,
combined with \eqref{eq:bernoulli-cell}, implies that
$\mathbb P(Z_k)=q^k$. This completes the proof of \textup{(i)}.

Next, we show \textup{(ii)}. Let $k\in\mathbb N$ and
$w\in\{0,1\}^{k-1}$. By \eqref{eq:bernoulli-cell}, we have
$\mathbb P(\Omega_w\cap\{x\in\Omega:\ x_k=1\})=q\mathbb P(\Omega_w)$,
which, together with \eqref{eq:bernoulli-average}, implies that
$\mathbb E_{k-1}\mathbf 1_{\{x\in\Omega:\ x_k=1\}}=q$ almost everywhere
on $\Omega_w$. Moreover, since
$Z_k=Z_{k-1}\cap\{x\in\Omega:\ x_k=1\}$ and
$Z_{k-1}\in\mathcal F_{k-1}$, we infer that
$\mathbb E_{k-1}\mathbf 1_{Z_k}
=\mathbf 1_{Z_{k-1}}\mathbb E_{k-1}\mathbf 1_{\{x\in\Omega:\ x_k=1\}}
=q\mathbf 1_{Z_{k-1}}$ almost everywhere. Thus, \textup{(ii)} holds.

Finally, we prove \textup{(iii)}. Let
$R_q:=\max\{\frac1q,\frac1{1-q}\}$. Let $k\in\mathbb N$,
$w:=(w_1,\ldots,w_k)\in\{0,1\}^k$, and $w':=(w_1,\ldots,w_{k-1})$ with
$w':=\emptyset$ when $k=1$. Then $\Omega_w\subset\Omega_{w'}$ and, by
\eqref{eq:bernoulli-cell},
$\mathbb P(\Omega_{w'})\leq R_q\mathbb P(\Omega_w)$. From this and
\eqref{eq:bernoulli-average}, we deduce that, for any
$g\in L^1_+$, almost everywhere on $\Omega_w$,
\begin{align*}
\mathbb E_kg=\frac{1}{\mathbb P(\Omega_w)}\int_{\Omega_w}g\,d\mathbb P
\leq\frac{R_q}{\mathbb P(\Omega_{w'})}\int_{\Omega_{w'}}g\,d\mathbb P
=R_q\,\mathbb E_{k-1}g.
\end{align*}
Thus, $\{\mathcal F_k\}_{k\in\mathbb Z_+}$ is $R_q$-regular. On the
other hand, if $q\in(0,\frac12]$, then $R_q=\frac1q$ and, for
$g:=\mathbf 1_{\{x\in\Omega:\ x_1=1\}}$, we have $\mathbb E_1g=1$ and
$\mathbb E_0g=q$ on $\{x\in\Omega:\ x_1=1\}$; if $q\in(\frac12,1)$,
then $R_q=\frac1{1-q}$ and, for $g:=\mathbf 1_{\{x\in\Omega:\ x_1=0\}}$,
we have $\mathbb E_1g=1$ and $\mathbb E_0g=1-q$ on
$\{x\in\Omega:\ x_1=0\}$. Therefore, $R_{\mathrm{opt}}=R_q$. This
completes the proof of Lemma \ref{lem:bernoulli}.
\end{proof}

\subsection{Best Constants}\label{sec:best-constants}

For any $\gamma\in(-\infty,0)$ and any filtration
$\mathbb F:=\{\mathcal F_k\}_{k\in\mathbb Z_+}$, let $C_\gamma(\mathbb F)$
be the infimum of all $C\in(0,\infty)$ such that \eqref{eq:L1-estimate}
holds on $\mathbb F$; if $C_\gamma(\mathbb F)<\infty$, then
\eqref{eq:L1-estimate} holds with $C=C_\gamma(\mathbb F)$. For any
$R\in[1,\infty)$ and $\gamma\in(-\infty,0)$, let
$C^{\mathrm{reg}}_{1,\gamma}(R)$ be the infimum of all $C\in(0,\infty)$
such that \eqref{eq:L1-estimate} holds on any $R$-regular
filtration of any probability space. Then
$C_\gamma(\mathbb F)\leq C^{\mathrm{reg}}_{1,\gamma}(R)$ for any
$R$-regular filtration $\mathbb F$. Moreover, by Definition
\ref{df:regular} and Proposition \ref{prop:R-small}\textup{(i)}, a
filtration is $R$-regular if and only if $R_{\mathrm{opt}}\leq R$.

For any $R\in[2,\infty)$ and $\gamma\in(-\infty,-\log_2R)$, let
\begin{align}\label{eq:regular-l1-parameters}
\eta:=\frac{2^{-\gamma}}R,\quad
n:=\left\lfloor\frac{-\gamma}{-\gamma-\log_2R}\right\rfloor,
\ \ \mathrm{and}\ \
B_{\gamma,R}:=n+\frac{2^{-\gamma}-\eta^n}{2^{-\gamma}-R}.
\end{align}
Then $\eta>1$ because $\gamma<-\log_2R$. For any $y\in[0,\infty)$, let
\begin{align*}
\psi(y):=\begin{cases}
\displaystyle\frac{[\min\{y,1\}-2^{\gamma}]_+}{y}&\text{if }y\in(0,\infty),\\
0&\text{if }y=0.
\end{cases}
\end{align*}

We then have the following conclusion.
\begin{lemma}\label{lem:regular-l1-sequence}
Let $R\in[2,\infty)$, $\gamma\in(-\infty,-\log_2R)$, and
$\{y_k\}_{k\in\mathbb Z_+}\subset[0,\infty)$ satisfy
$y_{k+1}\leq\frac{y_k}\eta$ for any $k\in\mathbb Z_+$. Then
\begin{align}\label{eq:iterated-cover}
\sum_{k\in\mathbb Z_+}\psi(y_k)\leq B_{\gamma,R}.
\end{align}
Moreover, the constant $B_{\gamma,R}$ in \eqref{eq:iterated-cover} is
optimal.
\end{lemma}

\begin{proof}
From the definition of $\psi$, we infer that $\psi$ is nondecreasing on $[0,1]$ and
$\psi(y)=\frac{1-2^{\gamma}}{y}$ for any $y\in[1,\infty)$. Since
$y_k\leq\eta^{-k}y_0$ for any $k\in\mathbb Z_+$, we may let
\begin{align*}
k_0:=\min\left\{k\in\mathbb Z_+:\ y_k<1\right\}
\ \ \mathrm{and}\ \
u:=\max\left\{1,\eta y_{k_0}\right\}\in[1,\eta).
\end{align*}
If $k_0\in\mathbb N$, then $y_{k_0-1}\geq u$, and hence
$y_k\geq u\eta^{k_0-1-k}\geq1$ for any $k\in\{0,\ldots,k_0-1\}$.
Moreover, $y_k\leq\eta^{k_0-k}y_{k_0}\leq u\eta^{k_0-1-k}<1$ for any
$k\in\mathbb Z_+\cap[k_0,\infty)$. From these and the various monotonicities of
$\psi$ on $[0,1]$ and on $[1,\infty)$, we deduce that
\begin{align}\label{eq:sequence-shift}
\sum_{k\in\mathbb Z_+}\psi(y_k)\leq\sum_{j\in\mathbb Z}\psi
\left(u\eta^{-j}\right).
\end{align}
For any $v\in[1,\eta)$, let
$\ell_v:=\lfloor\frac{\log(2^{-\gamma}v)}{\log\eta}\rfloor$ and
\begin{align*}
T(v):=\ell_v+\frac{2^{-\gamma}-\eta^{\ell_v}}{(2^{-\gamma}-R)v}.
\end{align*}
Then $\psi(v\eta^{-j})=0$ for any $j\in\mathbb Z\cap(\ell_v,\infty)$,
and a direct calculation gives
\begin{align}\label{eq:sequence-sum}
\sum_{j\in\mathbb Z}\psi\left(v\eta^{-j}\right)
=\frac{1-2^{\gamma}}{v}\sum_{j\in\mathbb Z\cap(-\infty,0]}\eta^j
+\sum_{j=1}^{\ell_v}\left(1-\frac{2^\gamma\eta^j}{v}\right)
=T(v).
\end{align}
Since $\eta^n\leq2^{-\gamma}<\eta^{n+1}$, we have $\ell_v=n$ when
$v\in[1,2^\gamma\eta^{n+1})$ and $\ell_v=n+1$ when
$v\in[2^\gamma\eta^{n+1},\eta)$, where $[2^\gamma\eta^{n+1},\eta)$ may
be empty. Thus, $T$ is nonincreasing on $[1,2^\gamma\eta^{n+1})$
because $2^{-\gamma}-\eta^n\geq0$, and increasing on $[2^\gamma\eta^{n+1},\eta)$
because $2^{-\gamma}-\eta^{n+1}<0$. Moreover, $T$ is continuous at
$2^\gamma\eta^{n+1}$, $T(1)=B_{\gamma,R}$, and
$\lim_{v\to\eta^-}T(v)=B_{\gamma,R}$ because $R\eta=2^{-\gamma}$. Therefore,
$T(v)\leq B_{\gamma,R}$ for any $v\in[1,\eta)$, which, combined with
\eqref{eq:sequence-shift} and \eqref{eq:sequence-sum} with $v=u$,
shows \eqref{eq:iterated-cover}.

Finally, for any $M\in\mathbb Z_+$, the sequence
$\{\eta^{M-k}\}_{k\in\mathbb Z_+}$ satisfies the assumption of the
present lemma and, by the monotone convergence theorem and
\eqref{eq:sequence-sum} with $v=1$,
\begin{align*}
\lim_{M\to\infty}\sum_{k\in\mathbb Z_+}\psi\left(\eta^{M-k}\right)
=\lim_{M\to\infty}\sum_{j\in\mathbb Z\cap[-M,\infty)}\psi
\left(\eta^{-j}\right)
=T(1)=B_{\gamma,R}.
\end{align*}
Thus, the constant $B_{\gamma,R}$ in \eqref{eq:iterated-cover} is
optimal. This completes the proof of Lemma
\ref{lem:regular-l1-sequence}.
\end{proof}

The following theorem determines $C^{\mathrm{reg}}_{1,\gamma}(R)$
except for the case where $R\in[2,\infty)$ and
$\gamma\in[-\log_2R,0)$, which is treated in Proposition
\ref{prop:bernoulli-all-R} below.

\begin{theorem}\label{thm:regular-l1-optimal-constant}
Let $R\in[1,\infty)$ and $\gamma\in(-\infty,0)$. Then the following
assertions hold.
\begin{enumerate}
\item[\textup{(i)}]
If $R\in[1,2)$, then $C^{\mathrm{reg}}_{1,\gamma}(R)=\frac1{-\gamma}$.

\item[\textup{(ii)}]
If $R\in[2,\infty)$ and $\gamma\in(-\infty,-\log_2R)$, then
\begin{align}\label{eq:regular-l1-best-constant}
C^{\mathrm{reg}}_{1,\gamma}(R)=\frac{B_{\gamma,R}}{-\gamma}.
\end{align}
Moreover, $C_\gamma(\mathbb F)\leq\frac{B_{\gamma,R}}{-\gamma}$ for any
$R$-regular filtration $\mathbb F:=\{\mathcal F_k\}_{k\in\mathbb Z_+}$,
and $C_\gamma(\mathbb F)=\frac{B_{\gamma,R}}{-\gamma}$ if, in addition,
there exist sets $\{Z_k\}_{k\in\mathbb Z_+}$ such that $Z_0=\Omega$ and,
for any $k\in\mathbb Z_+$,
\begin{align}\label{eq:nested-atoms}
Z_k\in\mathcal F_k\ \ \mathrm{and}\ \
\mathbb E_k\mathbf 1_{Z_{k+1}}=\frac1R\mathbf 1_{Z_k}\
\text{almost everywhere}.
\end{align}
\end{enumerate}
\end{theorem}

\begin{proof}
We first prove \textup{(i)}. Let $R\in[1,2)$ and $\mathbb F$ be an
$R$-regular filtration. Then $R_{\mathrm{opt}}\leq R<2$ and hence, using
Proposition \ref{prop:R-small}\textup{(ii)}, we find that $R_{\mathrm{opt}}=1$. From
this and Proposition \ref{prop:R-small}\textup{(iii)}, it follows that
\eqref{eq:L1-estimate} holds on $\mathbb F$ with $C=\frac1{-\gamma}$.
Moreover, by Corollary \ref{cor:two-sided-all-p} with $p=1$ and $f_k:=1$
for any $k\in\mathbb Z_+$, \eqref{eq:L1-estimate} with
$C=\frac1{-\gamma}$ becomes an equality for $f:=\mathbf 1_\Omega$.
Therefore, $C^{\mathrm{reg}}_{1,\gamma}(R)=\frac1{-\gamma}$.

Next, we show \textup{(ii)}. Let $R\in[2,\infty)$ and
$\gamma\in(-\infty,-\log_2R)$. We first prove \eqref{eq:L1-estimate}
with $C=\frac{B_{\gamma,R}}{-\gamma}$ on any $R$-regular filtration
$\mathbb F$. Since $|\mathbb E_kf|\leq\mathbb E_k|f|$ for any
$k\in\mathbb Z_+$, from Lemma \ref{lem:theta-independence},
we infer that it suffices to consider
$f\geq0$ and $\theta=1$. Fix $\lambda\in(0,\infty)$. For any
$k\in\mathbb Z_+$, let $y_k:=\frac{\mathbb E_kf}{\lambda 2^{-k\gamma}}$. From the
$R$-regularity, we deduce that there exists a $\mathbb P$-null set $E$ such that
$\mathbb E_{k+1}f\leq R\,\mathbb E_kf$ on $\Omega\setminus E$ for any
$k\in\mathbb Z_+$, and hence $y_{k+1}\leq\frac{y_k}{\eta}$ on
$\Omega\setminus E$ for any $k\in\mathbb Z_+$. Using
\eqref{eq:localization}, Tonelli's theorem, and the change of variables
$s=t^\gamma$ on each $I_k$, we conclude that
\begin{align}\label{eq:bad-set-sum}
&-\gamma\lambda\mu_\gamma\left(\left\{(x,t)\in\Omega\times(0,\infty):\
\frac{\mathcal M_1(f)(x,t)}{t^\gamma}>\lambda\right\}\right)\notag\\
&\quad=\sum_{k\in\mathbb Z_+}\mathbb E
\left(\min\left\{\mathbb E_kf,\lambda 2^{-k\gamma}\right\}-\lambda 2^{(1-k)\gamma}\right)_+
=\sum_{k\in\mathbb Z_+}\mathbb E\left(\mathbb E_kf\,\psi(y_k)\right).
\end{align}
Since $\psi(y_k)$ is bounded and $\mathcal F_k$-measurable, we have
$\mathbb E(\mathbb E_kf\,\psi(y_k))=\mathbb E(f\psi(y_k))$ for any
$k\in\mathbb Z_+$. From this, \eqref{eq:bad-set-sum}, and Lemma
\ref{lem:regular-l1-sequence}, we infer that
\begin{align}\label{eq:bad-set-bound}
-\gamma\lambda\mu_\gamma\left(\left\{(x,t)\in\Omega\times(0,\infty):\
\frac{\mathcal M_1(f)(x,t)}{t^\gamma}>\lambda\right\}\right)
=\mathbb E\left(f\sum_{k\in\mathbb Z_+}\psi(y_k)\right)
\leq B_{\gamma,R}\|f\|_{L^1}.
\end{align}
Thus, we obtain
\eqref{eq:L1-estimate} with $C=\frac{B_{\gamma,R}}{-\gamma}$, and hence
$C_\gamma(\mathbb F)\leq\frac{B_{\gamma,R}}{-\gamma}$ and
$C^{\mathrm{reg}}_{1,\gamma}(R)\leq\frac{B_{\gamma,R}}{-\gamma}$.

We next assume that $\mathbb F$ is $R$-regular and that
$\{Z_k\}_{k\in\mathbb Z_+}$ satisfies $Z_0=\Omega$ and
\eqref{eq:nested-atoms}. For any $M\in\mathbb Z_+$, let
$f_M:=R^{M+n}\mathbf 1_{Z_{M+n}}$.
Using \eqref{eq:nested-atoms} and
$Z_{N-1}\in\mathcal F_{N-1}$, we find that, for any $N\in\mathbb N$ and
$k\in\{0,\ldots,N-1\}$,
$\mathbb E_k\mathbf 1_{Z_N}=\mathbb E_k(\mathbb E_{N-1}\mathbf 1_{Z_N})
=\frac1R\mathbb E_k\mathbf 1_{Z_{N-1}}$, and hence, by induction,
\begin{align}\label{eq:nested-iterated}
\mathbb E_k\mathbf 1_{Z_N}=R^{k-N}\mathbf 1_{Z_k},
\quad\forall\,N\in\mathbb Z_+,\ k\in\{0,\ldots,N\}.
\end{align}
Since $\Omega\setminus Z_k\in\mathcal F_k$, it follows from
\eqref{eq:nested-iterated} that
\begin{align*}
\mathbb P\left(Z_N\setminus Z_k\right)
=\int_{\Omega\setminus Z_k}\mathbb E_k\mathbf 1_{Z_N}\,d\mathbb P
=0,
\end{align*}
that is, $Z_N\subset Z_k$ up to a null set. Using this,
\eqref{eq:nested-iterated}, and $Z_0=\Omega$, we conclude that
$\|f_M\|_{L^1}=R^{M+n}\mathbb E(\mathbb E_0\mathbf 1_{Z_{M+n}})=1$ and that,
almost everywhere on $Z_{M+n}$,
$\mathbb E_kf_M=R^k\mathbf 1_{Z_k}=R^k$ for any
$k\in\{0,\ldots,M+n\}$.
Moreover, since $Z_{M+n}\in\mathcal F_{M+n}$, we have
$\mathbb E_kf_M=f_M$ for any $k\in\mathbb N\cap(M+n,\infty)$. Thus,
with $\lambda:=\eta^{-M}$, almost everywhere on $Z_{M+n}$, we find that $y_k=\eta^{M-k}$ for
any $k\in\{0,\ldots,M+n\}$ and $y_k=\eta^{-n}2^{(k-M-n)\gamma}\leq2^\gamma$ for
any $k\in\mathbb N\cap(M+n,\infty)$, which implies that $\psi(y_k)=0$
for any $k\in\mathbb N\cap(M+n,\infty)$. In addition, $\psi(\eta^{-j})=0$
for any $j\in\mathbb Z\cap[n+1,\infty)$ because $2^{-\gamma}<\eta^{n+1}$. From
these, the identity in \eqref{eq:bad-set-bound}, $\mathbb Ef_M=1$, and
\eqref{eq:sequence-sum} with $v=1$, we deduce that
\begin{align*}
&-\gamma\eta^{-M}\mu_\gamma\left(\left\{(x,t)\in\Omega\times(0,\infty):\
\frac{\mathcal M_1(f_M)(x,t)}{t^\gamma}>\eta^{-M}\right\}\right)\\
&\quad=\sum_{j=-M}^n\psi\left(\eta^{-j}\right)\to T(1)=B_{\gamma,R}
\end{align*}
as $M\to\infty$. Since $\|f_M\|_{L^1}=1$, we have
$C_\gamma(\mathbb F)\geq\frac{B_{\gamma,R}}{-\gamma}$, and hence
$C_\gamma(\mathbb F)=\frac{B_{\gamma,R}}{-\gamma}$. Finally, by Lemma
\ref{lem:bernoulli}, the Bernoulli filtration with parameter $\frac1R$
is $R$-regular and satisfies
\eqref{eq:nested-atoms} with $\{Z_k\}_{k\in\mathbb Z_+}$ as in
Definition \ref{df:bernoulli}. Thus,
$C^{\mathrm{reg}}_{1,\gamma}(R)\geq\frac{B_{\gamma,R}}{-\gamma}$, which
completes the proof of Theorem \ref{thm:regular-l1-optimal-constant}.
\end{proof}

Using Theorem \ref{thm:regular-l1-optimal-constant}, we obtain the
following estimates and limits of $C^{\mathrm{reg}}_{1,\gamma}(R)$.

\begin{corollary}\label{cor:regular-l1-asymptotic}
Let $R\in[2,\infty)$. Then the following statements hold.
\begin{enumerate}
\item[\textup{(i)}]
For any $\gamma\in(-\infty,-\log_2R)$,
\begin{align*}
\frac{1}{-\gamma-\log_2R}
\leq C^{\mathrm{reg}}_{1,\gamma}(R)
<\frac{1}{-\gamma-\log_2R}+\frac1{-\gamma}.
\end{align*}

\item[\textup{(ii)}]
\begin{align*}
\lim_{\gamma\to(-\log_2R)^-}\left(-\gamma-\log_2R\right)
C^{\mathrm{reg}}_{1,\gamma}(R)=1
\ \ \mathrm{and}\ \
\lim_{\gamma\to-\infty}(-\gamma)C^{\mathrm{reg}}_{1,\gamma}(R)
=2-\frac1R.
\end{align*}
\end{enumerate}
\end{corollary}

\begin{proof}
Let $\delta:=\frac{-\gamma}{-\gamma-\log_2R}-n\in[0,1)$. From
$2^{-\gamma}=\eta^{n+\delta}$, $R=\eta^{n+\delta-1}$, and
\eqref{eq:regular-l1-parameters}, we infer that
\begin{align*}
B_{\gamma,R}=n+\frac{1-\eta^{-\delta}}{1-\eta^{-1}}.
\end{align*}
Using the concavity of $s\mapsto1-\eta^{-s}$ on $[0,1]$, we find that
$\delta\leq\frac{1-\eta^{-\delta}}{1-\eta^{-1}}<1$,
and hence
$n+\delta\leq B_{\gamma,R}<n+\delta+1.$
From this, \eqref{eq:regular-l1-best-constant}, and
$\frac{n+\delta}{-\gamma}=\frac{1}{-\gamma-\log_2R}$, we deduce \textup{(i)},
which further implies the first limit in \textup{(ii)}. When
$\gamma\in(-\infty,-2\log_2R)$, we have $n=1$, and hence
\begin{align*}
B_{\gamma,R}=1+\frac{2^{-\gamma}(1-R^{-1})}{2^{-\gamma}-R}\to2-\frac1R
\end{align*}
as $\gamma\to-\infty$, which shows the second limit in \textup{(ii)}.
This completes the proof of Corollary \ref{cor:regular-l1-asymptotic}.
\end{proof}

\subsection{Sharpness of the Range of
\texorpdfstring{$\gamma$}{gamma}}\label{sec:sharpness}

In this subsection, we prove that the range \eqref{eq:negative-range} is
sharp, and then complete the proof of Theorem \ref{thm:two-sided-main}. We
first give a sufficient condition for the failure of
\eqref{eq:L1-estimate}.

\begin{lemma}\label{lem:sharpness-nested-events}
Let $R\in[2,\infty)$ and $\{\mathcal F_k\}_{k\in\mathbb Z_+}$ be a
filtration such that, for any $k\in\mathbb N$, there exists
$A_k\in\mathcal F_k$ satisfying $\mathbb E_{k-1}\mathbf 1_{A_k}=\frac1R$
almost everywhere. Then, for any $\gamma\in[-\log_2R,0)$, there exists a
nonnegative function $f\in L^1$ such that, for any
$\theta\in(0,\infty)$,
\begin{align}\label{eq:nested-events}
\left\|\frac{\mathcal M_\theta(f)}{t^\gamma}\right\|_
{L^{1,\infty}(\mu_\gamma)}=\infty.
\end{align}
\end{lemma}

\begin{proof}
By Lemma \ref{lem:theta-independence}, it suffices to consider
$\theta=1$. For any $k\in\mathbb Z_+$, let
$\nu_k:=\lfloor\frac{-k\gamma}{\log_2R}\rfloor$. Since
$\frac{-\gamma}{\log_2R}\in(0,1]$, we deduce that
$\nu_k-\nu_{k-1}\in\{0,1\}$ for any $k\in\mathbb N$. Let $U_0:=\Omega$ and,
for any $k\in\mathbb N$,
\begin{align*}
U_k:=\begin{cases}
U_{k-1}\cap A_k&\text{if }\nu_k=\nu_{k-1}+1,\\
U_{k-1}&\text{if }\nu_k=\nu_{k-1}.
\end{cases}
\end{align*}
Then, for any $k\in\mathbb N$, $U_k\in\mathcal F_k$ and
$\mathbb E_{k-1}\mathbf 1_{U_k}=R^{\nu_{k-1}-\nu_k}\mathbf 1_{U_{k-1}}$
almost everywhere. From this, and
$\nu_k\leq\frac{-k\gamma}{\log_2R}<\nu_k+1$, we infer that, for any
$k\in\mathbb Z_+$ and $j\in\mathbb Z_+\cap[k,\infty)$,
\begin{align}\label{eq:nested-probabilities}
\mathbb E_k\mathbf 1_{U_j}=R^{\nu_k-\nu_j}\mathbf 1_{U_k}
\ \ \mathrm{and}\ \
2^{k\gamma}\leq\mathbb P(U_k)=R^{-\nu_k}<R2^{k\gamma}.
\end{align}
Let
\begin{align*}
f:=\sum_{j\in\mathbb N}\frac{\mathbf 1_{U_j}}{j^{\frac32}\mathbb P(U_j)}.
\end{align*}
Then $\|f\|_{L^1}=\sum_{j\in\mathbb N}j^{-\frac32}<\infty$. By
\eqref{eq:nested-probabilities} and the monotone convergence theorem for
conditional expectations, we find that, for any $k\in\mathbb N$,
\begin{align}\label{eq:nested-lower}
\mathbb E_kf\geq R^{\nu_k}\sum_{j=k}^\infty j^{-\frac32}
\geq\frac2Rk^{-\frac12}2^{-k\gamma}
\end{align}
almost everywhere on $U_k$.
Fix $N\in\mathbb N$. Since $t^\gamma\leq2^{-k\gamma}$ for any
$k\in\mathbb Z_+$ and $t\in I_k$, from \eqref{eq:nested-lower} and
\eqref{eq:localization}, it follows that, for any $k\in\{1,\ldots,N\}$,
almost every $x\in U_k$, and any $t\in I_k$,
$\frac{\mathcal M_1(f)(x,t)}{t^\gamma}>R^{-1}N^{-\frac12}$. Using this, the
pairwise disjointness of $\{U_k\times I_k\}_{k=1}^N$,
\eqref{eq:interval-mass}, and \eqref{eq:nested-probabilities}, we
conclude that
\begin{align*}
&R^{-1}N^{-\frac12}\mu_\gamma\left(\left\{(x,t)\in\Omega\times
(0,\infty):\ \frac{\mathcal M_1(f)(x,t)}{t^\gamma}>R^{-1}N^{-\frac12}\right\}
\right)\\
&\quad\geq\frac{2^\gamma-1}{\gamma}R^{-1}N^{-\frac12}
\sum_{k=1}^N2^{-k\gamma}\mathbb P(U_k)
\geq\frac{2^\gamma-1}{R\gamma}N^{\frac12}.
\end{align*}
Letting $N\to\infty$, we obtain \eqref{eq:nested-events}. This
completes the proof of Lemma \ref{lem:sharpness-nested-events}.
\end{proof}

We first apply Lemma \ref{lem:sharpness-nested-events} to the Bernoulli
filtrations.

\begin{proposition}\label{prop:bernoulli-all-R}
Let $R\in[2,\infty)$ and $\{\mathcal F_k\}_{k\in\mathbb Z_+}$ be the
Bernoulli filtration with parameter $\frac1R$. Then
$R_{\mathrm{opt}}=R$ and the following assertions hold.
\begin{enumerate}
\item[\textup{(i)}]
Among $\gamma\in(-\infty,0)$, \eqref{eq:L1-estimate} holds on
$\{\mathcal F_k\}_{k\in\mathbb Z_+}$ with some $C\in(0,\infty)$ if and
only if $\gamma\in(-\infty,-\log_2R)$.

\item[\textup{(ii)}]
$C^{\mathrm{reg}}_{1,\gamma}(R)=\infty$ for any
$\gamma\in[-\log_2R,0)$.
\end{enumerate}
\end{proposition}

\begin{proof}
By Lemma \ref{lem:bernoulli}, we have $R_{\mathrm{opt}}=R$ and
$\mathbb E_{k-1}\mathbf 1_{\{x\in\Omega:\ x_k=1\}}=\frac1R$ almost
everywhere for any $k\in\mathbb N$. Using this and Lemma
\ref{lem:sharpness-nested-events}, we find that \eqref{eq:L1-estimate} fails on
$\{\mathcal F_k\}_{k\in\mathbb Z_+}$ with any $C\in(0,\infty)$ for any
$\gamma\in[-\log_2R,0)$, which shows \textup{(ii)} and the necessity
in \textup{(i)}. The sufficiency in \textup{(i)} follows from Theorem
\ref{thm:regular-l1-optimal-constant}\textup{(ii)}. This completes the
proof of Proposition \ref{prop:bernoulli-all-R}.
\end{proof}

We next prove that the constant in Theorem
\ref{thm:regular-l1-optimal-constant}\textup{(ii)} and the range
\eqref{eq:negative-range} are also sharp on the $m$-adic filtration on
$[0,1)^d$, which is the martingale analogue of the dyadic cubes on
$\mathbb R^d$.

\begin{theorem}\label{thm:sharp-necessity}
Let $m\in\mathbb N\cap[2,\infty)$, $d\in\mathbb N$, $\Omega:=[0,1)^d$
be equipped with the Lebesgue measure, and
$\mathbb F:=\{\mathcal F_k\}_{k\in\mathbb Z_+}$, where, for any
$k\in\mathbb Z_+$, $\mathcal F_k$ is the completion of the
$\sigma$-algebra generated by
\begin{align*}
\left\{\prod_{i=1}^d\left[j_im^{-k},(j_i+1)m^{-k}\right):\
(j_1,\ldots,j_d)\in\{0,\ldots,m^k-1\}^d\right\}.
\end{align*}
Then $R_{\mathrm{opt}}=m^d$ and the following statements hold.
\begin{enumerate}
\item[\textup{(i)}]
For any $\gamma\in(-\infty,-d\log_2m)$,
$C_\gamma(\mathbb F)=C^{\mathrm{reg}}_{1,\gamma}(m^d)
=\frac{B_{\gamma,m^d}}{-\gamma}$.

\item[\textup{(ii)}]
For any $\gamma\in[-d\log_2m,0)$, there exists a nonnegative function
$f\in L^1$ such that, for any $\theta\in(0,\infty)$,
\begin{align*}
\left\|\frac{\mathcal M_\theta(f)}{t^\gamma}\right\|_
{L^{1,\infty}(\mu_\gamma)}=\infty.
\end{align*}
\end{enumerate}
\end{theorem}

\begin{proof}
For any $k\in\mathbb N$ and $(j_1,\ldots,j_d)\in\{0,\ldots,m^k-1\}^d$,
the cube $\prod_{i=1}^d[j_im^{-k},(j_i+1)m^{-k})$ is contained in
$\prod_{i=1}^d[l_im^{1-k},(l_i+1)m^{1-k})$ with
$l_i:=\lfloor\frac{j_i}m\rfloor$ for any $i\in\{1,\ldots,d\}$, whose
Lebesgue measure is $m^d$ times as large. Thus, for any $k\in\mathbb N$
and $g\in L^1_+$, $\mathbb E_kg\leq m^d\,\mathbb E_{k-1}g$
almost everywhere, and the equality holds on $[0,m^{-k})^d$ when
$g:=\mathbf 1_{[0,m^{-k})^d}$. Therefore, $R_{\mathrm{opt}}=m^d$.

For any $k\in\mathbb Z_+$, let $Z_k:=[0,m^{-k})^d$. Then $Z_0=\Omega$
and, for any $k\in\mathbb Z_+$, $Z_k\in\mathcal F_k$ and
$\mathbb E_k\mathbf 1_{Z_{k+1}}=m^{-d}\mathbf 1_{Z_k}$ almost
everywhere, that is, \eqref{eq:nested-atoms} holds with $R:=m^d$. From
this and Theorem \ref{thm:regular-l1-optimal-constant}\textup{(ii)}, we
infer \textup{(i)}.

For any $k\in\mathbb N$, let
\begin{align*}
A_k:=\bigcup_{(l_1,\ldots,l_d)\in\{0,\ldots,m^{k-1}-1\}^d}\
\prod_{i=1}^d\left[l_im^{1-k},l_im^{1-k}+m^{-k}\right).
\end{align*}
Then $A_k\in\mathcal F_k$ and
$\mathbb E_{k-1}\mathbf 1_{A_k}=m^{-d}$ almost everywhere. Using this and
Lemma \ref{lem:sharpness-nested-events} with $R:=m^d$, we obtain
\textup{(ii)}. This completes the proof of Theorem
\ref{thm:sharp-necessity}.
\end{proof}

We now complete the proof of Theorem \ref{thm:two-sided-main}.

\begin{proof}[Proof of Theorem \ref{thm:two-sided-main}]
By Lemma \ref{lem:theta-independence}, the supremum over
$\theta\in(0,\infty)$ in \eqref{eq:main-lower}, \eqref{eq:main-upper},
and \eqref{eq:main-regular} can be removed by taking $\theta=1$.

We first show \textup{(i)}. Assume that $\{\mathcal F_k\}_{k\in\mathbb Z_+}$
generates $\mathcal F$. Then $\mathbb E_kf\to f$ almost
everywhere as $k\to\infty$. Applying Corollary \ref{cor:two-sided-all-p}
to $\{\mathbb E_kf\}_{k\in\mathbb Z_+}$ yields \eqref{eq:main-lower}.
Moreover, for $f:=\mathbf 1_\Omega$, we have $\mathbb E_kf=1$ for any
$k\in\mathbb Z_+$, and hence
$\mathcal M_1(f)(x,t)=\mathbf 1_{(0,2)}(t)\leq1$ for any
$(x,t)\in\Omega\times(0,\infty)$. From this,
\eqref{eq:intro-weak-identity} with $g:=\mathbf 1_\Omega$, and
\eqref{eq:main-lower}, we deduce that
\begin{align*}
\left\|\frac{\mathcal M_1(f)}{t^{\gamma/p}}\right\|_
{L^{p,\infty}(\mu_\gamma)}^p=\frac1{|\gamma|}
=\frac1{|\gamma|}\|f\|_{L^p}^p.
\end{align*}
Thus, the constant $\frac1{|\gamma|}$ in \eqref{eq:main-lower} is
optimal for any generating filtration.

We next prove \textup{(ii)}. When $p\in[1,\infty)$ and
$\gamma\in(0,\infty)$, by Proposition \ref{prop:positive-norm-identity},
\eqref{eq:main-upper} holds with $C=C_{p,\gamma}=\frac1\gamma$, and
$C_{p,\gamma}$ is the best constant. When $p\in(1,\infty)$ and
$\gamma\in(-\infty,0)$, using Theorem \ref{thm:exact-negative-constant}, we find that
\eqref{eq:main-upper} holds with $C=C_{p,\gamma}=\frac{B_{p,\gamma}}{-\gamma}$,
and $C_{p,\gamma}$ is the best constant over all probability
spaces and their filtrations. When $p\in(0,1)$, the
estimate \eqref{eq:main-upper} fails with any $C\in(0,\infty)$ on the
filtration in Proposition \ref{prop:p-small-sharp} by Proposition
\ref{prop:p-small-sharp}\textup{(ii)}. When $p=1$ and
$\gamma\in(-\infty,0)$, let $R:=\max\{2,2^{-\gamma}\}$. Then
$\gamma\in[-\log_2R,0)$, and hence, by
Proposition \ref{prop:bernoulli-all-R}, \eqref{eq:main-upper} fails with
any $C\in(0,\infty)$ on the Bernoulli filtration with parameter $\frac1R$.

Finally, we show \textup{(iii)}. From Proposition
\ref{prop:R-small}\textup{(i)}, we infer that $\{\mathcal F_k\}_{k\in\mathbb Z_+}$ is
$R_{\mathrm{opt}}$-regular. Using this, the definition of
$C^{\mathrm{reg}}_{1,\gamma}(R_{\mathrm{opt}})$, and Theorem
\ref{thm:regular-l1-optimal-constant}, we conclude that \eqref{eq:main-regular} holds
and $C^{\mathrm{reg}}_{1,\gamma}(R_{\mathrm{opt}})$ is the best constant
in \eqref{eq:main-regular} over all probability spaces and their
$R_{\mathrm{opt}}$-regular filtrations. From Proposition \ref{prop:R-small}\textup{(ii)}, we deduce that
either $R_{\mathrm{opt}}=1$ or $R_{\mathrm{opt}}\in[2,\infty]$. If
$R_{\mathrm{opt}}=1$, then \eqref{eq:negative-range} becomes
$\gamma\in(-\infty,0)$. If $R_{\mathrm{opt}}\in[2,\infty)$, then, by Proposition
\ref{prop:bernoulli-all-R}, the Bernoulli filtration with parameter
$\frac1{R_{\mathrm{opt}}}$ has the optimal
regularity constant $R_{\mathrm{opt}}$, and \eqref{eq:main-regular}
with $C^{\mathrm{reg}}_{1,\gamma}(R_{\mathrm{opt}})$ replaced by any
positive constant fails on this Bernoulli filtration for any
$\gamma\in[-\log_2R_{\mathrm{opt}},0)$. Thus, the range
\eqref{eq:negative-range} is sharp. This completes the proof of Theorem
\ref{thm:two-sided-main}.
\end{proof}

\section{Arbitrary Filtrations}\label{sec:nonregular}

In this section, for any $\gamma\in(-\infty,0)$, we study
\eqref{eq:L1-estimate} on a given filtration $\mathbb F$ without assuming
its regularity. We first establish a necessary and sufficient condition for
\eqref{eq:L1-estimate} via stopping times in Subsection \ref{sub:4-1}. We
then prove that the regularity of $\mathbb F$ is not necessary for
\eqref{eq:L1-estimate} in Subsection \ref{sub:4-2}. Finally, in Subsection
\ref{sub:4-3}, we construct a strictly increasing nonregular filtration on
which \eqref{eq:L1-estimate} holds if and only if
$\gamma\in(-\infty,-1)$.

\subsection{A Characterization via Stopping Times}\label{sub:4-1}

In this subsection, we characterize \eqref{eq:L1-estimate} on a given
filtration via stopping times. We first show that
\eqref{eq:L1-estimate} is equivalent to a discrete estimate.

\begin{lemma}\label{lem:discrete-weak}
Let $\gamma\in(-\infty,0)$ and $\mathbb F$ be a filtration. For any
$c\in(0,\infty)$, consider the following estimate on $\mathbb F$: for
any $f\in L^1_+$, $\lambda\in(0,\infty)$, and
$N\in\mathbb Z_+$,
\begin{align}\label{eq:discrete-endpoint-testing}
\lambda\sum_{k=0}^N2^{-k\gamma}\mathbb P\left(\left\{
\frac{\mathbb E_kf}{2^{-k\gamma}}>\lambda\right\}\right)
\leq c\|f\|_{L^1}.
\end{align}
Then the following assertions hold.
\begin{enumerate}
\item[\textup{(i)}]
If $C_\gamma(\mathbb F)<\infty$, then
\eqref{eq:discrete-endpoint-testing} holds with
$c=\frac{-\gamma}{1-2^\gamma}C_\gamma(\mathbb F)$.

\item[\textup{(ii)}]
If \eqref{eq:discrete-endpoint-testing} holds with some
$c\in(0,\infty)$, then $C_\gamma(\mathbb F)\leq c\log2$.
\end{enumerate}
\end{lemma}

\begin{proof}
Since $|\mathbb E_kf|\leq\mathbb E_k|f|$ for any $k\in\mathbb Z_+$, by
Lemma \ref{lem:theta-independence} it suffices to consider $f\in L^1_+$
and $\theta=1$ in \eqref{eq:L1-estimate}. Fix $f\in L^1_+$ and
$\lambda\in(0,\infty)$. Using \eqref{eq:localization}, Tonelli's
theorem, and the changes of variables first $s=t^\gamma$ and then
$s=2^{-k\gamma}u$ on each $I_k$, we obtain
\begin{align}\label{eq:stopping-level-integral}
&-\gamma\lambda\mu_\gamma\left(\left\{(x,t)\in\Omega\times(0,\infty):\
\frac{\mathcal M_1(f)(x,t)}{t^\gamma}>\lambda\right\}\right)\notag\\
&\quad=\lambda\sum_{k\in\mathbb Z_+}\int_{2^{(1-k)\gamma}}^{2^{-k\gamma}}
\mathbb P\left(\left\{\mathbb E_kf>\lambda s\right\}\right)\,ds
=\lambda\int_{2^\gamma}^1\sum_{k\in\mathbb Z_+}2^{-k\gamma}
\mathbb P\left(\left\{\frac{\mathbb E_kf}{2^{-k\gamma}}>\lambda u\right\}\right)\,du.
\end{align}
We first prove \textup{(i)}. By \eqref{eq:stopping-level-integral} and
$\mathbb P(\{\frac{\mathbb E_kf}{2^{-k\gamma}}>\lambda u\})\geq
\mathbb P(\{\frac{\mathbb E_kf}{2^{-k\gamma}}>\lambda\})$ for any $u\in[2^\gamma,1]$, we
find that, for any $N\in\mathbb Z_+$,
\begin{align*}
&\left(1-2^{\gamma}\right)\lambda\sum_{k=0}^N2^{-k\gamma}
\mathbb P\left(\left\{\frac{\mathbb E_kf}{2^{-k\gamma}}>\lambda\right\}\right)\notag\\
&\quad\leq-\gamma\lambda\mu_\gamma\left(\left\{(x,t)\in\Omega\times(0,\infty):\
\frac{\mathcal M_1(f)(x,t)}{t^\gamma}>\lambda\right\}\right)
\leq-\gamma C_\gamma(\mathbb F)\|f\|_{L^1},
\end{align*}
which completes the proof of \textup{(i)}. To show \textup{(ii)}, applying
\eqref{eq:discrete-endpoint-testing} with $\lambda$ replaced by
$\lambda u$ for any $u\in[2^\gamma,1]$, and using
\eqref{eq:stopping-level-integral} and the monotone convergence
theorem, we conclude that
\begin{align*}
-\gamma\lambda\mu_\gamma\left(\left\{(x,t)\in\Omega\times(0,\infty):\
\frac{\mathcal M_1(f)(x,t)}{t^\gamma}>\lambda\right\}\right)
\leq c\|f\|_{L^1}\int_{2^\gamma}^1\,\frac{du}u
=-\gamma\log2\,c\|f\|_{L^1},
\end{align*}
which implies \textup{(ii)}. This completes the proof of Lemma
\ref{lem:discrete-weak}.
\end{proof}

For any $N\in\mathbb Z_+$, let $\mathcal T_N$ be the set of all
stopping times taking values in $\{0,\ldots,N\}$. For any
$\tau\in\mathcal T_N$ and integrable functions $\{Y_k\}_{k=0}^N$ such
that $Y_k$ is $\mathcal F_k$-measurable for any $k\in\{0,\ldots,N\}$,
since $Y_\tau=Y_0+\sum_{k=0}^{N-1}\mathbf 1_{\{\tau>k\}}(Y_{k+1}-Y_k)$
and $\{\tau>k\}\in\mathcal F_k$ for any $k\in\{0,\ldots,N-1\}$, we
infer that
\begin{align}\label{eq:optional-stopping}
\mathbb EY_\tau=\mathbb EY_0+\sum_{k=0}^{N-1}\mathbb E\left[
\mathbf 1_{\{\tau>k\}}\left(\mathbb E_kY_{k+1}-Y_k\right)\right].
\end{align}
For any
$N\in\mathbb Z_+$ and $A:=\{A_k\}_{k=0}^N$ with $A_k\in\mathcal F_k$ for
any $k\in\{0,\ldots,N\}$, let
\begin{align}\label{eq:value-function}
V(A):=\sup_{\tau\in\mathcal T_N}\sum_{k=0}^N2^{-k\gamma}
\mathbb P\left(A_k\cap\{\tau=k\}\right).
\end{align}
Let $K_\gamma(\mathbb F)$ be the infimum of all $K\in(0,\infty)$ such
that, for any $N\in\mathbb Z_+$ and $A:=\{A_k\}_{k=0}^N$ with
$A_k\in\mathcal F_k$ for any $k\in\{0,\ldots,N\}$,
\begin{align}\label{eq:stopping-event-condition}
\sum_{k=0}^N2^{-k\gamma}\mathbb P(A_k)\leq KV(A).
\end{align}
The following theorem establishes the relationship between
$K_\gamma(\mathbb F)$  and $C_\gamma(\mathbb F)$.

\begin{theorem}\label{thm:fixed-filtration-criterion}
Let $\gamma\in(-\infty,0)$ and $\mathbb F$ be a filtration. Then
$K_\gamma(\mathbb F)$ equals the infimum of all $c\in(0,\infty)$ such
that \eqref{eq:discrete-endpoint-testing} holds. Moreover,
\eqref{eq:L1-estimate} holds with some $C\in(0,\infty)$ if and only if
$K_\gamma(\mathbb F)<\infty$, and
\begin{align}\label{eq:stopping-constant-comparison}
\frac{2^\gamma-1}{\gamma}K_\gamma(\mathbb F)
\leq C_\gamma(\mathbb F)
\leq\log2\,K_\gamma(\mathbb F).
\end{align}
\end{theorem}

\begin{proof}
We prove the present theorem in two steps.

\emph{Step 1:} If $K_\gamma(\mathbb F)<\infty$, then
\eqref{eq:discrete-endpoint-testing} holds with
$c=K_\gamma(\mathbb F)$. Indeed, since
\eqref{eq:stopping-event-condition} holds for any
$K\in(K_\gamma(\mathbb F),\infty)$, we deduce that it also holds with
$K=K_\gamma(\mathbb F)$. Let $f\in L^1_+$,
$\lambda\in(0,\infty)$, $N\in\mathbb Z_+$, and
$A_k:=\{\frac{\mathbb E_kf}{2^{-k\gamma}}>\lambda\}$ for any $k\in\{0,\ldots,N\}$. Using
$A_k\cap\{\tau=k\}\in\mathcal F_k$ for any $\tau\in\mathcal T_N$ and
$k\in\{0,\ldots,N\}$ and the pairwise disjointness of
$\{A_k\cap\{\tau=k\}\}_{k=0}^N$, we find that,
for any $\tau\in\mathcal T_N$,
\begin{align*}
\lambda\sum_{k=0}^N2^{-k\gamma}\mathbb P\left(A_k\cap\{\tau=k\}\right)
\leq\sum_{k=0}^N\mathbb E\left(\mathbb E_kf\,
\mathbf 1_{A_k\cap\{\tau=k\}}\right)
=\mathbb E\left(f\sum_{k=0}^N\mathbf 1_{A_k\cap\{\tau=k\}}\right)
\leq\|f\|_{L^1}.
\end{align*}
Taking the supremum over $\tau\in\mathcal T_N$, we obtain
$\lambda V(A)\leq\|f\|_{L^1}$, which, together with
\eqref{eq:stopping-event-condition} with $K=K_\gamma(\mathbb F)$,
implies
\eqref{eq:discrete-endpoint-testing} with $c=K_\gamma(\mathbb F)$.

\emph{Step 2:} If \eqref{eq:discrete-endpoint-testing} holds with some
$c\in(0,\infty)$, then $K_\gamma(\mathbb F)\leq c$. Indeed, fix
$N\in\mathbb Z_+$ and $A_k\in\mathcal F_k$ for any
$k\in\{0,\ldots,N\}$, and let $H_k:=2^{-k\gamma}\mathbf 1_{A_k}$. Let
$\{Y_k\}_{k=0}^N$ be defined by setting (see \cite{Snell52})
\begin{align}\label{eq:finite-snell-recursion}
Y_N:=H_N\ \ \mathrm{and}\ \
Y_k:=\max\left\{H_k,\mathbb E_kY_{k+1}\right\},
\quad\forall\,k\in\{0,\ldots,N-1\}.
\end{align}
Since $0\leq H_k\leq2^{-k\gamma}\leq2^{-N\gamma}$ for any
$k\in\{0,\ldots,N\}$, by \eqref{eq:finite-snell-recursion} and induction
on $k$ from $N$ down to $0$, we infer that
$0\leq H_k\leq Y_k\leq2^{-N\gamma}$ for any $k\in\{0,\ldots,N\}$ and
$Y_k\geq\mathbb E_kY_{k+1}$ for any $k\in\{0,\ldots,N-1\}$. We claim
that
\begin{align}\label{eq:stopping-value-identity}
\mathbb EY_0=V(A).
\end{align}
Indeed, using \eqref{eq:optional-stopping} and
$Y_k\geq\mathbb E_kY_{k+1}$ for any $k\in\{0,\ldots,N-1\}$, we conclude that,
for any $\tau\in\mathcal T_N$,
\begin{align*}
\sum_{k=0}^N2^{-k\gamma}\mathbb P\left(A_k\cap\{\tau=k\}\right)
=\mathbb EH_\tau\leq\mathbb EY_\tau\leq\mathbb EY_0,
\end{align*}
and hence $V(A)\leq\mathbb EY_0$. Conversely, let
$\tau_*:=\min\{k\in\{0,\ldots,N\}:\ Y_k=H_k\}$. Since $Y_N=H_N$,
it follows that $\tau_*\in\mathcal T_N$. By \eqref{eq:finite-snell-recursion}, we have
$Y_k=\mathbb E_kY_{k+1}$ on $\{\tau_*>k\}$ for any
$k\in\{0,\ldots,N-1\}$, which, combined with
\eqref{eq:optional-stopping}, implies that
$\mathbb EH_{\tau_*}=\mathbb EY_{\tau_*}=\mathbb EY_0$, and hence
$V(A)\geq\mathbb EY_0$. This shows
\eqref{eq:stopping-value-identity}. Let
$
g:=Y_N+\sum_{j=0}^{N-1}\left(Y_j-\mathbb E_jY_{j+1}\right).
$
Then $g\geq0$ and, for any $k\in\{0,\ldots,N\}$,
\begin{align*}
\mathbb E_kg=Y_k+\sum_{j=0}^{k-1}\left(Y_j-\mathbb E_jY_{j+1}\right)
\geq Y_k\geq H_k
\ \ \mathrm{and}\ \
\|g\|_{L^1}=\mathbb Eg=\mathbb EY_0=V(A).
\end{align*}
Thus, for any $\varepsilon\in(0,\infty)$ and $k\in\{0,\ldots,N\}$,
$A_k\subset\{\frac{\mathbb E_k[(1+\varepsilon)g]}{2^{-k\gamma}}>1\}$ up to a null set.
Applying \eqref{eq:discrete-endpoint-testing} with $f:=(1+\varepsilon)g$
and $\lambda:=1$, we find that
\begin{align*}
\sum_{k=0}^N2^{-k\gamma}\mathbb P(A_k)\leq c(1+\varepsilon)V(A).
\end{align*}
Letting $\varepsilon\to0^+$, we obtain $K_\gamma(\mathbb F)\leq c$.

From Steps 1 and 2, we infer that $K_\gamma(\mathbb F)$ equals the infimum of all
$c\in(0,\infty)$ such that \eqref{eq:discrete-endpoint-testing} holds.
If $K_\gamma(\mathbb F)<\infty$, then, by Step 1 and Lemma
\ref{lem:discrete-weak}\textup{(ii)}, we have
$C_\gamma(\mathbb F)\leq\log2\,K_\gamma(\mathbb F)$. If
$C_\gamma(\mathbb F)<\infty$, then, using Lemma
\ref{lem:discrete-weak}\textup{(i)} and Step 2, we conclude that
$K_\gamma(\mathbb F)\leq\frac{-\gamma}{1-2^\gamma}C_\gamma(\mathbb F)$.
The last two estimates prove \eqref{eq:stopping-constant-comparison}
and the desired equivalence. This then completes the proof of Theorem
\ref{thm:fixed-filtration-criterion}.
\end{proof}

\begin{remark}
Theorem \ref{thm:fixed-filtration-criterion} requires neither the
regularity nor the atomicity of $\mathbb F$. Moreover, by
\eqref{eq:value-function}, for any $N\in\mathbb Z_+$
and $A:=\{A_k\}_{k=0}^N$ with each $A_k\in\mathcal F_k$, \eqref{eq:stopping-event-condition} holds with
a given $K\in(0,\infty)$ if and only if there exist pairwise disjoint sets
$\{\widetilde A_k\}_{k=0}^N$ such that, for any $k\in\{0,\ldots,N\}$,
$\widetilde A_k\in\mathcal F_k$, $\widetilde A_k\subset A_k$, and
\begin{align*}
\sum_{k=0}^N2^{-k\gamma}\mathbb P(A_k)
\leq K\sum_{k=0}^N2^{-k\gamma}\mathbb P(\widetilde A_k).
\end{align*}
\end{remark}

\begin{remark}
If $\mathcal F_k=\mathcal F_0$ for any $k\in\mathbb Z_+$, then
$K_\gamma(\mathbb F)=\frac1{1-2^\gamma}$ and
$C_\gamma(\mathbb F)=\frac1{-\gamma}.$
Indeed, let $N\in\mathbb Z_+$ and $A:=\{A_k\}_{k=0}^N$ with
$A_k\in\mathcal F_k=\mathcal F_0$ for any $k\in\{0,\ldots,N\}$. Then
$\tau:=\max\{k\in\{0,\ldots,N\}:\ x\in A_k\}$, with $\max\emptyset:=0$, is
a stopping time. Thus,
\begin{align*}
\sum_{k=0}^N2^{-k\gamma}\mathbf 1_{A_k}
\leq\frac1{1-2^\gamma}\max_{k\in\{0,\ldots,N\}}2^{-k\gamma}
\mathbf 1_{A_k}=\frac1{1-2^\gamma}\sum_{k=0}^N2^{-k\gamma}
\mathbf 1_{A_k\cap\{\tau=k\}},
\end{align*}
which implies $K_\gamma(\mathbb F)\leq\frac1{1-2^\gamma}$. Taking
$A_k:=\Omega$ for any $k\in\{0,\ldots,N\}$ and letting $N\to\infty$, we
obtain $K_\gamma(\mathbb F)=\frac1{1-2^\gamma}$. Moreover, in this case,
$R_{\mathrm{opt}}=1$. From these, Theorem
\ref{thm:fixed-filtration-criterion}, and Proposition
\ref{prop:R-small}\textup{(iii)}, we deduce that
\begin{align*}
\frac1{-\gamma}=\frac{2^\gamma-1}{\gamma}K_\gamma(\mathbb F)
\leq C_\gamma(\mathbb F)\leq\frac1{-\gamma}.
\end{align*}
In
particular, the first inequality in
\eqref{eq:stopping-constant-comparison} can be an equality.
\end{remark}

\subsection{Regularity Is Not Necessary}\label{sub:4-2}

In this subsection, we show that the regularity of $\mathbb F$ is not
necessary for \eqref{eq:L1-estimate}.

\begin{proposition}\label{prop:regularity-not-necessary}
Let $\gamma\in(-\infty,0)$, $N\in\mathbb Z_+$, and
$\mathbb F:=\{\mathcal F_k\}_{k\in\mathbb Z_+}$ be a filtration such
that $\mathcal F_k=\mathcal F_N$ modulo null sets for any
$k\in\mathbb Z_+\cap[N,\infty)$. Then
\begin{align*}
K_\gamma(\mathbb F)\leq N+\frac1{1-2^\gamma}
\ \ \mathrm{and}\ \
C_\gamma(\mathbb F)\leq\log2\left(N+\frac1{1-2^\gamma}\right).
\end{align*}
\end{proposition}

\begin{proof}
Fix $M\in\mathbb Z_+$ and $A_k\in\mathcal F_k$ for any
$k\in\{0,\ldots,M\}$. For any $k\in\{0,\ldots,M\}\cap[0,N)$, applying
\eqref{eq:value-function} with $\tau\equiv k$, we conclude that
$2^{-k\gamma}\mathbb P(A_k)\leq V(A)$. If $M\geq N$, then, for any
$k\in\{N,\ldots,M\}$, choose $A_k'\in\mathcal F_N$ such that
$\mathbb P(A_k\mathbin{\triangle}A_k')=0$, and, for any $x\in\Omega$, let
\begin{align*}
\tau(x):=\min\left\{k\in\{N,\ldots,M\}:\
2^{-k\gamma}\mathbf 1_{A_k'}(x)=\max_{j\in\{N,\ldots,M\}}2^{-j\gamma}\mathbf 1_{A_j'}(x)
\right\}.
\end{align*}
Then $\tau$ is $\mathcal F_N$-measurable and takes values in
$\{N,\ldots,M\}$, and hence $\tau\in\mathcal T_M$. Using this and
$\sum_{j=N}^k2^{-j\gamma}\leq\frac{2^{-k\gamma}}{1-2^\gamma}$ for any
$k\in\{N,\ldots,M\}$, we find that
\begin{align*}
\sum_{k=N}^M2^{-k\gamma}\mathbb P(A_k)
&\leq\frac1{1-2^\gamma}\mathbb E\max_{k\in\{N,\ldots,M\}}
2^{-k\gamma}\mathbf 1_{A_k}\\
&=\frac1{1-2^\gamma}\sum_{k=N}^M2^{-k\gamma}
\mathbb P\left(A_k\cap\{\tau=k\}\right)
\leq\frac{V(A)}{1-2^\gamma}.
\end{align*}
Combining this with $2^{-k\gamma}\mathbb P(A_k)\leq V(A)$ for any
$k\in\{0,\ldots,M\}\cap[0,N)$, we obtain
\begin{align*}
\sum_{k=0}^M2^{-k\gamma}\mathbb P(A_k)\leq\left(N+\frac1{1-2^\gamma}\right)V(A),
\end{align*}
which proves the estimate for $K_\gamma(\mathbb F)$. Using this and
\eqref{eq:stopping-constant-comparison}, we conclude the estimate for
$C_\gamma(\mathbb F)$. This completes the proof of Proposition
\ref{prop:regularity-not-necessary}.
\end{proof}

\begin{remark}\label{re:finite-level-examples}
We illustrate Proposition \ref{prop:regularity-not-necessary} with two
examples.
\begin{enumerate}
\item[\textup{(i)}]
Let $R\in[2,\infty)$, $\Omega:=\{0,1\}$, $\mathbb P(\{1\}):=\frac1R$,
$\mathcal F_0:=\{\emptyset,\Omega\}$, and
$\mathcal F_k:=\{\emptyset,\{0\},\{1\},\Omega\}$ for any
$k\in\mathbb N$. Since $\mathbb P(\Omega)=R\,\mathbb P(\{1\})
=\frac R{R-1}\mathbb P(\{0\})$ and $\frac R{R-1}\leq R$, we deduce
from Lemma \ref{lem-r} that $R_{\mathrm{opt}}=R$. Using Proposition
\ref{prop:regularity-not-necessary} with $N=1$, we find that \eqref{eq:L1-estimate}
holds with some $C\in(0,\infty)$ for any $\gamma\in(-\infty,0)$, while,
by Proposition \ref{prop:bernoulli-all-R}, on the Bernoulli filtration
with parameter $\frac1R$, which also satisfies $R_{\mathrm{opt}}=R$,
\eqref{eq:L1-estimate} fails for any $\gamma\in[-\log_2R,0)$. Thus,
$R_{\mathrm{opt}}$ alone does not determine the set of all
$\gamma\in(-\infty,0)$ for which \eqref{eq:L1-estimate} holds on a
given filtration.

\item[\textup{(ii)}]
Let $\Omega:=[0,1)$ be equipped with the Lebesgue measure,
$\mathcal F_0:=\{E\in\mathcal F:\ \mathbb P(E)\in\{0,1\}\}$, and
$\mathcal F_k:=\mathcal F$ for any $k\in\mathbb N$. Since any
$B\in\mathcal F_0$ with $\mathbb P([0,a)\setminus B)=0$ for some
$a\in(0,1)$ satisfies $\mathbb P(B)=1$, it follows from Lemma
\ref{lem-r} that $R_{\mathrm{opt}}=\infty$ and hence
$\{\mathcal F_k\}_{k\in\mathbb{Z}_+}$ is not regular, while, by Proposition
\ref{prop:regularity-not-necessary} with $N=1$, \eqref{eq:L1-estimate}
holds with some $C\in(0,\infty)$ for any $\gamma\in(-\infty,0)$.
\end{enumerate}
\end{remark}

\subsection{A Nonregular Filtration}\label{sub:4-3}

In this subsection, we construct a filtration $\mathbb F$ such that
$\mathcal F_{k+1}\neq\mathcal F_k$ for any $k\in\mathbb Z_+$ and
$R_{\mathrm{opt}}=\infty$, while \eqref{eq:L1-estimate} holds on
$\mathbb F$ for the same $\gamma$ as on the dyadic filtration on
$[0,1)$. Let $\{a_k\}_{k\in\mathbb Z_+}$ be a sequence such that
\begin{align*}
1=a_0>a_1>\cdots>0\ \ \mathrm{and}\ \ \lim_{k\to\infty}
\frac{a_{k+1}}{a_k}=0,
\end{align*}
for instance, $a_k:=2^{-k^2}$ for any $k\in\mathbb Z_+$. Let
$\Omega:=[0,1)$ be equipped with the Lebesgue measure. For any
$j\in\mathbb N$, let $\Omega_j:=[a_j,a_{j-1})$ and
$\Psi_j(y):=a_j+(a_{j-1}-a_j)y$ for any $y\in[0,1)$. For any
$k\in\mathbb Z_+$, let $\mathcal F_k$ be the completion of the
$\sigma$-algebra generated by $[0,a_k)$ and
\begin{align*}
\left\{\Psi_j\left(\left[i2^{j-k},(i+1)2^{j-k}\right)\right):\
j\in\{1,\ldots,k\},\ i\in\{0,\ldots,2^{k-j}-1\}\right\}.
\end{align*}
Since $[0,a_k)=[0,a_{k+1})\cup\Psi_{k+1}([0,1))$ and every dyadic
interval in $[0,1)$ is the union of two dyadic intervals of half length,
we infer that $\mathbb F:=\{\mathcal F_k\}_{k\in\mathbb Z_+}$ is a filtration.
Moreover, every set in $\mathcal F_k$ either contains $[0,a_k)$ or is
disjoint from $[0,a_k)$, up to a null set. Let
$\widetilde{\mathbb F}:=\{\widetilde{\mathcal F}_i\}_{i\in\mathbb Z_+}$
be the filtration in Theorem \ref{thm:sharp-necessity} with $m=2$ and
$d=1$, and let $\widetilde{\mathbb E}_i$ denote the conditional
expectation with respect to $\widetilde{\mathcal F}_i$ for any
$i\in\mathbb Z_+$. For any $j\in\mathbb N$ and $i\in\mathbb Z_+$, we have
$\Omega_j\in\mathcal F_{j+i}$, and the sets generating
$\mathcal F_{j+i}$ that are contained in $\Omega_j$ are the images under
$\Psi_j$ of the dyadic intervals in $[0,1)$ of length $2^{-i}$. Using the fact that
$\Psi_j$ is affine, we find that, for any $f\in L^1_+$,
$(\mathbb E_{j+i}f)\circ\Psi_j=\widetilde{\mathbb E}_i(f\circ\Psi_j)$
almost everywhere on $[0,1)$, and hence, for any $s\in(0,\infty)$,
\begin{align}\label{eq:spine-transfer}
\mathbb P\left(\left\{\mathbb E_{j+i}f>s\right\}\cap\Omega_j\right)
=\mathbb P(\Omega_j)\mathbb P\left(\left\{\widetilde{\mathbb E}_i
(f\circ\Psi_j)>s\right\}\right).
\end{align}
Moreover, by the change of variables $x=\Psi_j(y)$, we conclude that, for any
$f\in L^1_+$ and $j\in\mathbb N$,
\begin{align}\label{eq:spine-norm}
\int_{\Omega_j}f\,d\mathbb P=\mathbb P(\Omega_j)
\left\|f\circ\Psi_j\right\|_{L^1}.
\end{align}

\begin{proposition}\label{prop:nonregular-spine}
Let $\mathbb F$ be the filtration defined before
\eqref{eq:spine-transfer}. Then the following statements hold.
\begin{enumerate}
\item[\textup{(i)}]
$\mathbb F$ generates the completed Borel $\sigma$-algebra on $[0,1)$,
and $\mathcal F_{k+1}\neq\mathcal F_k$ for any $k\in\mathbb Z_+$.

\item[\textup{(ii)}]
$R_{\mathrm{opt}}=\infty$.

\item[\textup{(iii)}]
Among $\gamma\in(-\infty,0)$, \eqref{eq:L1-estimate} holds on
$\mathbb F$ with some $C\in(0,\infty)$ if and only if
$\gamma\in(-\infty,-1)$.
\end{enumerate}
\end{proposition}

\begin{proof}
We first show \textup{(i)}. Let $k\in\mathbb Z_+$. Since
$0<a_{k+1}<a_k$, we deduce that the set $[0,a_{k+1})\in\mathcal F_{k+1}$ neither
contains $[0,a_k)$ nor is disjoint from $[0,a_k)$ up to a null set,
and hence $[0,a_{k+1})\notin\mathcal F_k$. Thus,
$\mathcal F_{k+1}\neq\mathcal F_k$. Moreover,
for any $j\in\mathbb N$, the $\sigma$-algebra generated by
$\bigcup_{k\in\mathbb Z_+}\mathcal F_k$ contains the images under
$\Psi_j$ of all the dyadic intervals in $[0,1)$, and hence all the
Borel subsets of $\Omega_j$. From
$\bigcup_{j\in\mathbb N}\Omega_j=(0,1)$ and the fact that $\mathcal F_0$ contains all
$\mathbb P$-null sets, we infer \textup{(i)}.

Next, we prove \textup{(ii)}. Let $k\in\mathbb Z_+$ and
$B\in\mathcal F_k$ satisfy $\mathbb P([0,a_{k+1})\setminus B)=0$.
Since $\mathbb P(B\cap[0,a_k))\geq a_{k+1}>0$, it follows that
$\mathbb P([0,a_k)\setminus B)=0$ and hence
$\mathbb P(B)\geq a_k$.
Thus, by Lemma \ref{lem-r}, if $\mathbb F$ is $R$-regular, then
$R\geq\frac{a_k}{a_{k+1}}$ for any $k\in\mathbb Z_+$, which, together
with $\frac{a_k}{a_{k+1}}\to\infty$ as $k\to\infty$, implies
\textup{(ii)}.

Finally, we show \textup{(iii)}. Using Theorem
\ref{thm:sharp-necessity} with $m=2$ and $d=1$, we find that
$C_\gamma(\widetilde{\mathbb F})<\infty$ if and only if
$\gamma\in(-\infty,-1)$. Let $\gamma\in(-\infty,-1)$. From Lemma
\ref{lem:discrete-weak}\textup{(i)}, we deduce that \eqref{eq:discrete-endpoint-testing}
holds on $\widetilde{\mathbb F}$ with
$c_1:=\frac{-\gamma}{1-2^\gamma}C_\gamma(\widetilde{\mathbb F})$. Fix
$f\in L^1_+$ and $\lambda\in(0,\infty)$, and let
$A_k:=\{\frac{\mathbb E_kf}{2^{-k\gamma}}>\lambda\}$ for any $k\in\mathbb Z_+$.
Since $\Omega=[0,a_k)\cup\bigcup_{j=1}^k\Omega_j$ for any
$k\in\mathbb Z_+$, we infer that
\begin{align}\label{eq:spine-split}
\sum_{k\in\mathbb Z_+}2^{-k\gamma}\mathbb P(A_k)
=\sum_{k\in\mathbb Z_+}2^{-k\gamma}\mathbb P\left(A_k\cap[0,a_k)\right)
+\sum_{j\in\mathbb N}\sum_{i\in\mathbb Z_+}2^{-(j+i)\gamma}
\mathbb P\left(A_{j+i}\cap\Omega_j\right).
\end{align}
For any $j\in\mathbb N$, by \eqref{eq:spine-transfer}, \eqref{eq:spine-norm}, and
\eqref{eq:discrete-endpoint-testing} on $\widetilde{\mathbb F}$ with $f$
and $\lambda$ replaced, respectively, by $f\circ\Psi_j$ and
$\lambda2^{-j\gamma}$, and then letting $N\to\infty$ by
monotone convergence, we have
\begin{align}\label{eq:spine-cells}
\lambda\sum_{i\in\mathbb Z_+}2^{-(j+i)\gamma}
\mathbb P\left(A_{j+i}\cap\Omega_j\right)
\leq c_1\mathbb P(\Omega_j)\left\|f\circ\Psi_j\right\|_{L^1}
=c_1\int_{\Omega_j}f\,d\mathbb P.
\end{align}
On the other hand, $\mathbb E_kf$ is constant almost everywhere on
$[0,a_k)$ for any $k\in\mathbb Z_+$. Thus, if
$\mathbb P(A_k\cap[0,a_k))>0$, then
$\mathbb P([0,a_k)\setminus A_k)=0$. Consequently,
\begin{align*}
\lambda2^{-k\gamma}a_k<\int_{[0,a_k)}\mathbb E_kf\,d\mathbb P
=\int_{[0,a_k)}f\,d\mathbb P\leq\|f\|_{L^1}.
\end{align*}
Since $\frac{2^{-\gamma}a_{k+1}}{a_k}\to0$ as $k\to\infty$, it follows
that
\begin{align*}
c_0:=\sup_{k\in\mathbb Z_+}\frac1{2^{-k\gamma}a_k}
\sum_{l=k}^\infty2^{-l\gamma}a_l<\infty.
\end{align*}
We claim that
\begin{align}\label{eq:spine-part}
\lambda\sum_{k\in\mathbb Z_+}2^{-k\gamma}\mathbb P\left(A_k\cap[0,a_k)
\right)\leq c_0\|f\|_{L^1}.
\end{align}
If $\mathbb P(A_k\cap[0,a_k))=0$ for any $k\in\mathbb Z_+$, then the
sum in \eqref{eq:spine-part} vanishes. Otherwise, let $k_0$ be the
smallest $k\in\mathbb Z_+$ such that $\mathbb P(A_k\cap[0,a_k))>0$.
Then
\begin{align*}
\lambda\sum_{k\in\mathbb Z_+}2^{-k\gamma}\mathbb P\left(A_k\cap[0,a_k)
\right)\leq\lambda\sum_{l=k_0}^\infty2^{-l\gamma}a_l
\leq c_0\lambda2^{-k_0\gamma}a_{k_0}<c_0\|f\|_{L^1}.
\end{align*}
This proves \eqref{eq:spine-part}. Combining
\eqref{eq:spine-split} with \eqref{eq:spine-part} and
\eqref{eq:spine-cells}, and summing over $j\in\mathbb N$, we conclude
that \eqref{eq:discrete-endpoint-testing} holds on
$\mathbb F$ with $c=c_0+c_1$, and hence, by Lemma
\ref{lem:discrete-weak}\textup{(ii)}, \eqref{eq:L1-estimate} holds on
$\mathbb F$ with $C=(c_0+c_1)\log2$.

Conversely, let $\gamma\in[-1,0)$, and assume that
\eqref{eq:L1-estimate} holds on $\mathbb F$ with some
$C\in(0,\infty)$. From Lemma \ref{lem:discrete-weak}\textup{(i)}, it follows that
\eqref{eq:discrete-endpoint-testing} holds on $\mathbb F$ with some
$c\in(0,\infty)$. Let $h\in L^1_+$, $f:=0$ on $[0,a_1)$, and
$f(\Psi_1(y)):=h(y)$ for any $y\in[0,1)$. Using \eqref{eq:spine-transfer}
and \eqref{eq:spine-norm} with $j=1$ and \eqref{eq:discrete-endpoint-testing} on $\mathbb F$ with
$\lambda$ replaced by $2^\gamma\lambda$, we find that, for any
$\lambda\in(0,\infty)$ and $N\in\mathbb Z_+$,
\begin{align*}
\lambda\sum_{i=0}^N2^{-i\gamma}\mathbb P\left(\left\{
\frac{\widetilde{\mathbb E}_ih}{2^{-i\gamma}}>\lambda\right\}\right)
&=\frac{2^\gamma\lambda}{\mathbb P(\Omega_1)}\sum_{k=1}^{N+1}
2^{-k\gamma}\mathbb P\left(\left\{\frac{\mathbb E_kf}{2^{-k\gamma}}
>2^\gamma\lambda\right\}\cap\Omega_1\right)\\
&\leq\frac{c\|f\|_{L^1}}{\mathbb P(\Omega_1)}=c\|h\|_{L^1}.
\end{align*}
Thus, \eqref{eq:discrete-endpoint-testing} holds on
$\widetilde{\mathbb F}$, and hence, by Lemma
\ref{lem:discrete-weak}\textup{(ii)}, $C_\gamma(\widetilde{\mathbb F})
<\infty$, which is a contradiction. This shows \textup{(iii)}, and hence
completes the proof of Proposition \ref{prop:nonregular-spine}.
\end{proof}

\section{Hardy Spaces and Predictable Transforms}\label{sec:hardy}

In this section, we apply the results in Section \ref{sec:non-endpoint} to
martingale Hardy spaces and martingale transforms. We first characterize
martingale Hardy spaces via the weak-type estimates for truncated martingale
transforms with the sharp range of $\gamma$ in Subsection \ref{sub:5-1}. We
then establish two-sided estimates for truncated predictable martingale
transforms in Subsection \ref{sub:5-2}. For further studies on martingale
function spaces, we refer to \cite{Ho14,Ho16,W26}.

\subsection{Martingale Hardy Spaces via Truncated Martingale
Transforms}\label{sub:5-1}

For any martingale $f:=\{f_n\}_{n\in\mathbb Z_+}$, recall that its
\textit{martingale differences} $\{d_kf\}_{k\in\mathbb Z_+}$ and its
\textit{square function} $S(f)$ are defined, respectively, by setting
\begin{align*}
d_0f:=f_0,\quad d_kf:=f_k-f_{k-1},\quad\forall\,k\in\mathbb N,
\ \ \mathrm{and}\ \
S(f):=\left(\sum_{k\in\mathbb Z_+}|d_kf|^2\right)^{\frac12}.
\end{align*}
For any $f\in L^1$, we identify $f$ with the martingale
$\{\mathbb E_nf\}_{n\in\mathbb Z_+}$, and hence $d_0f=\mathbb E_0f$ and
$d_kf=\mathbb E_kf-\mathbb E_{k-1}f$ for any $k\in\mathbb N$; see also
\cite[Section~2]{Ho24}. Let $p\in(0,\infty)$. Recall that the
\textit{martingale Hardy space} $H^p$ is defined to be the set
of all martingales $f$ such that
\begin{align*}
\|f\|_{H^p}:=\|S(f)\|_{L^p}<\infty.
\end{align*}
From \cite{BG70,Davis70} and \cite[Chapter~2]{W94}, we infer that
$\|f^*\|_{L^p}\sim\|S(f)\|_{L^p}$ for any $p\in[1,\infty)$ and any filtration,
where the positive equivalence constants depend only on $p$.

For any $u\in[0,1)$, we write $u=\sum_{k=0}^\infty u_k2^{-k-1}$ with
$u_k\in\{0,1\}$ for any $k\in\mathbb Z_+$, where, if $u$ has two such
expansions, we choose the one with $\lim_{k\to\infty}u_k=0$.
Recall that the \textit{Rademacher functions}
$\{r_k\}_{k\in\mathbb Z_+}$ are defined by setting, for any
$k\in\mathbb Z_+$ and $u\in[0,1)$, $r_k(u):=(-1)^{u_k}$. On $[0,1)$
equipped with the Lebesgue measure, $\{r_k\}_{k\in\mathbb Z_+}$ are
independent and
\begin{align*}
|\{u\in[0,1):\ r_k(u)=1\}|=|\{u\in[0,1):\ r_k(u)=-1\}|=\frac12
\end{align*}
for any
$k\in\mathbb Z_+$. For any martingale $f$ and any $u\in[0,1)$, the
\textit{martingale transform}
$\mathcal R^{(u)}(f):=\{\mathcal R^{(u)}(f)_n\}_{n\in\mathbb Z_+}$ of
$f$ (see \cite{B66,Ho18,Ho22}) is defined by setting, for any $n\in\mathbb Z_+$,
\begin{align*}
\mathcal R^{(u)}(f)_n:=\sum_{k=0}^nr_k(u)d_kf.
\end{align*}
In particular, $\mathcal R^{(0)}(f)=f$. For any martingale $f$,
any $u\in[0,1)$, and any $t\in(0,\infty)$, the \textit{truncated martingale
transform} $\mathcal R_t^{(u)}(f)$ is defined by setting
\begin{align}\label{eq:truncated-rademacher}
\mathcal R_t^{(u)}(f):=\begin{cases}
\mathcal R^{(u)}(f)_n&\text{if }t\in I_n\ \text{for some}\
n\in\mathbb Z_+,\\
0&\text{if }t\in[2,\infty).
\end{cases}
\end{align}
By \eqref{eq:localization}, we have
\begin{align}\label{eq:truncated-rademacher-maximal}
\left|\mathcal R_t^{(u)}(f)\right|
=\mathcal M_1\left(\mathcal R^{(u)}(f)\right)(\cdot,t),
\quad\forall\,t\in(0,\infty).
\end{align}
Moreover, from \eqref{eq:truncated-rademacher}, we deduce that the function
$(x,u,t)\mapsto\mathcal R_t^{(u)}(f)(x)$ is measurable on
$\Omega\times[0,1)\times(0,\infty)$, and hence the integrals over
$u\in[0,1)$ below are well defined.

In the following two theorems, we establish a characterization of
martingale Hardy spaces via the weak-type estimates for truncated
martingale transforms, which holds for any $p\in(0,\infty)$, any
filtration, and the sharp range $\gamma\in\mathbb R\setminus\{0\}$.

\begin{theorem}\label{thm:hardy-characterization}
Let $p\in(0,\infty)$, $\gamma\in\mathbb R\setminus\{0\}$, and
$f:=\{f_n\}_{n\in\mathbb Z_+}$ be a martingale. Then
\begin{align}\label{eq:hardy-characterization}
\int_0^1\left\|\frac{\mathcal R_t^{(u)}(f)}{t^{\gamma/p}}\right\|_
{L^{p,\infty}(\mu_\gamma)}^p\,du
\sim\frac1{|\gamma|}\|f\|_{H^p}^p,
\end{align}
where both sides are allowed to be infinite and the positive
equivalence constants depend only on $p$. In particular,
$f\in H^p$ if and only if the left-hand side of
\eqref{eq:hardy-characterization} is finite.
\end{theorem}

\begin{theorem}\label{thm:hardy-range}
Let $p\in(0,\infty)$ and $\gamma\in\mathbb R$. Then the
characterization that $f\in H^p$ if and only if the left-hand
side of \eqref{eq:hardy-characterization} is finite holds for any
filtration and any martingale $f$ if and only if
$\gamma\in\mathbb R\setminus\{0\}$.
\end{theorem}

\begin{remark}
Theorem \ref{thm:hardy-characterization} holds for any
$p\in(0,\infty)$ and any filtration without assuming its regularity, and
Theorem \ref{thm:hardy-range} proves that the range
$\gamma\in\mathbb R\setminus\{0\}$ is sharp. In comparison, the
characterizations of the Hardy space on $\mathbb R^d$ via truncated Riesz
transforms in \cite[Theorem~5.1]{DaiLYYZ2026} and
\cite[Theorem~6.1]{GYYZ2026} are established for $p=1$, and the former
requires $\gamma\in\mathbb R\setminus[-d,0]$.
\end{remark}

To show Theorem \ref{thm:hardy-characterization}, we need the
following lemma on martingale transforms. Assertion \textup{(i)} of
this lemma is well known; see, for instance,
\cite[p.\,18, Proposition~1.12]{wb2}.

\begin{lemma}\label{lem:conjugate-transform}
Let $p\in(0,\infty)$ and $f$ be a martingale. Then the following
assertions hold.
\begin{enumerate}
\item[\textup{(i)}]
For any $n\in\mathbb Z_+$,
\begin{align}\label{eq:khintchine-partial}
\int_0^1\left\|\mathcal R^{(u)}(f)_n\right\|_{L^p}^p\,du
\sim\int_\Omega\left(\sum_{k=0}^n|d_kf|^2\right)^{\frac p2}d\mathbb P.
\end{align}

\item[\textup{(ii)}]
\begin{align}\label{eq:averaged-transform-maximal}
\int_0^1\left\|\left[\mathcal R^{(u)}(f)\right]^*\right\|_{L^p}^p\,du
\lesssim\|f\|_{H^p}^p.
\end{align}
\end{enumerate}
Here the positive equivalence constants and the implicit positive
constant depend only on $p$.
\end{lemma}

\begin{proof}
Assertion \textup{(i)} follows from the Khintchine inequality and
Tonelli's theorem. We now prove \textup{(ii)}. Fix $x\in\Omega$, $N\in\mathbb Z_+$, and
$\lambda\in(0,\infty)$. For any $n\in\{0,\ldots,N\}$ and $u\in[0,1)$,
let $Y_n(u):=\sum_{k=0}^nr_k(u)d_kf(x)$ and
\begin{align*}
\tau(u):=\min\left\{n\in\{0,\ldots,N\}:\ |Y_n(u)|>\lambda\right\},
\end{align*}
where $\min\emptyset:=\infty$. Fix $n\in\{0,\ldots,N\}$. Then the set
$\{u\in[0,1):\ \tau(u)=n\}$ depends only on $r_0,\ldots,r_n$, while
$Y_N-Y_n$ is independent of $r_0,\ldots,r_n$ and has the same
distribution as $-(Y_N-Y_n)$. Moreover, if $\tau(u)=n$, then
\begin{align*}
\lambda<|Y_n(u)|\leq\frac{|Y_n(u)+[Y_N(u)-Y_n(u)]|
+|Y_n(u)-[Y_N(u)-Y_n(u)]|}2,
\end{align*}
and hence either $|Y_n(u)+[Y_N(u)-Y_n(u)]|>\lambda$ or
$|Y_n(u)-[Y_N(u)-Y_n(u)]|>\lambda$. Using these, we find that
\begin{align*}
\left|\left\{u\in[0,1):\ \tau(u)=n,\ |Y_N(u)|>\lambda\right\}\right|
\geq\frac12\left|\left\{u\in[0,1):\ \tau(u)=n\right\}\right|.
\end{align*}
Summing over $n\in\{0,\ldots,N\}$, we conclude that
\begin{align}\label{eq:reflection-maximal}
\left|\left\{u\in[0,1):\ \max_{n\in\{0,\ldots,N\}}|Y_n(u)|>\lambda\right\}
\right|
\leq2\left|\left\{u\in[0,1):\ |Y_N(u)|>\lambda\right\}\right|.
\end{align}
Integrating both sides of \eqref{eq:reflection-maximal} with respect to
$p\lambda^{p-1}\,d\lambda$ on $(0,\infty)$ and applying the Khintchine
inequality, we obtain
\begin{align*}
\int_0^1\max_{n\in\{0,\ldots,N\}}|Y_n(u)|^p\,du
\leq2\int_0^1|Y_N(u)|^p\,du
\lesssim\left[\sum_{k=0}^N|d_kf(x)|^2\right]^{\frac p2}.
\end{align*}
Taking the integral over $x\in\Omega$, letting $N\to\infty$, and using Tonelli's
theorem and the monotone convergence theorem yield
\eqref{eq:averaged-transform-maximal}. This then completes the proof of
Lemma \ref{lem:conjugate-transform}.
\end{proof}

\begin{proof}[Proof of Theorem \ref{thm:hardy-characterization}]
We first show the inequality ``$\lesssim$'' in
\eqref{eq:hardy-characterization}. From
\eqref{eq:truncated-rademacher-maximal}, Theorem \ref{thm:p-small}
applied to $\mathcal R^{(u)}(f)$, and
\eqref{eq:averaged-transform-maximal}, we infer that
\begin{align*}
\int_0^1\left\|\frac{\mathcal R_t^{(u)}(f)}{t^{\gamma/p}}\right\|_
{L^{p,\infty}(\mu_\gamma)}^p\,du
\leq\frac1{|\gamma|}\int_0^1
\left\|\left[\mathcal R^{(u)}(f)\right]^*\right\|_{L^p}^p\,du
\lesssim\frac1{|\gamma|}\|f\|_{H^p}^p.
\end{align*}

We next prove the inequality ``$\gtrsim$'' in
\eqref{eq:hardy-characterization}. Fix $N\in\mathbb Z_+$ and
$x\in\Omega$, and let $k\in\mathbb Z_+\cap[N,\infty)$. Since
$\mathcal R^{(u)}(f)_k(x)-\mathcal R^{(u)}(f)_N(x)$, as a function of
$u\in[0,1)$, is independent of $r_0,\ldots,r_N$ and has the same
distribution as its negative, we deduce that
$u\mapsto\mathcal R^{(u)}(f)_k(x)$ and
$u\mapsto2\mathcal R^{(u)}(f)_N(x)-\mathcal R^{(u)}(f)_k(x)$ have the
same distribution on $[0,1)$. From this and
\begin{align*}
\left|\mathcal R^{(u)}(f)_N(x)\right|
\leq\frac12\left[\left|\mathcal R^{(u)}(f)_k(x)\right|
+\left|2\mathcal R^{(u)}(f)_N(x)-\mathcal R^{(u)}(f)_k(x)\right|\right],
\quad\forall\,u\in[0,1),
\end{align*}
it follows that, for any $a\in(0,\infty)$,
\begin{align}\label{eq:symmetry-lower}
\left|\left\{u\in[0,1):\ \left|\mathcal R^{(u)}(f)_k(x)\right|>a\right\}
\right|
\geq\frac12\left|\left\{u\in[0,1):\ \left|\mathcal R^{(u)}(f)_N(x)\right|
>a\right\}\right|.
\end{align}
For any $t\in(0,2^{1-N})$, we have $t\in I_k$ for some
$k\in\mathbb Z_+\cap[N,\infty)$. Using this, the definition of
$\|\cdot\|_{L^{p,\infty}(\mu_\gamma)}$, Tonelli's theorem, and
\eqref{eq:symmetry-lower}, we find that, for any
$\lambda\in(0,\infty)$,
\begin{align}\label{eq:hardy-lower-lambda}
\int_0^1\left\|\frac{\mathcal R_t^{(u)}(f)}{t^{\gamma/p}}\right\|_
{L^{p,\infty}(\mu_\gamma)}^p\,du
&\geq\int_\Omega\int_0^1\lambda^p\int_0^{2^{1-N}}
\mathbf 1_{\{\frac{|\mathcal R_t^{(u)}(f)(x)|}{t^{\gamma/p}}>\lambda\}}
\frac{dt\,du\,d\mathbb P(x)}{t^{1-\gamma}}\notag\\
&\geq\frac12\int_\Omega\int_0^1\lambda^p\int_0^{2^{1-N}}
\mathbf 1_{\{\frac{|\mathcal R^{(u)}(f)_N(x)|}{t^{\gamma/p}}>\lambda\}}
\frac{dt\,du\,d\mathbb P(x)}{t^{1-\gamma}}.
\end{align}
For any $y\in[0,\infty)$ and $T\in(0,\infty)$, a direct calculation
gives
\begin{align*}
\lambda^p\int_0^T\mathbf 1_{\{\frac{y}{t^{\gamma/p}}>\lambda\}}\,\frac{dt}{t^{1-\gamma}}
=\frac1{|\gamma|}\begin{cases}
\min\{y^p,\lambda^pT^\gamma\}&\text{if }\gamma\in(0,\infty),\\
(y^p-\lambda^pT^\gamma)_+&\text{if }\gamma\in(-\infty,0),
\end{cases}
\end{align*}
which increases to $\frac{y^p}{|\gamma|}$ as $\lambda\to\infty$ when
$\gamma\in(0,\infty)$ and as $\lambda\to0^+$ when
$\gamma\in(-\infty,0)$. Letting $\lambda\to\infty$ or $\lambda\to0^+$
in \eqref{eq:hardy-lower-lambda} accordingly, and using the monotone
convergence theorem and \eqref{eq:khintchine-partial}, we conclude that
\begin{align*}
\int_0^1\left\|\frac{\mathcal R_t^{(u)}(f)}{t^{\gamma/p}}\right\|_
{L^{p,\infty}(\mu_\gamma)}^p\,du
&\geq\frac1{2|\gamma|}\int_\Omega\int_0^1
\left|\mathcal R^{(u)}(f)_N(x)\right|^p\,du\,d\mathbb P(x)\\
&\gtrsim\frac1{|\gamma|}\int_\Omega
\left(\sum_{k=0}^N|d_kf|^2\right)^{\frac p2}d\mathbb P.
\end{align*}
From this and the monotone convergence theorem, together with letting $N\to\infty$, we
deduce the inequality ``$\gtrsim$'' in \eqref{eq:hardy-characterization}.
This completes the proof of Theorem \ref{thm:hardy-characterization}.
\end{proof}

The following lemma shows that the range of $\gamma$ in Theorem
\ref{thm:hardy-characterization} is sharp for any $p\in(0,\infty)$.

\begin{lemma}\label{lem:hardy-gamma-zero}
Let $p\in(0,\infty)$ and $f:=\{f_n\}_{n\in\mathbb Z_+}$ with $f_n:=1$
for any $n\in\mathbb Z_+$. Then $\|f\|_{H^p}=1$ and, for any
$u\in[0,1)$,
\begin{align}\label{eq:hardy-gamma-zero}
\left\|\mathcal R_t^{(u)}(f)\right\|_{L^{p,\infty}(\mu_0)}=\infty.
\end{align}
\end{lemma}

\begin{proof}
Since $d_0f=1$ and $d_kf=0$ for any $k\in\mathbb N$, we infer that
$S(f)=1$ and hence $\|f\|_{H^p}=1$. Moreover, for any
$u\in[0,1)$ and $n\in\mathbb Z_+$, we have
$\mathcal R^{(u)}(f)_n=r_0(u)\in\{-1,1\}$, which, combined with
\eqref{eq:truncated-rademacher}, implies that
$|\mathcal R_t^{(u)}(f)|=\mathbf 1_{(0,2)}(t)$ for any
$t\in(0,\infty)$. Thus, for any $\lambda\in(0,1)$,
\begin{align*}
\mu_0\left(\left\{(x,t)\in\Omega\times(0,\infty):\
\left|\mathcal R_t^{(u)}(f)(x)\right|>\lambda\right\}\right)
=\int_0^2\frac{dt}t=\infty,
\end{align*}
which proves \eqref{eq:hardy-gamma-zero}. This completes the proof of
Lemma \ref{lem:hardy-gamma-zero}.
\end{proof}

\begin{proof}[Proof of Theorem \ref{thm:hardy-range}]
The sufficiency follows from Theorem \ref{thm:hardy-characterization}.
By Lemma \ref{lem:hardy-gamma-zero}, when $\gamma=0$, we obtain a
martingale $f\in H^p$ for which the left-hand side of
\eqref{eq:hardy-characterization} is infinite. Thus, the
characterization cannot hold in this case, which shows the necessity.
This completes the proof of Theorem \ref{thm:hardy-range}.
\end{proof}

The following proposition proves that, in Theorem
\ref{thm:hardy-characterization}, the weak $L^p(\mu_\gamma)$ quasinorm
cannot be replaced by the strong $L^p(\mu_\gamma)$ quasinorm.

\begin{proposition}\label{prop:hardy-strong}
Let $p\in(0,\infty)$, $\gamma\in\mathbb R$, and $f$ be a martingale.
Then
\begin{align*}
\int_0^1\left\|\frac{\mathcal R_t^{(u)}(f)}{t^{\gamma/p}}\right\|_
{L^p(\mu_\gamma)}^p\,du<\infty
\end{align*}
if and only if $d_kf=0$ almost everywhere for any $k\in\mathbb Z_+$.
\end{proposition}

\begin{proof}
If $d_kf=0$ almost everywhere for any $k\in\mathbb Z_+$, then
$\mathcal R_t^{(u)}(f)=0$ almost everywhere for any $u\in[0,1)$ and
$t\in(0,\infty)$, and hence the sufficiency holds. Conversely, assume
that there exists $j\in\mathbb Z_+$ such that $\|d_jf\|_{L^p}>0$. From
\eqref{eq:truncated-rademacher}, Tonelli's theorem,
\eqref{eq:interval-mass}, and \eqref{eq:khintchine-partial}, we infer
that
\begin{align*}
\int_0^1\left\|\frac{\mathcal R_t^{(u)}(f)}{t^{\gamma/p}}\right\|_
{L^p(\mu_\gamma)}^p\,du
&=\log2\sum_{k\in\mathbb Z_+}\int_0^1
\left\|\mathcal R^{(u)}(f)_k\right\|_{L^p}^p\,du\\
&\gtrsim\sum_{k=j}^\infty\int_\Omega
\left(\sum_{i=0}^k|d_if|^2\right)^{\frac p2}d\mathbb P
\geq\sum_{k=j}^\infty\|d_jf\|_{L^p}^p=\infty,
\end{align*}
which shows the necessity. This completes the proof of Proposition
\ref{prop:hardy-strong}.
\end{proof}

\subsection{Truncated Predictable Martingale Transforms}\label{sub:5-2}

Recall that a sequence $v:=\{v_k\}_{k\in\mathbb Z_+}$ of functions on
$\Omega$ is said to be \textit{predictable} if $v_0$ is
$\mathcal F_0$-measurable and $v_k$ is $\mathcal F_{k-1}$-measurable
for any $k\in\mathbb N$. For any predictable sequence $v$ with
$\|v_k\|_{L^\infty}\leq1$ for any $k\in\mathbb Z_+$, any
$f\in L^1$, and any $n\in\mathbb Z_+$, let
$$T_v(f)_n:=\sum_{k=0}^nv_kd_kf.$$
Moreover, for any $t\in(0,\infty)$, the
\textit{truncated predictable martingale transform} $T_{v,t}f$ is
defined by setting
\begin{align*}
T_{v,t}f:=\begin{cases}
T_v(f)_n&\text{if }t\in I_n\ \text{for some}\ n\in\mathbb Z_+,\\
0&\text{if }t\in[2,\infty).
\end{cases}
\end{align*}
If $T_v(f)_n$ converges in $L^1$ as $n\to\infty$, we denote its
\emph{limit} by $T_vf$. Using Burkholder's inequality \cite{B66} and the
martingale convergence theorem, we find that, for any $p\in(1,\infty)$
and $f\in L^p$, $T_v(f)_n$ converges in $L^p$ as
$n\to\infty$ and $\|T_vf\|_{L^p}\lesssim\|f\|_{L^p}$, where the implicit
positive constant depends only on $p$.

The following proposition establishes two-sided estimates for truncated
predictable martingale transforms.

\begin{proposition}\label{prop:truncated-transform}
Let $p\in[1,\infty)$ and $\gamma\in\mathbb R\setminus\{0\}$. Then the
following statements hold.
\begin{enumerate}
\item[\textup{(i)}]
For any $f\in L^1$ and any predictable sequence $v$ with
$\|v_k\|_{L^\infty}\leq1$ for any $k\in\mathbb Z_+$ such that
$T_v(f)_n$ converges in $L^p$ as $n\to\infty$,
\begin{align}\label{eq:truncated-transform-lower}
\frac1{|\gamma|}\|T_vf\|_{L^p}^p
\leq\left\|\frac{T_{v,t}f}{t^{\gamma/p}}\right\|_
{L^{p,\infty}(\mu_\gamma)}^p
\end{align}
and the constant $\frac1{|\gamma|}$ in
\eqref{eq:truncated-transform-lower} is optimal.

\item[\textup{(ii)}]
For any $C\in(0,\infty)$, the estimate
\begin{align}\label{eq:truncated-transform-upper}
\left\|\frac{T_{v,t}f}{t^{\gamma/p}}\right\|_
{L^{p,\infty}(\mu_\gamma)}^p\leq C\|T_vf\|_{L^p}^p
\end{align}
holds for any $f$ and $v$ as in \textup{(i)} if and only if
\begin{align}\label{eq:transform-doob}
\left\|\frac{\mathcal M_1(g)}{t^{\gamma/p}}\right\|_
{L^{p,\infty}(\mu_\gamma)}^p\leq C\|g\|_{L^p}^p,
\quad\forall\,g\in L^p.
\end{align}
\end{enumerate}
\end{proposition}

\begin{remark}
Different from the estimates for truncated Calder\'on--Zygmund operators
$T$ in \cite[Proposition~5.6]{DaiLYYZ2026}, in which the upper
estimate involves both $\|f\|_{L^p(\mathbb R^d)}$ and
$\|T(f)\|_{L^p(\mathbb R^d)}$ and the lower estimate holds with an
unspecified positive constant, Proposition
\ref{prop:truncated-transform}\textup{(i)} gives the lower estimate
with the best constant $\frac1{|\gamma|}$, and Proposition
\ref{prop:truncated-transform}\textup{(ii)} proves that the upper
estimate involves only $\|T_vf\|_{L^p}$. Moreover, by Proposition
\ref{prop:truncated-transform}\textup{(ii)}, Lemma
\ref{lem:theta-independence}, and Theorems \ref{thm:two-sided-main} and
\ref{thm:fixed-filtration-criterion}, the best constants in
\eqref{eq:truncated-transform-upper} are the same as those in
\eqref{eq:main-upper}, \eqref{eq:main-regular}, and
\eqref{eq:L1-estimate}.
\end{remark}

The proof of Proposition \ref{prop:truncated-transform} relies on the
following identity; see \cite[Proposition~5.8]{DaiLYYZ2026} for a related
refined Cotlar inequality.

\begin{lemma}\label{lem:martingale-cotlar}
Let $f\in L^1$ and $v$ be a predictable sequence with
$\|v_k\|_{L^\infty}\leq1$ for any $k\in\mathbb Z_+$. If
$T_v(f)_n$ converges in $L^1$ as $n\to\infty$, then, for any
$t\in(0,\infty)$ and almost every $x\in\Omega$,
\begin{align}\label{eq:martingale-Cotlar}
\left|T_{v,t}f(x)\right|=\mathcal M_1(T_vf)(x,t).
\end{align}
\end{lemma}

\begin{proof}
Fix $n\in\mathbb Z_+$. For any $k\in\mathbb N\cap(n,\infty)$, since
$v_k$ is $\mathcal F_{k-1}$-measurable and
$\mathbb E_{k-1}(d_kf)=0$, it follows that
$\mathbb E_n(v_kd_kf)=\mathbb E_n[v_k\mathbb E_{k-1}(d_kf)]=0$. Thus,
$\mathbb E_n[T_v(f)_m]=T_v(f)_n$ for any $m\in\mathbb Z_+\cap[n,\infty)$.
Letting $m\to\infty$, we obtain $\mathbb E_n(T_vf)=T_v(f)_n$, which,
together with \eqref{eq:localization}, further implies
\eqref{eq:martingale-Cotlar} for any $t\in I_n$. For any
$t\in[2,\infty)$, both sides of \eqref{eq:martingale-Cotlar} vanish.
This then completes the proof of Lemma \ref{lem:martingale-cotlar}.
\end{proof}

\begin{proof}[Proof of Proposition \ref{prop:truncated-transform}]
Let $f$ and $v$ be as in \textup{(i)}. Then $T_vf\in L^p$ and,
by \eqref{eq:martingale-Cotlar}, we have
\begin{align*}
\left\|\frac{T_{v,t}f}{t^{\gamma/p}}\right\|_
{L^{p,\infty}(\mu_\gamma)}^p
=\left\|\frac{\mathcal M_1(T_vf)}{t^{\gamma/p}}\right\|_
{L^{p,\infty}(\mu_\gamma)}^p.
\end{align*}
Thus, \eqref{eq:transform-doob} implies
\eqref{eq:truncated-transform-upper}. Moreover, since
$T_{v,t}f\to T_vf$ in $L^p$ as $t\to0^+$, from Lemma
\ref{lem:continuous-reverse} with $G_t:=T_{v,t}f$ for any
$t\in(0,\infty)$ and $g:=T_vf$, we deduce
\eqref{eq:truncated-transform-lower}. If $f:=\mathbf 1_\Omega$ and
$v_k:=1$ for any $k\in\mathbb Z_+$, then $T_vf=\mathbf 1_\Omega$ and hence,
using \eqref{eq:martingale-Cotlar} and Corollary \ref{cor:two-sided-all-p}
with $f_k:=1$ for any $k\in\mathbb Z_+$, we find that \eqref{eq:truncated-transform-lower}
becomes an equality, which shows the optimality in \textup{(i)}.

Conversely, assume that \eqref{eq:truncated-transform-upper} holds for any
$f$ and $v$ as in \textup{(i)}. For any $g\in L^p$, let $f:=g$ and
$v_k:=1$ for any $k\in\mathbb Z_+$. Then $T_v(g)_n=\mathbb E_ng$ for any
$n\in\mathbb Z_+$ and, by the martingale convergence theorem, $\mathbb E_ng$
converges to $T_vg$ in $L^p$ as $n\to\infty$. From this and
$\|\mathbb E_ng\|_{L^p}\leq\|g\|_{L^p}$ for any $n\in\mathbb Z_+$, we infer that
$\|T_vg\|_{L^p}\leq\|g\|_{L^p}$. Moreover, \eqref{eq:localization} gives
$|T_{v,t}g|=\mathcal M_1(g)(\cdot,t)$ for any $t\in(0,\infty)$. Thus,
\eqref{eq:truncated-transform-upper} implies \eqref{eq:transform-doob}.
This completes the proof of Proposition \ref{prop:truncated-transform}.
\end{proof}

\section{Generators of Semigroups Defined by Martingale
Differences}\label{sec:generators}

In this section, we apply the main results to the generator of a semigroup
defined by martingale differences. We first introduce this semigroup and
give its basic properties in Subsection \ref{sub:6-1}. We then establish the
weak-type characterizations of its generator with the sharp ranges of $p$
and $\gamma$ in Subsection \ref{sub:6-2}. Finally, in Subsection
\ref{sub:6-3}, we determine when the best constant in the upper estimate
equals $\frac1{|\gamma|}$. Throughout this section, we always assume that
$\{\mathcal F_k\}_{k\in\mathbb Z_+}$ generates $\mathcal F$.

\subsection{The Semigroup Defined by Martingale
Differences}\label{sub:6-1}

For any $p\in[1,\infty)$, let $\mathscr D_p(\mathcal N)$ be the set of
all $f\in L^p$ such that $\sum_{k=0}^N2^kd_kf$ converges in
$L^p$ as $N\to\infty$, where $\{d_k\}_{k\in\mathbb Z_+}$ are
the martingale differences in Section \ref{sec:hardy}. For any
$f\in\mathscr D_p(\mathcal N)$, $h\in L^p$, and
$t\in(0,\infty)$, let
\begin{align*}
\mathcal Nf:=\sum_{k\in\mathbb Z_+}2^kd_kf
\ \ \mathrm{and}\ \
P_th:=\sum_{k\in\mathbb Z_+}e^{-t2^k}d_kh,
\end{align*}
and let $P_0h:=h$. Moreover, let
\begin{align*}
b(z):=\frac{1-e^{-z}}z=\int_0^1e^{-zs}\,ds,
\quad\forall\,z\in(0,\infty).
\end{align*}
Then both $z\mapsto e^{-z}$ and $b$ are decreasing on $(0,\infty)$,
tend to $1$ as $z\to0^+$, and tend to $0$ as $z\to\infty$. The
following lemma ensures that the series defining $P_th$ converges in
$L^p$.

\begin{lemma}\label{lem:semigroup-representation}
Let $p\in[1,\infty)$, $h\in L^p$, and $m$ be a decreasing
function on $(0,\infty)$ such that $\lim_{z\to0^+}m(z)=1$ and
$\lim_{z\to\infty}m(z)=0$. Then, for any $t\in(0,\infty)$,
\begin{align}\label{eq:Pt-positive-representation}
\sum_{k\in\mathbb Z_+}m\left(t2^k\right)d_kh
=\sum_{k\in\mathbb Z_+}\left[m\left(t2^k\right)-m\left(t2^{k+1}\right)
\right]\mathbb E_kh,
\end{align}
where both series converge in $L^p$. Moreover, both sides
of \eqref{eq:Pt-positive-representation} tend to $h$ in $L^p$
as $t\to0^+$.
\end{lemma}

\begin{proof}
Fix $t\in(0,\infty)$. By the Abel summation and $d_0h=\mathbb E_0h$, we
find that, for any $N\in\mathbb Z_+$,
\begin{align*}
\sum_{k=0}^Nm\left(t2^k\right)d_kh=m\left(t2^N\right)\mathbb E_Nh
+\sum_{k=0}^{N-1}\left[m\left(t2^k\right)-m\left(t2^{k+1}\right)\right]
\mathbb E_kh.
\end{align*}
Since $m$ is decreasing, $m(t2^N)\to0$ as $N\to\infty$, and
$\|\mathbb E_kh\|_{L^p}\leq\|h\|_{L^p}$ for any $k\in\mathbb Z_+$, we deduce
that both series in \eqref{eq:Pt-positive-representation} converge in
$L^p$, that \eqref{eq:Pt-positive-representation} holds, and
that
\begin{align}\label{eq:multiplier-contraction}
\left\|\sum_{k\in\mathbb Z_+}m\left(t2^k\right)d_kh\right\|_{L^p}
\leq m(t)\|h\|_{L^p}\leq\|h\|_{L^p}.
\end{align}
Moreover, for any $N\in\mathbb Z_+$, we have
\begin{align*}
\sum_{k\in\mathbb Z_+}m\left(t2^k\right)d_k\left(\mathbb E_Nh\right)
=\sum_{k=0}^Nm\left(t2^k\right)d_kh,
\end{align*}
which tends to $\mathbb E_Nh$ in $L^p$ as $t\to0^+$ because
$m(z)\to1$ as $z\to0^+$. From this,
\eqref{eq:multiplier-contraction} with $h$ replaced by
$h-\mathbb E_Nh$, and the fact that $\mathbb E_Nh\to h$ in
$L^p$ as $N\to\infty$, we infer that both sides of
\eqref{eq:Pt-positive-representation} tend to $h$ in $L^p$ as
$t\to0^+$. This completes the proof of Lemma
\ref{lem:semigroup-representation}.
\end{proof}

Using Lemma \ref{lem:semigroup-representation}, we now prove that
$\{P_t\}_{t\in[0,\infty)}$ is a semigroup on $L^p$ with
infinitesimal generator $-\mathcal N$.

\begin{proposition}\label{prop:number-semigroup}
Let $p\in[1,\infty)$. Then $\{P_t\}_{t\in[0,\infty)}$ is a strongly
continuous semigroup of positive contractions on $L^p$ with
infinitesimal generator $-\mathcal N:\mathscr D_p(\mathcal N)\to
L^p$. Moreover, for any $f\in\mathscr D_p(\mathcal N)$ and
$t\in(0,\infty)$,
\begin{align}\label{eq:generator-multiplier}
\frac{f-P_tf}t=\sum_{k\in\mathbb Z_+}b\left(t2^k\right)d_k(\mathcal Nf)
=\sum_{k\in\mathbb Z_+}\left[b\left(t2^k\right)
-b\left(t2^{k+1}\right)\right]\mathbb E_k(\mathcal Nf),
\end{align}
and $\mathcal N$ is invertible with, for any $g\in L^p$,
\begin{align}\label{eq:generator-inverse}
\mathcal N^{-1}g=\sum_{k\in\mathbb Z_+}2^{-k-1}\mathbb E_kg
\ \ \mathrm{and}\ \
\left\|\mathcal N^{-1}g\right\|_{L^p}\leq\|g\|_{L^p}.
\end{align}
\end{proposition}

\begin{proof}
Let $h\in L^p$. By Lemma \ref{lem:semigroup-representation}
with $m(z):=e^{-z}$, we find that, for any $t\in(0,\infty)$,
$P_th\geq0$ if $h\geq0$, $\|P_th\|_{L^p}\leq\|h\|_{L^p}$, and $P_th\to h$ in
$L^p$ as $t\to0^+$. Moreover, obviously,
$d_jd_k=\mathbf 1_{\{j=k\}}d_k$ and $\|d_kh\|_{L^p}\leq2\|h\|_{L^p}$ for any
$j,k\in\mathbb Z_+$, and hence $d_kP_th=e^{-t2^k}d_kh$ for any
$k\in\mathbb Z_+$ and $t\in[0,\infty)$. Thus, for any
$s,t\in[0,\infty)$ and $k\in\mathbb Z_+$, both $d_k(P_tP_sh)$ and
$d_k(P_{t+s}h)$ equal $e^{-(t+s)2^k}d_kh$, which, combined with
$\mathbb E_Nh\to h$ in $L^p$ as $N\to\infty$, further implies
that $P_tP_sh=P_{t+s}h$.

Let $f\in\mathscr D_p(\mathcal N)$. Then $d_k(\mathcal Nf)=2^kd_kf$.
Consequently, for any $k\in\mathbb Z_+$ and $t\in(0,\infty)$,
\begin{align*}
d_k\left(\frac{f-P_tf}t\right)=\frac{1-e^{-t2^k}}td_kf
=b\left(t2^k\right)d_k(\mathcal Nf).
\end{align*}
From this, Lemma \ref{lem:semigroup-representation} with $m:=b$ and
$h:=\mathcal Nf$, and $\mathbb E_Nh\to h$ in $L^p$ as
$N\to\infty$, we deduce \eqref{eq:generator-multiplier}, which,
together with Lemma \ref{lem:semigroup-representation} with $m:=b$ and
$h:=\mathcal Nf$ again, further implies that
$\frac{P_tf-f}t\to-\mathcal Nf$ in $L^p$ as $t\to0^+$.
Conversely, let $h\in L^p$, and assume that $\frac{P_th-h}t$
converges in $L^p$ to some $u\in L^p$ as $t\to0^+$.
Since $d_k$ is bounded on $L^p$ and $d_kP_th=e^{-t2^k}d_kh$
for any $t\in(0,\infty)$, we infer that, for any $k\in\mathbb Z_+$,
\begin{align*}
d_ku=\lim_{t\to0^+}\frac{e^{-t2^k}-1}td_kh=-2^kd_kh.
\end{align*}
Thus, $\sum_{k=0}^N2^kd_kh=-\mathbb E_Nu\to-u$ in $L^p$ as
$N\to\infty$, which implies that $h\in\mathscr D_p(\mathcal N)$ and
$\mathcal Nh=-u$. Therefore, the infinitesimal generator of
$\{P_t\}_{t\in[0,\infty)}$ is $-\mathcal N$.

Finally, let $g\in L^p$ and
$f:=\sum_{k\in\mathbb Z_+}2^{-k-1}\mathbb E_kg$. From
$\sum_{k\in\mathbb Z_+}2^{-k-1}=1$, it follows that this series
converges in $L^p$ and $\|f\|_{L^p}\leq\|g\|_{L^p}$. By the tower
property, we have, for any $k\in\mathbb Z_+$,
\begin{align*}
d_kf=\sum_{j=k}^\infty2^{-j-1}d_kg=2^{-k}d_kg,
\end{align*}
and hence $\sum_{k=0}^N2^kd_kf=\mathbb E_Ng\to g$ in $L^p$ as
$N\to\infty$. Thus, $f\in\mathscr D_p(\mathcal N)$ and
$\mathcal Nf=g$. Moreover, if $h\in\mathscr D_p(\mathcal N)$ and
$\mathcal Nh=0$, then $d_kh=2^{-k}d_k(\mathcal Nh)=0$ for any
$k\in\mathbb Z_+$, which implies that $h=0$. Therefore, $\mathcal N$ is
invertible and \eqref{eq:generator-inverse} holds. This completes the
proof of Proposition \ref{prop:number-semigroup}.
\end{proof}

To consider the weak-type quasinorms of $\frac{P_tf-f}t$ on
$\Omega\times(0,\infty)$, we need the following pointwise
representative of the series in \eqref{eq:generator-multiplier}.

\begin{lemma}\label{lem:semigroup-version}
Let $p\in[1,\infty)$, $g\in L^p$, and $E$ be a
$\mathbb P$-null set such that, for any $x\in\Omega\setminus E$ and
$k\in\mathbb Z_+$, $|\mathbb E_kg(x)|\leq\mathbb E_k|g|(x)$ and
$(|g|)^*(x)<\infty$. For any $(x,t)\in\Omega\times(0,\infty)$, let
\begin{align*}
\mathcal B_tg(x):=\sum_{k\in\mathbb Z_+}\left[b\left(t2^k\right)
-b\left(t2^{k+1}\right)\right]\mathbb E_kg(x)
\end{align*}
if $x\in\Omega\setminus E$, and $\mathcal B_tg(x):=0$ if $x\in E$; let
$\mathcal B_t(|g|)$ be defined in the same way with $g$ replaced by
$|g|$. Then $(x,t)\mapsto\mathcal B_tg(x)$ is measurable on
$\Omega\times(0,\infty)$ and the following assertions hold.
\begin{enumerate}
\item[\textup{(i)}]
For any $t\in(0,\infty)$,
$\mathcal B_tg=\sum_{k\in\mathbb Z_+}b(t2^k)d_kg$ almost everywhere on
$\Omega$.

\item[\textup{(ii)}]
For any $x\in\Omega$, $t\mapsto\mathcal B_tg(x)$ is continuous on
$(0,\infty)$.

\item[\textup{(iii)}]
For any $(x,t)\in\Omega\times(0,\infty)$,
$|\mathcal B_tg(x)|\leq\mathcal B_t(|g|)(x)\leq(|g|)^*(x)$, and
$\mathcal B_tg(x)\geq0$ if $g\geq0$.
\end{enumerate}
\end{lemma}

\begin{proof}
From Doob's weak-type $(1,1)$ inequality, we deduce that such a $\mathbb P$-null set
$E$ exists. Since $b$ is decreasing and $\lim_{z\to\infty}b(z)=0$, it
follows that, for any $t\in(0,\infty)$ and $N\in\mathbb Z_+$,
\begin{align*}
\sum_{k=N+1}^\infty\left[b\left(t2^k\right)-b\left(t2^{k+1}\right)
\right]=b\left(t2^{N+1}\right).
\end{align*}
Thus, for any $x\in\Omega\setminus E$, $a\in(0,\infty)$, and
$t\in[a,\infty)$,
\begin{align*}
\sum_{k=N+1}^\infty\left[b\left(t2^k\right)-b\left(t2^{k+1}\right)
\right]\left|\mathbb E_kg(x)\right|
\leq b\left(t2^{N+1}\right)(|g|)^*(x)
\leq b\left(a2^{N+1}\right)(|g|)^*(x),
\end{align*}
which tends to $0$ as $N\to\infty$. Therefore, the series converges absolutely and
uniformly in $t\in[a,\infty)$, which, combined with the continuity of
each term in $t$, implies \textup{(ii)} and the measurability of
$(x,t)\mapsto\mathcal B_tg(x)$. Assertion \textup{(i)} follows from
\eqref{eq:Pt-positive-representation} with $m:=b$ and $h:=g$, and
\textup{(iii)} is a consequence of $\sum_{k\in\mathbb Z_+}[b(t2^k)-b(t2^{k+1})]
=b(t)\leq1$. This completes the proof of Lemma
\ref{lem:semigroup-version}.
\end{proof}

By \eqref{eq:generator-multiplier} and Lemma
\ref{lem:semigroup-version}\textup{(i)}, for any
$f\in\mathscr D_p(\mathcal N)$ and $t\in(0,\infty)$,
$\frac{f-P_tf}t=\mathcal B_t(\mathcal Nf)$ almost everywhere on
$\Omega$. Using this and Tonelli's theorem, for any $\gamma\in\mathbb R$ we
regard $\frac{P_tf-f}t$ as the function $-\mathcal B_t(\mathcal Nf)$ on
$\Omega\times(0,\infty)$, which changes $\frac{P_tf-f}t$ only on a
$\mu_\gamma$-null set.

\subsection{Weak-Type Characterizations of the Generator}\label{sub:6-2}

We now establish the weak-type characterizations of the generator
$-\mathcal N$; see also \cite[Theorem~3.2]{DaiLYYZ2026} for the
generators of one-parameter families of linear operators and \cite[Theorem~6.10]{GYYZ2026} for
the Caffarelli--Silvestre extension.

\begin{theorem}\label{thm:generator-characterization}
Let $p\in[1,\infty)$ and $\gamma\in\mathbb R\setminus\{0\}$. Then, for
any $f\in\mathscr D_p(\mathcal N)$,
\begin{align}\label{eq:generator-characterization}
\frac1{|\gamma|}\|\mathcal Nf\|_{L^p}^p
\leq\left\|\frac{P_tf-f}{t^{1+\gamma/p}}\right\|_
{L^{p,\infty}(\mu_\gamma)}^p,
\end{align}
and the constant $\frac1{|\gamma|}$ in
\eqref{eq:generator-characterization} is optimal. Moreover, the
following statements are equivalent.
\begin{enumerate}
\item[\textup{(i)}]
There exists $C_1\in(0,\infty)$ such that
\begin{align}\label{eq:semigroup-doob}
\left\|\frac{\mathcal M_1(g)}{t^{\gamma/p}}\right\|_
{L^{p,\infty}(\mu_\gamma)}^p\leq C_1\|g\|_{L^p}^p,
\quad\forall\,g\in L^p.
\end{align}
\item[\textup{(ii)}]
There exists $C_2\in(0,\infty)$ such that
\begin{align}\label{eq:semigroup-upper}
\left\|\frac{P_tf-f}{t^{1+\gamma/p}}\right\|_
{L^{p,\infty}(\mu_\gamma)}^p\leq C_2\|\mathcal Nf\|_{L^p}^p,
\quad\forall\,f\in\mathscr D_p(\mathcal N).
\end{align}
\end{enumerate}
Furthermore, whenever these estimates hold, their best constants $C_1$
and $C_2$ satisfy
\begin{align*}
A_p^{-1}C_1\leq C_2\leq A_pC_1,
\end{align*}
where $A_p\in(0,\infty)$ depends only on $p$.
\end{theorem}

\begin{proof}
Let $f\in\mathscr D_p(\mathcal N)$ and $g:=\mathcal Nf$. By
Proposition \ref{prop:number-semigroup}, we have
$\frac{P_tf-f}t\to-\mathcal Nf$ in $L^p$ as $t\to0^+$, which,
together with Lemma \ref{lem:continuous-reverse}, implies
\eqref{eq:generator-characterization}. To show the optimality, let
$f:=\mathbf 1_\Omega$. Then $\mathcal Nf=\mathbf 1_\Omega$ and
$\frac{f-P_tf}t=b(t)\mathbf 1_\Omega$ with $b(t)\leq1$ for any
$t\in(0,\infty)$. From this and \eqref{eq:intro-weak-identity},
we infer that
\begin{align*}
\left\|\frac{P_tf-f}{t^{1+\gamma/p}}\right\|_
{L^{p,\infty}(\mu_\gamma)}^p
\leq\left\|\frac{\mathbf 1_\Omega}{t^{\gamma/p}}\right\|_
{L^{p,\infty}(\mu_\gamma)}^p
=\frac1{|\gamma|}=\frac1{|\gamma|}\|\mathcal Nf\|_{L^p}^p,
\end{align*}
which completes the proof of the optimality of the constant $\frac1{|\gamma|}$ in
\eqref{eq:generator-characterization}.

We next prove the equivalence of \textup{(i)} and \textup{(ii)}. A
direct calculation gives, for any $z\in(0,\infty)$,
\begin{align}\label{eq:semigroup-coefficients}
b(z)-b(2z)=\frac{(1-e^{-z})^2}{2z}\leq\min\left\{z,z^{-1}\right\}
\end{align}
and, for any $z\in[1,2]$,
\begin{align}\label{eq:semigroup-coefficients-lower}
b(z)-b(2z)\geq\frac{(1-e^{-1})^2}4.
\end{align}

\emph{\textup{(i)} $\Longrightarrow$ \textup{(ii)}.}
Assume \textup{(i)} and let $f\in\mathscr D_p(\mathcal N)$ and
$g:=\mathcal Nf$. For any $t\in(0,\infty)$, let $n\in\mathbb Z$ satisfy
$t\in[2^{-n},2^{1-n})$. Using \eqref{eq:semigroup-coefficients} and
Definition \ref{df:lifted-doob}, we find that, for any $j\in\mathbb Z$
with $n+j\in\mathbb Z_+$,
\begin{align*}
b\left(t2^{n+j}\right)-b\left(t2^{n+j+1}\right)\leq
\min\left\{2^{j+1},2^{-j}\right\}\leq2^{1-|j|}
\end{align*}
and $|\mathbb E_{n+j}g|\leq \mathcal M_{2^j}(|g|)(\cdot,t)$,
while $\mathcal M_{2^j}(|g|)(\cdot,t)=0$ if $n+j<0$. From these,
\eqref{eq:generator-multiplier}, and Lemma \ref{lem:semigroup-version},
it follows that, $\mu_\gamma$-almost everywhere,
\begin{align}\label{eq:poisson-Doob-control}
\frac{|P_tf-f|}t
\leq2\sum_{j\in\mathbb Z}2^{-|j|}\mathcal M_{2^j}(|g|)(\cdot,t).
\end{align}
Note that $2\sum_{j\in\mathbb Z}2^{-\frac{|j|}2}=6+4\sqrt2$. Thus, if
$\frac{|P_tf-f|}{t^{1+\gamma/p}}>\lambda$ for some
$\lambda\in(0,\infty)$, then, by \eqref{eq:poisson-Doob-control},
there exists $j\in\mathbb Z$ such that
$\frac{\mathcal M_{2^j}(|g|)}{t^{\gamma/p}}>
\frac{\lambda2^{|j|/2}}{6+4\sqrt2}$. Using this, Lemma
\ref{lem:theta-independence}, and \eqref{eq:semigroup-doob}, we conclude
that, for any $\lambda\in(0,\infty)$,
\begin{align*}
&\lambda^p\mu_\gamma\left(\left\{
\frac{|P_tf-f|}{t^{1+\gamma/p}}>\lambda\right\}\right)\\
&\quad\leq\lambda^p\sum_{j\in\mathbb Z}\mu_\gamma\left(\left\{
\frac{\mathcal M_{2^j}(|g|)}{t^{\gamma/p}}>
\frac{\lambda2^{\frac{|j|}2}}{6+4\sqrt2}\right\}\right)\\
&\quad\leq\left(6+4\sqrt2\right)^p\sum_{j\in\mathbb Z}
2^{-\frac{p|j|}2}
\left\|\frac{\mathcal M_1(|g|)}{t^{\gamma/p}}\right\|_
{L^{p,\infty}(\mu_\gamma)}^p\\
&\quad\leq\left(6+4\sqrt2\right)^p C_1\|\mathcal Nf\|_{L^p}^p
\sum_{j\in\mathbb Z}2^{-\frac{p|j|}2}.
\end{align*}
Taking the supremum over $\lambda\in(0,\infty)$, we obtain
\textup{(ii)} with
$C_2=(6+4\sqrt2)^pC_1\sum_{j\in\mathbb Z}2^{-\frac{p|j|}2}$.

\emph{\textup{(ii)} $\Longrightarrow$ \textup{(i)}.}
Assume \textup{(ii)}. Let $g\in L^p$ and
$f:=\mathcal N^{-1}(|g|)\in\mathscr D_p(\mathcal N)$. Then
$\mathcal Nf=|g|$. By \eqref{eq:generator-multiplier} and
\eqref{eq:semigroup-coefficients-lower}, we find that, for any
$k\in\mathbb Z_+$ and $t\in I_k$,
\begin{align*}
\frac{f-P_tf}t
&=\sum_{j\in\mathbb Z_+}\left[b\left(t2^j\right)
-b\left(t2^{j+1}\right)\right]\mathbb E_j|g|\\
&\geq\left[b\left(t2^k\right)-b\left(t2^{k+1}\right)\right]
\mathbb E_k|g|
\geq\frac{(1-e^{-1})^2}4\mathcal M_1(|g|)(\cdot,t)
\end{align*}
almost everywhere on $\Omega$. From this,
$\mathcal M_1(|g|)(\cdot,t)=0$ for any $t\in[2,\infty)$, and
$\mathcal M_1(g)\leq\mathcal M_1(|g|)$, we deduce that
\begin{align}\label{eq:semigroup-Doob-lower}
\left\|\frac{\mathcal M_1(g)}{t^{\gamma/p}}\right\|_
{L^{p,\infty}(\mu_\gamma)}^p
\leq\left[\frac4{(1-e^{-1})^2}\right]^p
\left\|\frac{P_tf-f}{t^{1+\gamma/p}}\right\|_
{L^{p,\infty}(\mu_\gamma)}^p.
\end{align}
It follows from \textup{(ii)} that the right-hand side of \eqref{eq:semigroup-Doob-lower}
is at most $[\frac4{(1-e^{-1})^2}]^pC_2\|g\|_{L^p}^p$, and hence
\textup{(i)} holds with $C_1=[\frac4{(1-e^{-1})^2}]^pC_2$.

Finally, let
\begin{align*}
A_p:=\max\left\{\left(6+4\sqrt2\right)^p\sum_{j\in\mathbb Z}
2^{-\frac{p|j|}2},\left[\frac4{(1-e^{-1})^2}\right]^p\right\}.
\end{align*}
Then the best constants $C_1$ and $C_2$ satisfy
$A_p^{-1}C_1\leq C_2\leq A_pC_1$. This completes the proof of Theorem
\ref{thm:generator-characterization}.
\end{proof}

\begin{corollary}\label{cor:generator-ranges}
Let $p\in[1,\infty)$ and $\gamma\in\mathbb R\setminus\{0\}$. Then the
following assertions hold.
\begin{enumerate}
\item[\textup{(i)}]
The estimate \eqref{eq:semigroup-upper} holds with some
$C_2\in(0,\infty)$ uniformly over all probability spaces and their
generating filtrations if and only if $p\in(1,\infty)$ and $\gamma\in\mathbb R\setminus\{0\}$, or
$p\in[1,\infty)$ and $\gamma\in(0,\infty)$.

\item[\textup{(ii)}]
If $p=1$, $\gamma\in(-\infty,0)$, and $R\in[1,\infty)$, then
\eqref{eq:semigroup-upper} holds with some $C_2\in(0,\infty)$
uniformly over all probability spaces and their generating
$R$-regular filtrations if and only if either $R\in[1,2)$ or
$\gamma\in(-\infty,-\log_2R)$.

\item[\textup{(iii)}]
If $p=1$ and $\gamma\in(-\infty,0)$, then, on a given generating
filtration $\mathbb F$, \eqref{eq:semigroup-upper} holds with some
$C_2\in(0,\infty)$ if and only if $K_\gamma(\mathbb F)<\infty$.
\end{enumerate}
\end{corollary}

\begin{proof}
Using Theorem \ref{thm:generator-characterization} and Lemma
\ref{lem:theta-independence}, we conclude that the uniform validity of
\eqref{eq:semigroup-upper} over a class of generating filtrations is
equivalent to that of \eqref{eq:main-upper} over the same class. Thus,
the sufficiency in \textup{(i)} and \textup{(ii)} follows, respectively, from Theorems
\ref{thm:two-sided-main}\textup{(ii)} and
\ref{thm:regular-l1-optimal-constant}. Moreover, for any
$\gamma\in(-\infty,0)$ and $R\in[2,\infty)\cap[2^{-\gamma},\infty)$, by
Lemma \ref{lem:bernoulli} and Proposition \ref{prop:bernoulli-all-R},
we find that the Bernoulli filtration with parameter $\frac1R$ generates $\mathcal F$, is
$R$-regular, and does not satisfy \eqref{eq:main-upper} with $p=1$ and any
$C\in(0,\infty)$, which implies the necessity in \textup{(i)} and \textup{(ii)}.
From Theorem \ref{thm:fixed-filtration-criterion}, we infer assertion \textup{(iii)}.
This completes the proof of
Corollary \ref{cor:generator-ranges}.
\end{proof}

We next show that the restrictions $\gamma\neq0$ and $p\in[1,\infty)$
in Theorem \ref{thm:generator-characterization} are necessary. The
following lemma excludes $\gamma=0$ on any generating filtration.

\begin{lemma}\label{lem:generator-gamma-zero}
Let $p\in[1,\infty)$ and $f\in\mathscr D_p(\mathcal N)$ be not zero
almost everywhere. Then there exists $\lambda_0\in(0,\infty)$ such
that, for any $\lambda\in(0,\lambda_0)$,
\begin{align}\label{eq:generator-gamma-zero}
\mu_0\left(\left\{(x,t)\in\Omega\times(0,\infty):\
\frac{|P_tf(x)-f(x)|}t>\lambda\right\}\right)=\infty.
\end{align}
\end{lemma}

\begin{proof}
Using Proposition \ref{prop:number-semigroup}, we conclude that $\mathcal N$ is invertible,
and hence $\mathcal Nf$ is not zero almost everywhere. Thus, there
exists $\lambda_0\in(0,\infty)$ such that
$c_0:=\mathbb P(\{|\mathcal Nf|>2\lambda_0\})>0$. Let
$\lambda\in(0,\lambda_0)$. For any $t\in(0,\infty)$, we have
\begin{align*}
\mathbb P\left(\left\{\frac{|P_tf-f|}t>\lambda\right\}\right)
\geq c_0-\mathbb P\left(\left\{\left|\frac{P_tf-f}t+\mathcal Nf\right|
>\lambda_0\right\}\right).
\end{align*}
Since $\frac{P_tf-f}t\to-\mathcal Nf$ in $L^p$ as $t\to0^+$, we
deduce that there exists $t_0\in(0,\infty)$ such that the left-hand
side of this inequality is at least $\frac{c_0}2$ for any
$t\in(0,t_0)$. From this and Tonelli's theorem, we infer that the
left-hand side of \eqref{eq:generator-gamma-zero} is at least
$\frac{c_0}2\int_0^{t_0}\frac{dt}t=\infty$. This completes the proof of
Lemma \ref{lem:generator-gamma-zero}.
\end{proof}

The following lemma gives the sharpness of the restriction $p\in[1,\infty)$ for the
upper estimate \eqref{eq:semigroup-upper}.

\begin{lemma}\label{lem:generator-p-small}
Let $p\in(0,1)$, $\gamma\in\mathbb R\setminus\{0\}$, and the
filtration be as in Proposition \ref{prop:p-small-sharp}. Then there
exist $\{f_N\}_{N\in\mathbb N}\subset\mathscr D_1(\mathcal N)$ such
that $f_N,\mathcal Nf_N\in L^\infty$ for any $N\in\mathbb N$,
$\lim_{N\to\infty}\|\mathcal Nf_N\|_{L^p}=0$, and
\begin{align}\label{eq:generator-p-small}
\inf_{N\in\mathbb N}
\left\|\frac{P_tf_N-f_N}{t^{1+\gamma/p}}\right\|_
{L^{p,\infty}(\mu_\gamma)}>0.
\end{align}
\end{lemma}

\begin{proof}
For any $N\in\mathbb N$, let $g_N:=2^N\mathbf 1_{[0,2^{-N})}$ and
$f_N:=\mathcal N^{-1}g_N$, where $\mathcal N^{-1}$ is as in
\eqref{eq:generator-inverse} with $p=1$. Then
$\mathcal Nf_N=g_N\in L^\infty$ and, by
\eqref{eq:generator-inverse}, $\|f_N\|_{L^\infty}\leq
\|g_N\|_{L^\infty}$. Moreover,
$\|\mathcal Nf_N\|_{L^p}^p=2^{N(p-1)}\to0$ as $N\to\infty$. On the other
hand, the pointwise lower estimate in the proof of
\eqref{eq:semigroup-Doob-lower} holds for any $p\in(0,1)$.
Using this, \eqref{eq:semigroup-Doob-lower}, and \eqref{eq:p-small-lower} with
$f$ replaced by $g_N$, we find that
\begin{align*}
\left\|\frac{P_tf_N-f_N}{t^{1+\gamma/p}}\right\|_
{L^{p,\infty}(\mu_\gamma)}^p
\geq\left[\frac{(1-e^{-1})^2}4\right]^p
\left\|\frac{\mathcal M_1(g_N)}{t^{\gamma/p}}\right\|_
{L^{p,\infty}(\mu_\gamma)}^p
\geq\left[\frac{(1-e^{-1})^2}4\right]^p
\lambda^p\frac{2^\gamma-1}{\gamma},
\end{align*}
where $\lambda$ is as in the proof of Proposition
\ref{prop:p-small-sharp}. This proves \eqref{eq:generator-p-small} and
hence completes the proof of Lemma \ref{lem:generator-p-small}.
\end{proof}

The following proposition establishes that the weak $L^p(\mu_\gamma)$
quasinorm in \eqref{eq:semigroup-upper} cannot be replaced by the strong
$L^p(\mu_\gamma)$ norm.

\begin{proposition}\label{prop:generator-strong}
Let $p\in[1,\infty)$, $\gamma\in\mathbb R$, and
$f\in\mathscr D_p(\mathcal N)$. Then
\begin{align*}
\left\|\frac{P_tf-f}{t^{1+\gamma/p}}\right\|_{L^p(\mu_\gamma)}<\infty
\end{align*}
if and only if $f=0$ almost everywhere.
\end{proposition}

\begin{proof}
If $f=0$ almost everywhere, then $P_tf-f=0$ almost everywhere for any
$t\in(0,\infty)$, which shows the sufficiency. Conversely, assume that
$f$ is not zero almost everywhere. By Proposition
\ref{prop:number-semigroup}, $\mathcal Nf$ is not zero almost
everywhere and $\|\frac{P_tf-f}t\|_{L^p}\to\|\mathcal Nf\|_{L^p}>0$ as
$t\to0^+$. From this and Tonelli's theorem, it follows that
\begin{align*}
\left\|\frac{P_tf-f}{t^{1+\gamma/p}}\right\|_{L^p(\mu_\gamma)}^p
=\int_0^\infty\left\|\frac{P_tf-f}{t}\right\|_{L^p}^p\,\frac{dt}{t}=\infty,
\end{align*}
which proves the necessity. This completes the proof of Proposition
\ref{prop:generator-strong}.
\end{proof}

\begin{remark}
In \cite[Theorem~3.2]{DaiLYYZ2026}, a two-sided estimate for the
generators of one-parameter families of linear operators is
obtained on spaces of homogeneous type with upper dimension $s$ under
the assumption that $\gamma\neq0$ when $p\in(1,\infty)$ and
$\gamma\in\mathbb R\setminus[-s,0]$ when $p=1$. Different from
\cite[Theorem~3.2]{DaiLYYZ2026}, the lower estimate in Theorem
\ref{thm:generator-characterization} holds with the best constant
$\frac1{|\gamma|}$ for any $\gamma\in\mathbb R\setminus\{0\}$, and the
upper estimate is equivalent to the upper estimate for the lifted Doob
maximal operator, so that Corollary \ref{cor:generator-ranges}
determines its sharp ranges via the regularity of filtrations and via
stopping times. Moreover, Lemmas \ref{lem:generator-gamma-zero} and
\ref{lem:generator-p-small} show that the restrictions
$\gamma\neq0$ and $p\in[1,\infty)$ are necessary, and Proposition
\ref{prop:generator-strong} proves that, as in
\cite[Proposition~3.1]{DaiLYYZ2026}, the weak $L^p(\mu_\gamma)$
quasinorm in \eqref{eq:semigroup-upper} cannot be replaced by the
strong $L^p(\mu_\gamma)$ norm.
\end{remark}

\subsection{Exact Norms}\label{sub:6-3}

Using Theorem \ref{thm:generator-characterization}, we find that the lower estimate
\eqref{eq:generator-characterization} holds with the best constant
$\frac1{|\gamma|}$.  The following result determines when the upper
estimate \eqref{eq:semigroup-upper} also holds with the constant
$\frac1{|\gamma|}$.

\begin{proposition}\label{prop:semigroup-exact-norm}
The following statements hold.
\begin{enumerate}
\item[\textup{(i)}]
If $p\in[1,\infty)$ and $\gamma\in(0,\infty)$, or if $p\in(1,\infty)$ and
$\gamma\in(-\infty,-\frac p{p-1}]$, then, for any
$f\in\mathscr D_p(\mathcal N)$,
\begin{align}\label{eq:semigroup-exact-norm}
\left\|\frac{P_tf-f}{t^{1+\gamma/p}}\right\|_{L^{p,\infty}(\mu_\gamma)}^p
=\frac1{|\gamma|}\|\mathcal Nf\|_{L^p}^p.
\end{align}

\item[\textup{(ii)}]
If $p\in(1,\infty)$ and $\gamma\in(-\frac p{p-1},0)$, then the best
uniform constant $C_2$ in \eqref{eq:semigroup-upper} over all
probability spaces and their generating filtrations is strictly
greater than $\frac1{|\gamma|}$.
\end{enumerate}
\end{proposition}

\begin{remark}
When $p\in(1,\infty)$ and $\gamma\in(-\frac p{p-1},0)$, by Theorems
\ref{thm:generator-characterization} and
\ref{thm:exact-negative-constant} and Proposition
\ref{prop:semigroup-exact-norm}\textup{(ii)}, the best uniform constant
$C_2$ in \eqref{eq:semigroup-upper} belongs to
$(\frac1{|\gamma|},\frac{A_pB_{p,\gamma}}{|\gamma|}]$, where $A_p$ is
as in Theorem \ref{thm:generator-characterization}. It remains unclear
what the exact value of this best constant is.
\end{remark}

To show Proposition \ref{prop:semigroup-exact-norm}, we need the
following three lemmas. The first lemma is a monotonicity property of
$\{\mathcal B_t\}_{t\in(0,\infty)}$, which is used in the proof of the case
$\gamma\in(0,\infty)$.

\begin{lemma}\label{lem:semigroup-monotone}
Let $p\in[1,\infty)$, $g\in L^p$, and $0<s<t<\infty$. Then,
for any $a\in[0,\infty)$,
\begin{align}\label{eq:semigroup-monotone}
\mathbb E\left[\left(|\mathcal B_tg|^p-a\right)_+\right]
\leq\mathbb E\left[\left(|\mathcal B_sg|^p-a\right)_+\right].
\end{align}
\end{lemma}

\begin{proof}
For any $k\in\mathbb Z_+$, let $\varrho_k:=\frac{b(t2^k)}{b(s2^k)}$. A
direct calculation gives, for any $z\in(0,\infty)$,
\begin{align*}
\frac{d}{dz}\log\frac{b(tz)}{b(sz)}
=\frac{t}{e^{tz}-1}-\frac{s}{e^{sz}-1}<0,
\end{align*}
where the last inequality holds because $y\mapsto\frac y{e^y-1}$ is
strictly decreasing on $(0,\infty)$. From this and
$\lim_{z\to\infty}\frac{b(tz)}{b(sz)}=\frac st$, we deduce that
$\{\varrho_k\}_{k\in\mathbb Z_+}$ decreases to $\frac st$. Moreover,
the monotonicity of $b$ gives $\varrho_0\leq1$. For any
$h\in L^p$, let
\begin{align*}
\mathcal K_{t,s}h:=\frac st h+\sum_{k\in\mathbb Z_+}
\left(\varrho_k-\varrho_{k+1}\right)\mathbb E_kh.
\end{align*}
Since the coefficients are nonnegative and their sum equals
$\varrho_0\leq1$, we infer that this series converges in
$L^p$ and almost everywhere, and that
$\|\mathcal K_{t,s}h\|_{L^p}\leq\|h\|_{L^p}$. In addition, from
$\mathbb E_jd_kg=d_kg$ when $j\geq k$ and $\mathbb E_jd_kg=0$ when
$j<k$, it follows that $\mathcal K_{t,s}d_kg=\varrho_kd_kg$ for any
$k\in\mathbb Z_+$. Applying this to the partial sums of the series
$\sum_{k\in\mathbb Z_+}b(s2^k)d_kg$ and using both the boundedness of
$\mathcal K_{t,s}$ on $L^p$ and Lemma
\ref{lem:semigroup-version}\textup{(i)}, we obtain
$\mathcal B_tg=\mathcal K_{t,s}(\mathcal B_sg)$ almost everywhere.

Let $\phi(z):=(|z|^p-a)_+$ for any $z\in\mathbb C$. Then $\phi$ is
continuous, convex, and nonnegative, and $\phi(0)=0$. Noting that
$\frac st+\sum_{k=0}^J(\varrho_k-\varrho_{k+1})
=\frac st+\varrho_0-\varrho_{J+1}\leq1$ for any $J\in\mathbb Z_+$, by the
convexity of $\phi$ and $\phi(0)=0$, we find that, for any $h\in L^p$ and
$J\in\mathbb Z_+$,
\begin{align*}
\phi\left(\frac st h+\sum_{k=0}^J\left(\varrho_k-\varrho_{k+1}\right)
\mathbb E_kh\right)
\leq\frac st\phi(h)+\sum_{k\in\mathbb Z_+}
\left(\varrho_k-\varrho_{k+1}\right)\phi\left(\mathbb E_kh\right).
\end{align*}
Letting $J\to\infty$ and using the continuity of $\phi$ and the
conditional Jensen inequality
$\phi(\mathbb E_kh)\leq\mathbb E_k\phi(h)$, we conclude that
\begin{align*}
\phi\left(\mathcal K_{t,s}h\right)
\leq\frac st\phi(h)+\sum_{k\in\mathbb Z_+}
\left(\varrho_k-\varrho_{k+1}\right)\mathbb E_k\phi(h)
\end{align*}
almost everywhere. Taking expectations on both sides of this inequality
and noting that $\varrho_0\leq1$, we obtain
$\mathbb E\phi(\mathcal K_{t,s}h)\leq\varrho_0\mathbb E\phi(h)
\leq\mathbb E\phi(h)$. Choosing $h:=\mathcal B_sg$, we find
that \eqref{eq:semigroup-monotone} holds. This completes the proof of Lemma
\ref{lem:semigroup-monotone}.
\end{proof}

The second lemma is used in the proof of the case
$\gamma\in(-\infty,-\frac p{p-1}]$.

\begin{lemma}\label{lem:semigroup-duality}
Let $p\in(1,\infty)$, $\beta\in[\frac p{p-1},\infty)$,
$\lambda\in(0,\infty)$, and $g\in L^p$ be nonnegative. For any
$x\in\Omega$, let
\begin{align*}
t_*(x):=\inf\left\{t\in(0,\infty):\
t^{\frac\beta p}\mathcal B_tg(x)>\lambda\right\},
\end{align*}
and let $h(x):=\lambda[t_*(x)]^{-\frac\beta p}$ if $t_*(x)<\infty$ and
$h(x):=0$ if $t_*(x)=\infty$. Then $t_*$ is measurable,
$t_*(x)\in(0,\infty]$ for any $x\in\Omega$,
\begin{align}\label{eq:semigroup-hitting}
\left\{(x,t)\in\Omega\times(0,\infty):\
t^{\frac\beta p}\mathcal B_tg(x)>\lambda\right\}
\subset\left\{(x,t)\in\Omega\times(0,\infty):\ t\geq t_*(x)\right\},
\end{align}
and $\|h\|_{L^p}\leq\|g\|_{L^p}$.
\end{lemma}

\begin{proof}
From Lemma \ref{lem:semigroup-version}\textup{(ii)}, we deduce that the infimum
defining $t_*$ can be taken over all positive rational numbers,
which implies that $t_*$ is measurable. Using Lemma
\ref{lem:semigroup-version}\textup{(iii)}, we obtain
$0\leq t^{\frac\beta p}\mathcal B_tg(x)\leq t^{\frac\beta p}g^*(x)$
for any $(x,t)\in\Omega\times(0,\infty)$, where
$\mathcal B_tg(x)=0$ whenever $g^*(x)=\infty$. Thus,
$t^{\frac\beta p}\mathcal B_tg(x)\to0$ as $t\to0^+$, and hence
$t_*(x)\in(0,\infty]$. Moreover, \eqref{eq:semigroup-hitting} follows
from the definition of $t_*$, and, by Lemma
\ref{lem:semigroup-version}\textup{(ii)}, we have
$\mathcal B_{t_*(x)}g(x)=h(x)$ for any $x\in\Omega$ with
$t_*(x)<\infty$. In particular, $h\leq g^*$. Using this and Doob's
$L^p$ maximal inequality, we find that $h\in L^p$.

For any $y\in(0,\infty)$ and $k\in\mathbb Z_+$, let
$t_\lambda(y):=(\frac\lambda y)^{\frac p\beta}$ and
\begin{align*}
w_k(y):=y^{p-1}\left[b\left(2^kt_\lambda(y)\right)
-b\left(2^{k+1}t_\lambda(y)\right)\right]
=2^{k-1}\lambda^{\frac p\beta}y^{p-1-\frac p\beta}
\left[b\left(2^kt_\lambda(y)\right)\right]^2,
\end{align*}
where the second equality follows from
\eqref{eq:semigroup-coefficients}, and let $w_k(0):=0$. Since
$p-1-\frac p\beta\geq0$ and $y\mapsto b(2^kt_\lambda(y))$ is
increasing on $(0,\infty)$, we infer that each $w_k$ is
nondecreasing on $[0,\infty)$. Let $\Phi_\lambda(0):=0$ and
\begin{align*}
\Phi_\lambda(y):=\sum_{k\in\mathbb Z_+}w_k(y)
=y^{p-1}b\left(t_\lambda(y)\right),
\quad\forall\,y\in(0,\infty).
\end{align*}
Note that $\Phi_\lambda$ is continuous on $[0,\infty)$,
$\lim_{y\to\infty}\Phi_\lambda(y)=\infty$, and
$\Phi_\lambda(y)\leq y^{p-1}$ for any $y\in[0,\infty)$. Let
$\Theta:=\sum_{k\in\mathbb Z_+}\mathbb E_k[w_k(h)]$. Then
$\mathbb E\Theta=\mathbb E\Phi_\lambda(h)<\infty$. Using
$t_\lambda(h)=t_*$, $\mathcal B_{t_*}g=h$ on $\{h>0\}$, and
the definition of $\mathcal B_tg$ in Lemma
\ref{lem:semigroup-version}, we obtain
\begin{align}\label{eq:semigroup-duality-identity}
\|h\|_{L^p}^p=\mathbb E\left(h^{p-1}\mathcal B_{t_*}g\right)
=\sum_{k\in\mathbb Z_+}\mathbb E\left[w_k(h)\mathbb E_kg\right]
=\mathbb E(g\Theta).
\end{align}
Moreover, for any $y\in[0,\infty)$, by the conditional Jensen
inequality and the monotonicity of $\{w_k\}_{k\in\mathbb Z_+}$, we
conclude that
\begin{align*}
\mathbb E\left[\left(\Theta-\Phi_\lambda(y)\right)_+\right]
\leq\sum_{k\in\mathbb Z_+}\mathbb E
\left[\left(w_k(h)-w_k(y)\right)_+\right]
=\mathbb E\left[\left(\Phi_\lambda(h)-\Phi_\lambda(y)\right)_+\right],
\end{align*}
where the last equality holds because every difference
$w_k(h)-w_k(y)$ is nonnegative on $\{h\geq y\}$ and nonpositive on
$\{h<y\}$. Let $p':=\frac p{p-1}$. Since $\Phi_\lambda$ takes every
value in $[0,\infty)$, we deduce that
$\mathbb E[(\Theta-a)_+]\leq\mathbb E[(\Phi_\lambda(h)-a)_+]$ for any
$a\in[0,\infty)$. Integrating this inequality against
$a^{p'-2}\,da$ on $(0,\infty)$ and using the identity
$\int_0^\infty(z-a)_+a^{p'-2}\,da=\frac{z^{p'}}{p'(p'-1)}$ for any
$z\in[0,\infty)$, we obtain
\begin{align*}
\|\Theta\|_{L^{p'}}\leq\left\|\Phi_\lambda(h)\right\|_{L^{p'}}
\leq\left\|h^{p-1}\right\|_{L^{p'}}=\|h\|_{L^p}^{p-1}.
\end{align*}
From this, \eqref{eq:semigroup-duality-identity}, and H\"older's
inequality, it follows that
$\|h\|_{L^p}^p\leq\|g\|_{L^p}\|h\|_{L^p}^{p-1}$, and hence
$\|h\|_{L^p}\leq\|g\|_{L^p}$. This completes the proof of Lemma
\ref{lem:semigroup-duality}.
\end{proof}

The third lemma provides a counterexample for
the case $\gamma\in(-\frac p{p-1},0)$.

\begin{lemma}\label{lem:semigroup-counterexample}
Let $p\in(1,\infty)$, $\beta\in(0,\frac p{p-1})$,
$\Omega:=\{0,1\}$, $\mathcal F$ be the set of all subsets of $\Omega$,
$\mathbb P(\{0\})=\mathbb P(\{1\})=\frac12$,
$\mathcal F_0:=\{\emptyset,\Omega\}$, and $\mathcal F_k:=\mathcal F$ for
any $k\in\mathbb N$. Let $g:=\mathbf 1_{\{1\}}$ and
$f:=\mathcal N^{-1}g$. Then
\begin{align}\label{eq:semigroup-counterexample}
\beta\left\|\frac{P_tf-f}{t^{1-\beta/p}}\right\|_
{L^{p,\infty}(\mu_{-\beta})}^p>\frac12=\|\mathcal Nf\|_{L^p}^p.
\end{align}
\end{lemma}

\begin{proof}
Since $d_0g=\frac12$, $d_1g=g-\frac12$, and $d_kg=0$ for any
$k\in\mathbb N\cap[2,\infty)$, we infer that, for any
$t\in(0,\infty)$,
\begin{align*}
\mathcal B_tg(1)=\frac{b(t)+b(2t)}2
\ \ \mathrm{and}\ \
\mathcal B_tg(0)=\frac{b(t)-b(2t)}2.
\end{align*}
From $b(t)\geq1-\frac t2$ for any $t\in(0,\infty)$ and
$\lim_{t\to0^+}\frac{b(t)-b(2t)}t=\frac12$, we deduce that there
exists $\delta\in(0,1)$ such that, for any $t\in(0,\delta)$,
$\mathcal B_tg(1)\geq1-t$, $\mathcal B_tg(0)\geq\frac t8$, and
$t\mapsto t^{\frac\beta p}(1-t)$ is increasing on $(0,\delta)$. For
any $\varepsilon\in(0,\delta)$, let
$\lambda_\varepsilon:=\varepsilon^{\frac\beta p}(1-\varepsilon)$ and
$t_\varepsilon:=(8\lambda_\varepsilon)^{\frac p{p+\beta}}$; then
$t_\varepsilon<\delta$ when $\varepsilon$ is sufficiently small. Thus,
$t^{\frac\beta p}\mathcal B_tg(1)>\lambda_\varepsilon$ for any
$t\in(\varepsilon,\delta)$ and
$t^{\frac\beta p}\mathcal B_tg(0)>\lambda_\varepsilon$ for any
$t\in(t_\varepsilon,\delta)$. Moreover, obviously,
$\lambda_\varepsilon^pt_\varepsilon^{-\beta}
=8^{-\frac{p\beta}{p+\beta}}\varepsilon^{\frac{p\beta}{p+\beta}}
(1-\varepsilon)^{\frac{p^2}{p+\beta}}$
and, by $\beta<\frac p{p-1}$, $\frac{p\beta}{p+\beta}<\min\{1,\beta\}$.
From these,
$\frac{f-P_tf}t=\mathcal B_tg$, and
$\lambda_\varepsilon^p=\varepsilon^\beta(1-\varepsilon)^p$, we infer
that, as $\varepsilon\to0^+$,
\begin{align*}
&\beta\lambda_\varepsilon^p\mu_{-\beta}
\left(\left\{(x,t)\in\Omega\times(0,\infty):\
t^{\frac\beta p}\mathcal B_tg(x)>\lambda_\varepsilon\right\}\right)\\
&\quad\geq\frac{(1-\varepsilon)^p}2
+\frac{\lambda_\varepsilon^pt_\varepsilon^{-\beta}}2
-\lambda_\varepsilon^p\delta^{-\beta}
=\frac12+\frac12\left(\frac\varepsilon8\right)^{\frac{p\beta}{p+\beta}}
+o\left(\varepsilon^{\frac{p\beta}{p+\beta}}\right).
\end{align*}
Thus, the left-hand side of \eqref{eq:semigroup-counterexample} is
greater than $\frac12$. On the other hand, $\mathcal Nf=g$, which yields
$\|\mathcal Nf\|_{L^p}^p=\frac12$. This proves
\eqref{eq:semigroup-counterexample}, and hence completes the proof of
Lemma \ref{lem:semigroup-counterexample}.
\end{proof}

\begin{proof}[Proof of Proposition \ref{prop:semigroup-exact-norm}]
We first show \textup{(i)}. Let $f\in\mathscr D_p(\mathcal N)$ and
$g:=\mathcal Nf$. By \eqref{eq:generator-characterization}, it
suffices to prove the inequality ``$\leq$'' in
\eqref{eq:semigroup-exact-norm}. From the convention after Lemma
\ref{lem:semigroup-version}, we deduce that
\begin{align}\label{eq:semigroup-exact-reduction}
\left\|\frac{P_tf-f}{t^{1+\gamma/p}}\right\|_{L^{p,\infty}(\mu_\gamma)}
=\left\|\frac{\mathcal B_tg}{t^{\gamma/p}}\right\|_
{L^{p,\infty}(\mu_\gamma)}.
\end{align}

\emph{Case 1:} $\gamma\in(0,\infty)$. In this case, fix $\lambda\in(0,\infty)$ and,
for any $t\in(0,\infty)$, let
$\Lambda(t):=\mathbb E[(|\mathcal B_tg|^p-\lambda^pt^\gamma)_+]$. Let
$0<s<t<\infty$. Using the change of variables $v=\lambda^pu^\gamma$
and Lemma \ref{lem:semigroup-monotone} with $a:=\lambda^ps^\gamma$, we
find that
\begin{align}\label{eq:semigroup-exact-step}
\gamma\lambda^p\int_s^t
\mathbb P\left(\left\{\frac{|\mathcal B_tg|}{u^{\gamma/p}}>\lambda\right\}
\right)\frac{du}{u^{1-\gamma}}
=\mathbb E\left[\left(|\mathcal B_tg|^p-\lambda^ps^\gamma\right)_+\right]
-\Lambda(t)\leq \Lambda(s)-\Lambda(t).
\end{align}
Let $\delta\in(0,1)$ and
$\delta=u_0<u_1<\cdots<u_m=\delta^{-1}$. Applying
\eqref{eq:semigroup-exact-step} with $s:=u_{i-1}$ and $t:=u_i$ for any
$i\in\{1,\ldots,m\}$, summing over $i$, and taking
\eqref{eq:multiplier-contraction} into account, we obtain
\begin{align*}
\gamma\lambda^p\sum_{i=1}^m\int_{u_{i-1}}^{u_i}
\mathbb P\left(\left\{\frac{|\mathcal B_{u_i}g|}{u^{\gamma/p}}>\lambda
\right\}\right)\frac{du}{u^{1-\gamma}}
\leq \Lambda(\delta)-\Lambda\left(\delta^{-1}\right)
\leq\mathbb E|\mathcal B_\delta g|^p\leq\|g\|_{L^p}^p.
\end{align*}
Let the mesh $\max_{i\in\{1,\ldots,m\}}(u_i-u_{i-1})$ tend to $0$.
Then, for any $u\in(\delta,\delta^{-1})$, the right endpoint $u_i$ of
the subinterval containing $u$ tends to $u$, and hence, by Lemma
\ref{lem:semigroup-version}\textup{(ii)}, for any $x\in\Omega$,
\begin{align*}
\liminf\mathbf 1_{\{\frac{|\mathcal B_{u_i}g(x)|}{u^{\gamma/p}}>\lambda\}}
\geq\mathbf 1_{\{\frac{|\mathcal B_ug(x)|}{u^{\gamma/p}}>\lambda\}}.
\end{align*}
From this and Fatou's lemma, we infer that
\begin{align*}
\gamma\lambda^p\int_\delta^{\delta^{-1}}
\mathbb P\left(\left\{\frac{|\mathcal B_ug|}{u^{\gamma/p}}>\lambda\right\}
\right)\frac{du}{u^{1-\gamma}}\leq\|g\|_{L^p}^p.
\end{align*}
Letting $\delta\to0^+$, using the monotone convergence theorem, and
taking the supremum over $\lambda\in(0,\infty)$, we conclude that
$\|\frac{\mathcal B_tg}{t^{\gamma/p}}\|_{L^{p,\infty}(\mu_\gamma)}^p
\leq\frac1\gamma\|g\|_{L^p}^p$, which, combined with
\eqref{eq:semigroup-exact-reduction}, shows the inequality ``$\leq$''
in \eqref{eq:semigroup-exact-norm}.

\emph{Case 2:} $p\in(1,\infty)$ and
$\gamma\in(-\infty,-\frac p{p-1}]$. In this case, let $\beta:=-\gamma$. By Lemma
\ref{lem:semigroup-version}\textup{(iii)}, we have
$|\mathcal B_tg|\leq\mathcal B_t(|g|)$, and hence we may assume that
$g\geq0$. Fix $\lambda\in(0,\infty)$, and let $t_*$ and $h$ be as in
Lemma \ref{lem:semigroup-duality}. Using \eqref{eq:semigroup-hitting},
Tonelli's theorem, and Lemma \ref{lem:semigroup-duality}, we find that
\begin{align*}
\lambda^p\mu_{-\beta}\left(\left\{(x,t)\in\Omega\times(0,\infty):\
t^{\frac\beta p}\mathcal B_tg(x)>\lambda\right\}\right)
\leq\lambda^p\mathbb E\int_{t_*}^\infty \frac{dt}{t^{1+\beta}}
=\frac1\beta\|h\|_{L^p}^p\leq\frac1\beta\|g\|_{L^p}^p.
\end{align*}
Taking the supremum over $\lambda\in(0,\infty)$ and applying
\eqref{eq:semigroup-exact-reduction}, we obtain the inequality
``$\leq$'' in \eqref{eq:semigroup-exact-norm}. This completes the proof of
\textup{(i)}.

Finally, we prove \textup{(ii)}. Let $\beta:=-\gamma\in
(0,\frac p{p-1})$. The filtration in Lemma
\ref{lem:semigroup-counterexample} generates $\mathcal F$, and, by
\eqref{eq:semigroup-counterexample}, the function $f$ therein
satisfies
\begin{align*}
\left\|\frac{P_tf-f}{t^{1+\gamma/p}}\right\|_
{L^{p,\infty}(\mu_\gamma)}^p>\frac1{|\gamma|}\|\mathcal Nf\|_{L^p}^p.
\end{align*}
Thus, the best uniform constant $C_2$ in \eqref{eq:semigroup-upper} is
strictly greater than $\frac1{|\gamma|}$, which shows \textup{(ii)}.
This completes the proof of Proposition
\ref{prop:semigroup-exact-norm}.
\end{proof}

\smallskip

\noindent\textbf{Acknowledgements}\quad
The main mathematical ideas and approaches in this article originated from
the authors. Generative AI tools were used as supplementary aids during the exploratory and
manuscript-preparation stages, particularly in refining the presentation and examining technical
details. All mathematical arguments and proofs in the final manuscript were independently verified
and finalized by the authors, who take full responsibility for their correctness.

\bigskip

\noindent Ferenc Weisz

\medskip

\noindent Department of Numerical Analysis, E\"otv\"os L. University,
H-1117 Budapest, P\'azm\'any P. s\'et\'any 1/C., Hungary

\smallskip

\noindent{\it E-mail:} \texttt{weisz@inf.elte.hu}

\bigskip

\noindent Guangheng Xie

\medskip

\noindent School of Mathematics and Statistics, HNP-LAMA, Hunan Research
Center of the Basic Discipline for Analytical Mathematics, Central South
University, Changsha 410083, The People's Republic of China

\smallskip

\noindent{\it E-mail:} \texttt{xieguangheng@csu.edu.cn}

\bigskip

\noindent Dachun Yang

\medskip

\noindent Laboratory of Mathematics and Complex Systems
(Ministry of Education of China),
School of Mathematical Sciences, Beijing Normal University,
Beijing 100875, The People's Republic of China

\smallskip

\noindent{\it E-mail:} \texttt{dcyang@bnu.edu.cn}

\end{document}